\documentclass[11pt]{amsart}
\usepackage[utf8]{inputenc}
\usepackage[total={6.5in,9in},top=1in, left=1in, right=1in, bottom=1in]{geometry}
\usepackage{color,amsmath,amssymb,mathtools,graphicx}
\usepackage{amsfonts}
\usepackage{libertine}
\usepackage[libertine]{newtxmath}
\usepackage{bbold}
\usepackage{epsfig,fancyhdr}
\usepackage{dsfont} 
\usepackage{graphicx,float}
\usepackage{graphicx}
\usepackage{epsfig,color,fancyhdr,setspace}
\usepackage{epstopdf}
\usepackage{wrapfig}
\usepackage{soul}
\usepackage{import}
\usepackage{lineno}
\usepackage{stackrel}
\usepackage[dvipsnames]{xcolor}
\usepackage{nicematrix}

\usepackage[hidelinks,pagebackref,pdftex]{hyperref}

\usepackage[abs]{overpic}
\usepackage[justification=justified]{caption}
\usepackage{subcaption}
\usepackage{pst-node}
\usepackage{tikz-cd}
\usepackage{enumitem}
\counterwithin{figure}{section}
\usepackage{tikz-cd}
\usepackage{wasysym}
\usepackage{marvosym}
\usepackage{extarrows}
\usepackage{amsmath}
\usepackage{graphicx,amsmath,mathtools,float}
\usepackage{setspace}
\graphicspath{{./images/}}
\usepackage{stackrel}
\usepackage{yfonts}
\usepackage{enumitem, hyperref}\makeatletter
\def\namedlabel#1#2{\begingroup
    #2%
    \def\@currentlabel{#2}%
    \phantomsection\label{#1}\endgroup
}
\makeatother
\usepackage{type1cm} 
\usepackage{blindtext}
\usepackage{scalerel,stackengine}
\usepackage{tikz}
\usepackage{mathtools}
\usepackage{amssymb}
\usepackage{tikz}
\usetikzlibrary{shapes,decorations}
\newcommand{\KP}[1]{%
	\begin{tikzpicture}[baseline=-\dimexpr\fontdimen22\textfont2\relax]
		#1
	\end{tikzpicture}%
}

\newcommand{\KPB}{%
	\KP{
		\draw[color=gray,thick] (-0.3,0.3) -- (0.3,-0.3);
		\draw[color=gray,thick] (-0.3,-0.3) -- (-0.05,-0.05);
		\draw[color=gray,thick] (0.05,0.05) -- (0.3,0.3);
	}%
}
\newcommand{\KPC}{%
	\KP{%
		\draw[color=gray,thick] (-0.3,0.3) .. controls (0,-0.05) .. (0.3,0.3);
		\draw[color=gray,thick] (-0.3,-0.3) .. controls (0,0.05) .. (0.3,-0.3);
	}%
}
\newcommand{\KPD}{%
	\KP{%
		\draw[color=gray,thick] (-0.3,-0.3) .. controls (0.05,0) .. (-0.3,0.3);
		\draw[color=gray,thick] (0.3,-0.3) .. controls (-0.05,0) .. (0.3,0.3);
	}%
}
\newcommand\quotient[2]{
	\mathchoice
	{
		\text{\raise1ex\hbox{$#1$}\Big/\lower1ex\hbox{$#2$}}%
	}
	{
		#1\,/\,#2
	}
	{
		#1\,/\,#2
	}
	{
		#1\,/\,#2
	}
}
\newcommand{\appendixcover}[1]{%
    \clearpage
    \thispagestyle{empty}

    \vspace*{\fill}

    \refstepcounter{section}
    \addcontentsline{toc}{section}{%
        Appendix \thesection. #1}

    \begin{center}
        {\Huge\bfseries Appendix \thesection\par}

        \vspace{1cm}

        {\LARGE #1\par}
    \end{center}

    \vspace*{\fill}

    \clearpage
}
\makeatletter
\newcommand{\printauthoraddresses}{%
    \@setaddresses
    \global\let\@setaddresses\relax
}
\makeatother
\newcommand{\statepos}[2]{%
    \underset{\mathclap{\substack{\big\uparrow\\
    #2\text{\tiny -th position}}}}{#1}%
}

\usepackage{tocbasic}
\newtheorem{theorem}{Theorem}[section]
\newtheorem{lemma}[theorem]{Lemma}
\newtheorem{definition}[theorem]{Definition}
\newtheorem{example}[theorem]{Example}
\newtheorem{proposition}[theorem]{Proposition}
\newtheorem{remark}[theorem]{Remark}

\newtheorem{corollary}[theorem]{Corollary}

\newtheorem*{namedtheorem}{\theoremname}

\newcommand{\theoremname}{testing}
\newenvironment{named}[1]{\renewcommand{\theoremname}{#1}\begin{namedtheorem}}{\end{namedtheorem}}
\def\ZZ{\mathbb{Z}}
\def\Zd{\mathbb{Z}_2}

\title{State-Sum Combinatorics and Inductive Khovanov Homology for a Family of Pretzel Links}

\author{Iv\'an Cardona-Torres}
\address{Department of Mathematics, University of Puerto Rico at R\'io Piedras, San Juan, PR, USA}
\email{{\rm \textcolor{blue}{ivan.cardona1@upr.edu}}}

\author{Gabriel Montoya-Vega}
\address{Department of Mathematics, University of Puerto Rico at R\'io Piedras, San Juan, PR, USA}
\email{{\rm \textcolor{blue}{gabriel.montoya@upr.edu}}}

\subjclass[2020]{Primary: 57K10; Secondary: 57K18, 05E99}
\keywords{knots and links, pretzel links, enhanced Kauffman states, Khovanov homology, induction.}

\begin{document}

\begin{abstract}
This article determines the unreduced integral Khovanov homology of an infinite family of three-strand pretzel links by combining an inductive argument based on the skein long exact sequence with explicit state-sum and chain-level combinatorics. The recursive approach determines the ranks and bigraded support across most bidegrees, while the remaining exceptional cases are resolved through detailed differential calculations on Viro's enhanced Kauffman states. In particular, these combinatorial computations yield explicit chain-level representatives of nontrivial $\mathbb{Z}_{2}$-torsion classes. Finally, we present our homological calculations within a unified framework relating the grading conventions of Khovanov's original construction, Viro's formulation, and the Knot Atlas, providing a consistent dictionary for comparing and interpreting bigraded Khovanov homology across conventions.

\end{abstract}

\maketitle

\tableofcontents

\section{Introduction}
Introduced by Khovanov in the late 1990s  \cite{Kho1}, Khovanov homology has emerged as one of the most powerful and influential invariants in modern knot theory. As a categorification of the Jones polynomial, it lifts a fundamental quantum invariant to a bigraded homological theory, revealing richer algebraic and topological structures that are invisible at the polynomial level. Beyond its ability to distinguish knots and links that share the same Jones polynomial, Khovanov homology has profoundly influenced the development of low-dimensional topology, fostering deep and often unexpected connections with representation theory, symplectic geometry, and mathematical physics. These developments have motivated extensive investigations into the Khovanov homology of specific families of knots and links, where structural properties of the underlying diagrams can lead to explicit computations and deeper insights into the behavior of the invariant.

\ 

Numerous research directions have emerged from this framework. Among them are the detection and classification of torsion phenomena in Khovanov homology \cite{MPSWY}, patterns and the explicit computation of homology groups for infinite families of knots and links (for instance \cite{SS, MV2}), and the study of structural properties such as thinness and extremal gradings \cite{PS1, PS2, BGMSR}. In addition, several Khovanov-type categorifications have been developed, extending the original construction to other polynomial invariants and to broader topological settings. Together, these developments illustrate both the depth and the versatility of Khovanov homology as a unifying theme in contemporary knot theory. Notably, the Khovanov homology of three-strand pretzel links has been studied from several perspectives. In particular, Manion investigated their rational Khovanov homology in \cite{Man1} and later their reduced integral Khovanov homology in \cite{Man}. 

\ 

Motivated by these developments, we undertake a systematic study of the unreduced integral Khovanov homology for a particular family of three-strand pretzel links. Our approach combines an inductive analysis based on the skein long exact sequence with explicit chain-level computations, allowing us to establish structural patterns and obtain detailed descriptions of the homology groups in the relevant bigradings. Beyond computing the unreduced integral Khovanov homology of $P(1,1,n)$, this work highlights the underlying combinatorial architecture of Viro’s enhanced Kauffman states—turning diagram smoothings, circle-splitting renumberings, and telescoping chain sums into an explicit inductive engine. By pairing long exact sequences with concrete chain-level $\mathbb{Z}_{2}$-torsion cycles and a unified grading dictionary, it offers both a complete family calculation and a reusable combinatorial framework for probing torsion and structural patterns in broader link families.

\ 

The article is organized as follows. In Section~\ref{KhoDef}, we recall the standard definitions of the unreduced Kauffman bracket polynomial and Khovanov homology following Viro's approach \cite{Vir1,Vir}. In this process, in Section~\ref{grad_conventions}, some different bigrading conventions used in the literature are described and the standard transformations among them are presented; we conclude with Khovanov homology tables that simultaneously illustrate these grading conventions. Furthermore, with the aim of reformulating known results on Khovanov homology in a form better suited to our purposes, we introduce the notions of supporting rectangle and supporting diagonals for pretzel knot diagrams and describe their corresponding positions in Viro's $(a,b)$ bigrading. In Section~\ref{KhoSimpleDiag}, we summarize several results concerning simple diagrams that will be used in our arguments. In Section~\ref{pretzels}, we present our main results, including the following.

\begin{named}{Theorem \ref{thm_los_p11n}}

Let $K=P(1,1,n)$ be a pretzel link with $n\geq3$. 	
 \begin{enumerate}
\renewcommand{\labelenumi}{(\roman{enumi})}
\item If $n$ is odd, then the Khovanov homology of $K$ is given by:
\[ 
	H_{a,b}(K)=  \left\{   \begin{array}{ll}
        \mathbb{Z}   & \mbox{for $(a,b)\in \Delta_{4-n}$ where $a=n\pm 2$ or $-n-2$,}\\
		\mathbb{Z}_2 & \mbox{for $(a,b)\in \Delta_{4-n}$ where $a=\pm n$,} \\
		\mathbb{Z} \oplus \mathbb{Z}_2  & \mbox{for $(a,b)\in \Delta_{4-n}$ where $a \equiv n\hspace{-0.8em}\pmod{2}$ and $-n+2\leq a \leq n-4$,} \\	
       \mathbb{Z} & \mbox{for $(a,b)\in \Delta_{-n}$ where $a \equiv n\hspace{-0.8em}\pmod{2}$ and $a \neq n\pm 2$,}\\
		0           & \mbox{otherwise.}
	\end{array}
	\right.
	\]  
\item If $n$ is even, then the Khovanov homology of $K$ is given by:
\[ 
	H_{a,b}(K)=  \left\{   \begin{array}{ll}
        \mathbb{Z}   & \mbox{for $(a,b)\in \Delta_{4-n}$ where $a=n\pm 2$ or $-n$,}\\
		\mathbb{Z}_2 & \mbox{for $(a,b)\in \Delta_{4-n}$ where $a=n$ or $-n-2$,} \\
		\mathbb{Z} \oplus \mathbb{Z}_2  & \mbox{for $(a,b)\in \Delta_{4-n}$ where $a \equiv n\hspace{-0.8em}\pmod{2}$ and $-n+2\leq a \leq n-4$,} \\
        \mathbb{Z} \oplus \mathbb{Z}  & \mbox{for $(a,b)\in \Delta_{-n}$ where $a = -n+2$,} \\
       \mathbb{Z} & \mbox{for $(a,b)\in \Delta_{-n}$ where $a \equiv n\hspace{-0.8em}\pmod{2}$ and $a \neq -n+2,-n$ nor $n\pm2$,}\\
		0           & \mbox{otherwise.}
	\end{array}
	\right.
	\]  
\end{enumerate}	
	
\end{named}

Before establishing the result, we introduce an efficient notation that streamlines the computation of differentials involving enhanced Kauffman states near the bigrading $(a,b)=(-n+2,-3n+8)$. In particular, this approach provides a systematic and convenient framework for identifying and describing $\Zd$-torsion classes. Finally, in Section \ref{FutureDirections} we include some potential venues for further investigation. To avoid leaving any loose ends, Appendix \ref{Apdx}  provides explicit computations of the differentials in some important bidegrees.

\section{Khovanov Homology and its Long Exact Sequence}\label{KhoDef}
Khovanov homology (KH), introduced by M. Khovanov in the late 1990s \cite{Kho1}, is a powerful homological invariant of links that categorifies the Jones polynomial. In this section, we briefly recall its construction, following the approach developed by O. Viro, which provides a topological perspective particularly well suited to the study of knots and links. The key idea is to associate to each link diagram a chain complex generated by enhanced Kauffman states, whose homology is invariant under Reidemeister moves and therefore yields a link invariant. For a more detailed exposition of this construction, we refer the reader to \cite{PBIMW, Vir1, MV2}. For details on the Kauffman bracket polynomial see \cite{Kau}.

\subsection{The Kauffman Bracket Polynomial}\label{kbp_revisited}

\begin{definition}\ \label{KBPdefi}
	\begin{itemize}
		\item [(i)] The (unreduced) \textbf{Kauffman bracket polynomial} (KBP) is a function from the set of unoriented link diagrams $\mathcal{D}$ to Laurent polynomials with integer coefficients in the variable $A$, $\left[ \ \right]: \mathcal{D} \longrightarrow \ \mathbb{Z}[A^{\pm1}]$. The polynomial is characterized by the rules $[\emptyset]=1$, $[\bigcirc]=(-A^{2}-A^{-2})$, and the skein relation:
		$$\left[ \KPB \right]=
		A\left[ \KPC \right] + A^{-1} \left[ \KPD \right].$$
		\item [(ii)]	Let $D$ be an unoriented link diagram and let $c\Gamma(D)$ be its crossings set. A \textbf{Kauffman state} s, of $D$, is a function $s: c\Gamma(D)\longrightarrow \{A, B\}$. This function is understood as an assignment of a \textbf{marker} to each crossing according to the convention illustrated in Figure \ref{fig:kaufstatefunction}. Denote by \textit{KS} the set of all Kauffman states. Moreover, every marker yields a natural	smoothing of the crossing as shown in  Figure \ref{fig:kaufstatefunction}. 
		\begin{figure}[ht]
			\centering
			\includegraphics[width=0.85\linewidth]{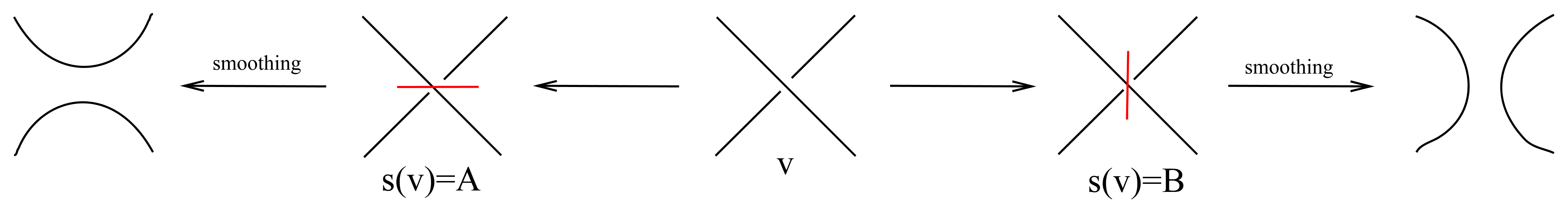}
			\caption{Markers at a crossing v of $D$ and their corresponding smoothing.}
			\label{fig:kaufstatefunction}
		\end{figure}
	\end{itemize}
	    
\end{definition}

Direct computation shows that the KBP of a link diagram $D$ is given by the state sum  formula: 
$$[D]=\sum_{s \ \in \ KS}^{}A^{\mid s^{-1}(A) \mid - \mid s^{-1}(B) \mid }(-A^{2}-A^{-2})^{\mid D_{s} \mid},$$
where $D_s$ denotes the collection of circles obtained by smoothing all crossings of $D$ according to the markers of $s$, and $|D_s|$ denotes the number of circles in this collection. Using the state-sum formula for the unreduced Kauffman bracket polynomial, we can establish a one-to-one correspondence between the circles in $D_s$ and the factors of $(-A^2-A^{-2})$. This leads to the idea of an enhanced Kauffman state.	
		
\begin{definition}\label{EnhancedStatesDefi}
	An \textbf{enhanced Kauffman state} $S$ of $D$ is a Kauffman state $s$ together with a function  $\varepsilon: D_{s}  \longrightarrow \{+, -\}$, assigning to each circle of $D_{s}$ a positive or a negative sign.
\end{definition}	

Denote by $EKS$ the set of all enhanced Kauffman states. Notice that for a Kauffman state $s$ there are $2^{\mid D_{s} \mid}$ enhanced Kauffman states. Then the KBP can be written as a sum of monomial terms coming from the enhanced Kauffman states as:
$$[D]=\sum_{S \ \in \ EKS}^{}(-1)^{\mid D_{s} \mid}A^{\mid s^{-1}(A) \mid - \mid s^{-1}(B) \mid }(A^{2})^{\mid \varepsilon^{-1}(+) \mid - \mid \varepsilon^{-1}(-) \mid }.$$ 
Letting $\sigma (s)=|s^{-1}(A)|-|s^{-1}(B)|$ and $\tau (S)=|\varepsilon^{-1}(+)|-|\varepsilon^{-1}(-)|$, we obtain:
$$[D]=\sum_{S \ \in \ EKS}^{}(-1)^{\mid D_{s} \mid}A^{\sigma (s)+2\tau (S)},$$	
which is the well-known enhanced Kauffman state sum formula for the unreduced KBP. Notice that $\mid D_{s} \mid = |\varepsilon^{-1}(+)|+|\varepsilon^{-1}(-)|$ is congruent  ($\bmod{\ 2}$) to $\tau(S)=|\varepsilon^{-1}(+)|-|\varepsilon^{-1}(-)|$, so the unreduced KBP is also equal to: $$[D]=\sum_{S \ \in \ EKS}^{}(-1)^{\tau(S)}A^{\sigma (s)+2\tau (S)}.$$  The enhanced Kauffman states form a basis for the chain groups of the Khovanov chain complex. In the next subsection we now introduce the bigrading on EKS, the chain groups, and the boundary maps.

\subsection{Khovanov Homology}\label{kh_definitions}

\begin{definition}\ \label{basis}
	
	\begin{enumerate}
		\item [(i)]The \textbf{bidegree} on the enhanced Kauffman states is defined as the following set: $$\mathcal{S}_{a,b}(D)=\mathcal{S}_{a,b}=\left\lbrace  S \ \in \ EKS \ \mid \  a=\sigma (s), \  b=\sigma (s)+2\tau (S) \right\rbrace. $$
		\item [(ii)] The \textbf{chain groups} $\mathcal{C}_{a,b}(D)=\mathcal{C}_{a,b}$, are defined as the free abelian groups with basis $\mathcal{S}_{a,b}(D)=\mathcal{S}_{a,b}$, i.e. $\mathcal{C}_{a,b}=\mathbb{Z}\mathcal{S}_{a,b}$. Therefore, $\mathcal{C}(D)=\displaystyle\bigoplus_{a,b \ \in \ \mathbb{Z}}\mathcal{C}_{a,b}(D)$ is a bigraded free abelian group.
		\item [(iii)] For a link diagram $D$ we define the \textbf{chain complex} $\mathscr{C}(D)= \left\lbrace \left( C_{a,b}, \partial_{a,b} \right) \right\rbrace  $,
		where 
		the \textbf{differential map} $\partial_{a,b}: \mathcal{C}_{a,b} \longrightarrow \mathcal{C}_{a-2,b}$ is given by
		$$\partial_{a,b}(S)= \sum_{S' \ \in \ \mathcal{S}_{a-2,b} }^{}(-1)^{t(S,S')}(S,S')S'.$$
	\end{enumerate}
	
\end{definition}

\begin{figure}[ht]
	\centering
	\includegraphics[width=0.6\linewidth]{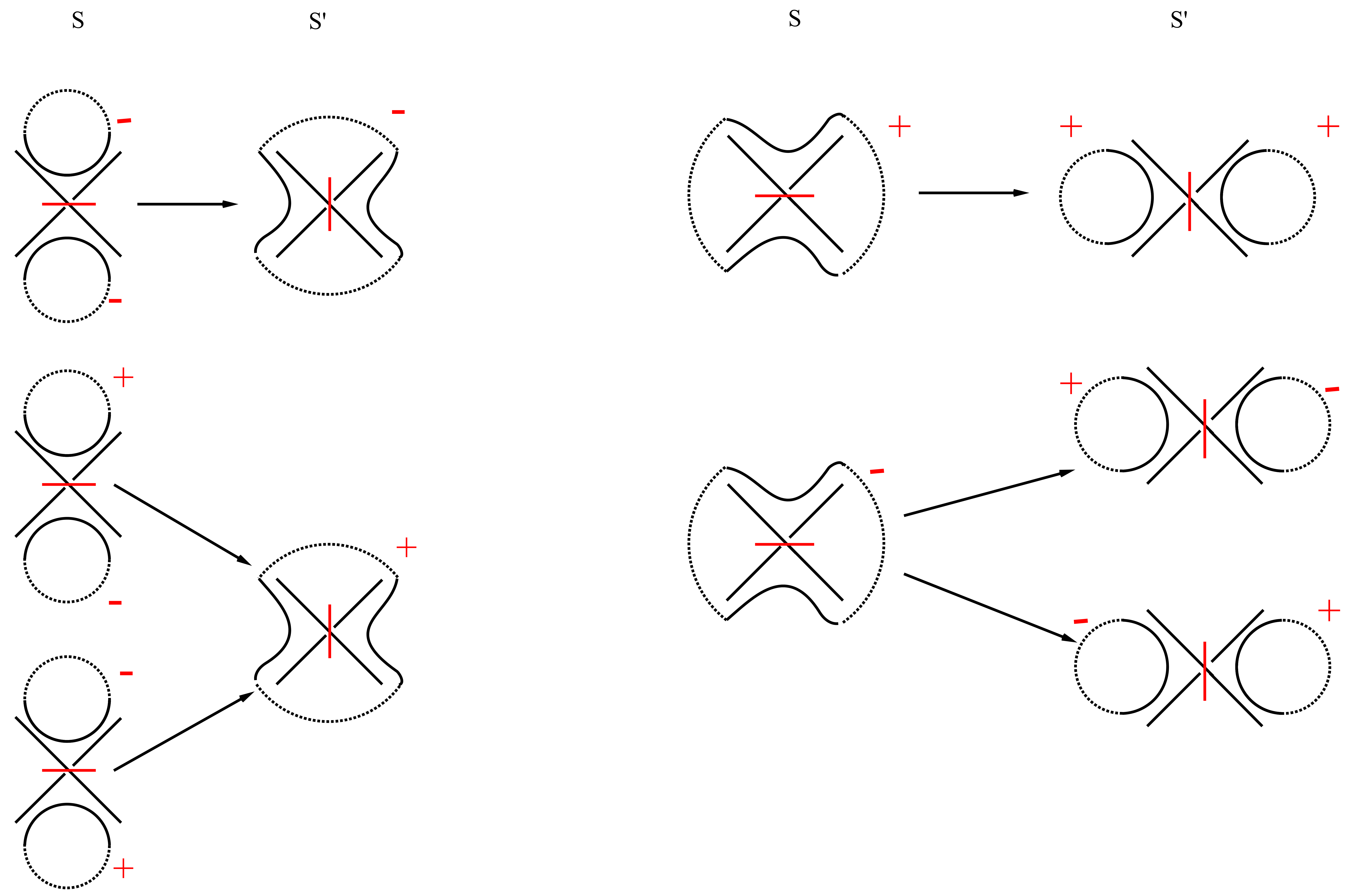}
	\caption{Cases when the enhanced states $S$ and $S'$ are incident. Signs of circles after fusion (left) and split (right) of components.}
	\label{fig:cases-merged}
\end{figure}

In the definition of the differential map above, $S \in \mathcal{S}_{a,b}$ and $(S,S')$ are the incidence numbers of $S$ and $S'$. Specifically, either $(S,S')=0$ or $(S, S')=1$, and it is equal to $1$ if and only if the following conditions hold:
\begin{enumerate}
	\item $S$ and $S'$ are identical except for one crossing, say $v$. Moreover $s(v)=A$ and $s'(v)=B$, where $S$ and $S'$ are enhancements of $s$ and $s'$, respectively. 
	\item $\tau (S')=\tau (S)+1$ and every component of $D_{s}$ that does not interact with the crossing $v$ keeps its sign for $D_{s'}$. 
\end{enumerate} Figure \ref{fig:cases-merged} illustrates the cases where enhanced states $S$ and $S'$  are incident.

	\begin{definition}\label{khdefi}
	The \textbf{Khovanov homology} of the diagram $D$ is defined to be the homology of the chain complex $\mathscr{C}(D)$:		$$H_{a,b}(D)=\dfrac{\operatorname{ker}(\partial_{a,b}) }{\operatorname{im}(\partial_{a+2,b})}.$$
\end{definition}

The most important property of the framed version of Khovanov homology is its invariance under second- and third-Reidemeister moves. The following theorem summarizes the results. See \cite{Kho1, Vir1} for a proof.

\begin{theorem}\label{khinvariance}
	Let $D$ be a link diagram. The homology groups:
	$$H_{a,b}(D)=\dfrac{\operatorname{ker}(\partial_{a,b}) }{\operatorname{im}(\partial_{a+2,b})},$$
	are invariant under Reidemeister moves of the second and third type. Therefore, they are invariants of unoriented framed links. Moreover, the effect of the first Reidemeister move (positive or negative) $R_{1}$, is the shift in homology, $H_{a,b}(R_{1+}(D))=H_{a+1,b+3}(D)$ and $H_{a,b}(R_{1-}(D))=H_{a-1,b-3}(D)$. These groups categorify the unreduced Kauffman bracket polynomial and are called the framed Khovanov homology groups.   
\end{theorem}

Under suitable hypotheses, short exact sequences involving homology groups $H_{a,b}(D)$ are split, giving rise to direct sum decompositions. To facilitate the computation of certain torsion subgroups of $H_{a,b}(D)$, we establish the following lemma.

\begin{lemma}\label{splitting_lemma}
   Let $D$ be a link diagram and let $\mathscr{C}(D)= \left\lbrace \left( C_{a,b}, \partial_{a,b} \right) \right\rbrace  $ denote its Khovanov chain complex on $\mathbb Z$. Then, for every bidegree $(a,b)$, the natural inclusion induces an isomorphism
\[
\operatorname{Tor}(H_{a,b}(D))
\cong
\operatorname{Tor}\left(
\frac{\mathcal C_{a,b}(D)}
{\operatorname{im}(\partial_{a+2,b})}
\right),
\]
where $\operatorname{Tor}(G)$ denotes the torsion subgroup of the abelian group $G$.
\end{lemma}

\begin{proof}
   Consider the sequence
\[
\mathcal C_{a+2,b}(D)
\xrightarrow{\partial_{a+2,b}}
\mathcal C_{a,b}(D)
\xrightarrow{\partial_{a,b}}
\mathcal C_{a-2,b}(D).
\]

Since
\[
\partial_{a,b}\circ\partial_{a+2,b}=0,
\]

we have the inclusions
\[
\operatorname{im}(\partial_{a+2,b})
\subseteq
\ker(\partial_{a,b})
\subseteq
\mathcal C_{a,b}(D).
\]

Consequently, the natural inclusion induces an injective homomorphism
\[
\iota:H_{a,b}(D)=\frac{\ker(\partial_{a,b})}
{\operatorname{im}(\partial_{a+2,b})}\hookrightarrow
\frac{\mathcal C_{a,b}(D)}
{\operatorname{im}(\partial_{a+2,b})}.
\]

Moreover, we have the short exact sequence
\[
0\longrightarrow H_{a,b}(D) \xrightarrow{\iota}
\frac{\mathcal C_{a,b}(D)}
{\operatorname{im}(\partial_{a+2,b})} \xrightarrow{\overline{\partial}_{a,b}}
\operatorname{im}(\partial_{a,b})
\longrightarrow 0,
\]
where the induced homomorphism is given by
$\overline{\partial}_{a,b}([x])
=\partial_{a,b}(x).$ Since \(\mathcal C_{a-2,b}(D)\) is a free abelian group and
$\operatorname{im}(\partial_{a,b})
\subseteq \mathcal C_{a-2,b}(D),$
it follows that $\operatorname{im}(\partial_{a,b})$ is also free abelian. Therefore, the short exact sequence splits, yielding
\[
\frac{\mathcal C_{a,b}(D)}
{\operatorname{im}(\partial_{a+2,b})}
\cong
H_{a,b}(D)
\oplus
\operatorname{im}(\partial_{a,b}).
\]

Since the second summand is torsion-free, the inclusion induces the desired isomorphism
\[
\operatorname{Tor}(H_{a,b}(D))
\cong
\operatorname{Tor}\left(
\frac{\mathcal C_{a,b}(D)}
{\operatorname{im}(\partial_{a+2,b})}
\right).
\]
\end{proof}

\subsection{Grading Conventions in Khovanov Homology}\label{grad_conventions} \hfill\\

Several bigrading conventions coexist in the literature on Khovanov homology, reflecting differences in normalization, grading shifts, and the specific applications under consideration. Although these conventions encode the same underlying homological information, the numerical values of the gradings—and hence the presentation of homology groups—may vary significantly from one source to another. We perform our study using the $(a,b)$-bigrading introduced by O. Viro in \cite{Vir1}, which arises naturally from his reformulation of the theory via enhanced Kauffman states and is particularly well suited for combinatorial computations. Two other conventions of interest are the original $(i,j)$-bigrading introduced by M. Khovanov in \cite{Kho1}, where $i$ denotes the homological grading and $j$ the quantum grading, and the $(r,i)$-bigrading employed in the Knot Atlas \cite{BM}. The former is standard in much of the foundational literature, while in the latter $r$ denotes the homological grading and $i=j-2r$ is the so-called diagonal grading, with $j$ denoting the usual quantum grading. In particular, the index $i$ in the Knot Atlas convention should not be confused with the homological grading $i$ in Khovanov's original convention. The Knot Atlas convention is particularly convenient for tabulating and comparing computational data. In particular, the first two conventions mentioned here are connected by the following two equalities, where $w$ denotes the writhe of the diagram  (see, for instance, \cite{MV1}):
\begin{equation} \label{bigradings}
 \mathcal{H}^{i,j}(\vec{D})=H_{w-2i,3w-2j}(D)=H_{a,b}(D)=\mathcal{H}^{\frac{w-a}{2},\frac{3w-b}{2}}(\vec{D}).   
\end{equation}

As an illustration of their coexistence,  in Section \ref{pretzels} we present explicit Khovanov homology tables for the examples under consideration using all three grading conventions. For completeness and ease of reference, we also indicate the corresponding diagonals in each case, allowing the reader to track how thinness, extremal gradings \cite{BGMSR}, and other structural features manifest under the different normalizations. The transformations $T_1,T_2,T_3$, and $T_4$ below provide the conversions between M. Khovanov's $(i,j)$-bigrading, O. Viro's $(a,b)$-bigrading, and the Knot Atlas $(r,i)$-bigrading, with $T_2=T_1^{-1}$ and $T_4=T_3^{-1}$.
\vspace{0.5cm}
\[T_1(i,j) = 
\begin{pmatrix} -2 & 0 \\[6pt] 0 & -2 \end{pmatrix} 
\begin{pmatrix} i \\[6pt] j \end{pmatrix} + 
\begin{pmatrix} w \\[6pt] 3w \end{pmatrix}= \begin{pmatrix} a \\[6pt] b \end{pmatrix}
\qquad \qquad T_2(a,b) = 
\begin{pmatrix} -\frac{1}{2} & 0 \\[6pt] 0 & -\frac{1}{2} \end{pmatrix} 
\begin{pmatrix} a \\[6pt] b \end{pmatrix} + 
\begin{pmatrix} \frac{w}{2} \\[6pt] \frac{3w}{2} \end{pmatrix}= \begin{pmatrix} i \\[6pt] j \end{pmatrix}
\]

\[T_3(r,i) = 
\begin{pmatrix} -2 & 0 \\[6pt] -4 & -2 \end{pmatrix} 
\begin{pmatrix} r \\[6pt] i \end{pmatrix} + 
\begin{pmatrix} w \\[6pt] 3w \end{pmatrix}= \begin{pmatrix} a \\[6pt] b \end{pmatrix}
\qquad \qquad T_4(a,b) = 
\begin{pmatrix} -\frac{1}{2} & 0 \\[6pt]  1 & -\frac{1}{2} \end{pmatrix} 
\begin{pmatrix} a \\[6pt]  b \end{pmatrix} + 
\begin{pmatrix} \frac{w}{2} \\[6pt]  \frac{w}{2} \end{pmatrix}= \begin{pmatrix} r \\[6pt]  i \end{pmatrix}
\]
\vspace{0.5cm}

Recall that E. S. Lee proved that the integral Khovanov homology of any non-split alternating link $L$ is supported on the two diagonals
\[
j=2i-\sigma(L)\pm1,
\]
where $\sigma(L)$ denotes the signature of $L$ \cite{Lee1,Lee2}. Moreover, the homology is torsion-free on the upper diagonal, and subsequent results of A. Shumakovitch \cite{Sh1,Sh2}, show that any torsion is necessarily of order two. Of course, the gradings $(i,j)$ in Lee's results are for  the Khovanov cohomology groups. Since the classical Khovanov cohomology $\mathcal{H}^{i,j}(\vec{L})$ and the framed Khovanov homology $H_{a,b}(L)$ are related by the bigrading transformations shown in Equation (\ref{bigradings}), setting $D=L$ yields: 
$$\mathcal{H}^{i,j}(\vec{L})=H_{T_1(i,j)}(L)=H_{a,b}(L)=\mathcal{H}^{T_2(a,b)}(\vec{L}),  $$ where $w(\vec{L})=w$ is the writhe of the oriented link diagram $\vec{L}$, in terms of the framed version of KH and the $(a,b)$ grading, these supporting lines are
\begin{equation}\label{diagonals}
 b=2a+w(\vec{L})+2\sigma(L) \pm 2.   
\end{equation}
 Notice that the line $j = 2 i - \sigma(L) - 1$ in the $(i,j)$ cohomology grading, which Lee calls the diagonal in \cite{Lee2}, is equivalent to the line $b=2a+w+2\sigma(L) + 2$ in the $(a,b)$ homology grading and that the line $j = 2 i - \sigma(L) + 1$ in the $(i,j)$ cohomology grading (the subdiagonal) is equivalent to the line $b=2a+w+2\sigma(L) - 2$ in the $(a,b)$ homology grading.  In the $ab$-plane, in slope intercept form,  these lines take the form $$\ell_c : \quad b=2a+c,$$ where $c$ is the intercept. For example, the left-handed trefoil $T=\raisebox{-4mm}{\includegraphics[width=0.06\textheight]{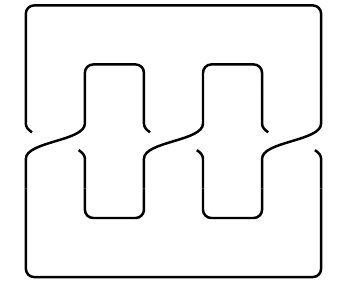}}$, which has signature $\sigma(T)=2$ and writhe $w(\vec{T})=-3$, has $\ell_{3}, \ell_{-1}$ as supporting lines. See the table for the diagram $P(1,1,1)$ in Figure ~\ref{fig:kh_p111_p114}.

\begin{definition}\label{omega}
Let $\displaystyle \Omega(D)=\left\lbrace (a,b) \in \ZZ \times \ZZ \ \mid \ \mathcal{S}_{a,b} \neq \varnothing\right\rbrace$. Then $\Omega(D)$ which we shall simply denote by $\Omega$, is finite. Moreover, for any knot diagram $D$ with $n>0$ crossings, $\Omega$ contains points whose coordinates are both positive and points whose coordinates are both negative. With respect to the lexicographic order on $\mathbb Z\times\mathbb Z$, let
\[
M=(a_{\max},b_{\max})
\qquad\text{and}\qquad
m=(a_{\min},b_{\min})
,\] denote the maximum and minimum elements of $\Omega$, respectively. The \emph{supporting rectangle} of the Khovanov homology of diagram $D$ is the rectangle $$\Gamma(D)=[a_{\mathrm{min}},a_{\mathrm{max}}] \times [b_{\mathrm{min}},b_{\mathrm{max}}] \subset \ZZ \times \ZZ.$$ Clearly, $H_{a,b}(D)=0$ for any $(a,b) \notin \Gamma(D)$. The line $\ell_{w+2\sigma(L) + 2}$ which always passes through $M$ will be called the \emph{diagonal line} and the line $\ell_{w+2\sigma(L) - 2}$ which always passes through $m$ will be called the \emph{subdiagonal line}. The sets $\Delta_{w+2\sigma(L) + 2}=\ell_{w+2\sigma(L) + 2} \cap \Gamma(D)$ and $\Delta_{w+2\sigma(L) - 2}=\ell_{w+2\sigma(L) - 2} \cap \Gamma(D)$ will be called the \underline{diagonal} and \underline{subdiagonal}, respectively (see \cite{Lee2}). Since Khovanov homology is graded over $\ZZ \times \ZZ$, only the lattice points $(a,b)\in \ZZ \times \ZZ$ lying on these sets will be relevant in what follows.
\end{definition}

\begin{example} For the torus knot $T(2,n)$ with $n>0$, we have $M=(n,n+4)$, $m=(-n,-3n)$, $\Gamma(D)=[-n,n] \times [-3n,n+4]$ and diagonals $\Delta_{4-n}$ and $\Delta_{-n}$.
\end{example}

\begin{figure}[b]
    \centering
    \includegraphics[scale=0.7]{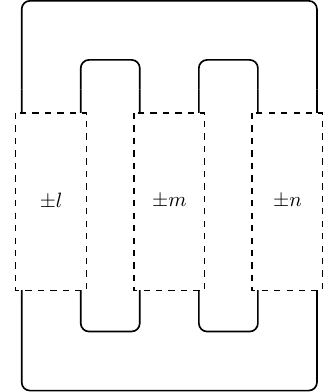}\quad \quad \quad
    \raisebox{2.5ex}{%
    \includegraphics[scale=0.7]{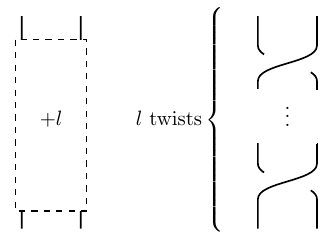} \qquad
    \includegraphics[scale=0.7]{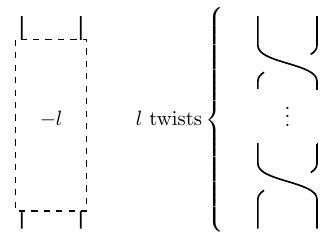}}
    \caption{The pretzel knot $P(\pm l,\pm m,\pm n)$ with $l,m,n>0$.}
    \label{fig:pret_general3}
\end{figure}

We now consider diagrams of three-strand pretzel links of the type $P(\pm l,\pm m,\pm n)$ with integers $l,m,n > 0$. In general, the diagram of the pretzel link will look as in Figure \ref{fig:pret_general3}, where $+l$ ($+m$ or $+n$, respectively) represents $l$ ($m$ or $n$, respectively) positive half twists and $-l$ ($-m$ or $-n$, respectively) represents $l$ ($m$ or $n$, respectively) negative half twists as shown. For these pretzel diagrams we have the following result.

\begin{lemma}\label{prop_supp_rectangle} Let $D$ be the diagram of the pretzel knot $P(l,m,n)$, with $l,m,n >0$ shown in Figure ~\ref{fig:pret_general3} and let $\Sigma=l+m+n$, then we have $M=(\Sigma,\Sigma+6)$, $m=(-\Sigma,-3\Sigma+2)$, $\Gamma(D)=[-\Sigma,\Sigma] \times [-3\Sigma+2,\Sigma+6]$ and diagonals $\Delta_{6-\Sigma}$ and $\Delta_{2-\Sigma}$, where $M, m$, $\Gamma(D)$  and the $\Delta_c$'s are as in Definition \ref{omega}.
\end{lemma}

\begin{proof}
    Let $s_A$ and $S_A$ be the KS and EKS of $D=P(l,m,n)$ respectively, where every smoothing is an A-smoothing and every component of $|D_{s_A}|$ is assigned a ``$+$'' sign, then $\sigma(s_A)=|s^{-1}(A)|-|s^{-1}(B)|$ and $\tau(S_A)=|\varepsilon^{-1}(+)|-|\varepsilon^{-1}(-)|$ are maximized and $|D_{s_A}|=3$. Recall that the elements of the set $\Omega$ as in Definition ~\ref{omega} are of the form $(a,b)=(\sigma(s),\sigma(s)+2\tau(S))$. Thus,  the maximum $M$ of the set $\Omega$ is $$M=(l+m+n,l+m+n+6)=(\Sigma,\Sigma+6).$$

    Analogously, let $s_B$ and $S_B$ be the KS and EKS of $D=P(l,m,n)$ respectively, where every smoothing is an B-smoothing and every component of $|D_{s_B}|$ is assigned a ``$-$'' sign, then $\sigma(s_B)=|s^{-1}(A)|-|s^{-1}(B)|$ and $\tau(S_B)=|\varepsilon^{-1}(+)|-|\varepsilon^{-1}(-)|$ are minimized and $|D_{s_B}|=(l-1)+(m-1)+(n-1)+2=l+m+n-1$. Thus,  the minimum $m$ of the set $\Omega$ is $$m=(-l-m-n,-3l-3m-3n+2)=(-\Sigma,-3\Sigma+2).$$ Once we have $M$ and $m$, the result for $\Gamma(D)$ and the diagonals, for they have slope 2 and pass through $M$ and $m$ respectively, easily follows.
\end{proof}

\begin{corollary}
    Let $D$ be the diagram of the pretzel knot $P(-l,-m,-n)$, with $l,m,n >0$  and let $\Sigma=l+m+n$, then we have $M=(\Sigma,3\Sigma-2)$, $m=(-\Sigma,-\Sigma-6)$, $\Gamma(D)=[-\Sigma,\Sigma] \times [-\Sigma-6,3\Sigma-2]$ and diagonals $\Delta_{\Sigma-2}$ and $\Delta_{\Sigma-6}$.
\end{corollary}

We can now write the KH of torus links $T(2,n)$ with $n>0$ (see for instance \cite{MV2}), using the supporting rectangle and diagonals terminology, as follows.
\begin{theorem} \label{torus_thm}
Let $K=T(2,n)$ be a torus link with $n>0$. Its Khovanov homology $H_{a,b}(K)$ is given by:	
\[ 
	H_{a,b}(K)=  \left\{   \begin{array}{ll}	
		\mathbb{Z} & \mbox{for $(a,b)\in \Delta_{4-n}$ where $a \equiv n\hspace{-0.8em}\pmod{4}$ and $n-4\lfloor \frac{n}{2} \rfloor\leq a \leq n$,} \\
        \mathbb{Z}_2   & \mbox{for $(a,b)\in \Delta_{4-n}$ where $a \equiv n-2\hspace{-0.8em}\pmod{4}$ and $n-2-4\lfloor \frac{n-1}{2} \rfloor\leq a \leq n-6$,}\\
		\mathbb{Z} & \mbox{for $(a,b)\in \Delta_{-n}$ where $a \equiv n-2\hspace{-0.8em}\pmod{4}$ and $n-2-4\lfloor \frac{n-1}{2} \rfloor\leq a \leq n-6$,} \\	
       \mathbb{Z} & \mbox{for $(a,b)\in \Delta_{-n}$ and $(a,b)=(n,n)$ or $(-n,-3n)$},\\
		0           & \mbox{otherwise.}
	\end{array}
	\right.
	\]  
\end{theorem} 

Finally, the skein relation used to define the Kauffman bracket polynomial can be categorified by means of a long exact sequence. This sequence is known as the long exact sequence of Khovanov homology (LES) and it is shown below. For a detailed construccion of the LES see for instance \cite{Vir1, MV2}.

\begin{equation}\label{LES}
	\begin{split}
		\cdots \xrightarrow{\makebox[1cm]{}} H_{a+1,b+1}\left(\raisebox{-0.22cm}{\includegraphics[width=0.030\textheight]{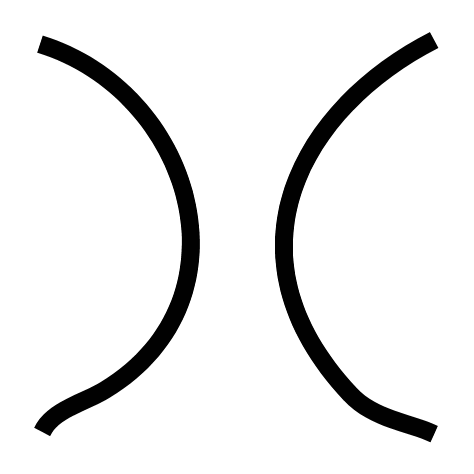}}\right) & \xrightarrow{\makebox[1cm]{\textcolor{blue}{$\alpha_{\ast}$}}} H_{a,b}\left(\raisebox{-0.22cm}{\includegraphics[width=0.030\textheight]{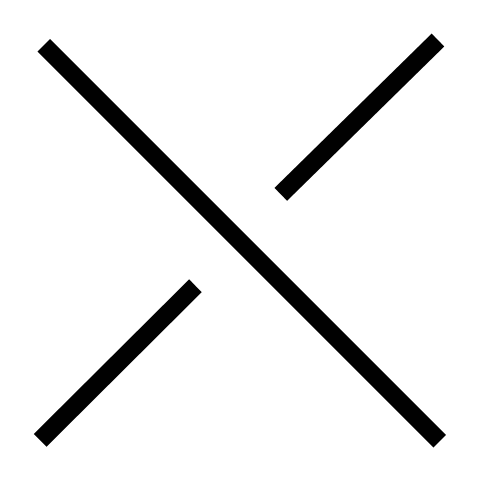}}\right)\xrightarrow{\makebox[1.3cm]{\textcolor{blue}{$\beta_{\ast}$}}}H_{a-1,b-1}\left(\raisebox{-0.22cm}{\includegraphics[width=0.030\textheight]{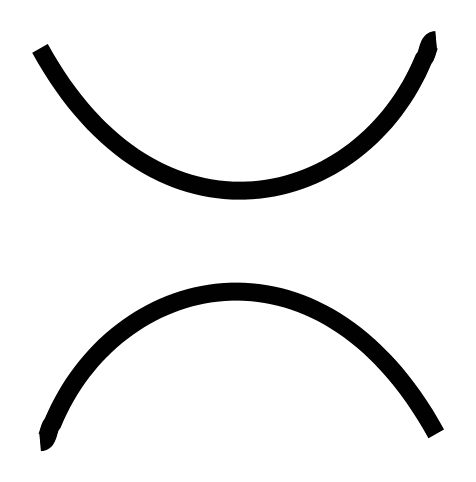}}\right) \\
		\xrightarrow{\makebox[2cm]{$  \textcolor{blue}{\left( \partial^{Conn}_{a,b} \right)_{\ast}}$}} H_{a-1,b+1}\left(\raisebox{-0.22cm}{\includegraphics[width=0.030\textheight]{"B-Smoothing"}}\right) & \xrightarrow{\makebox[1cm]{\textcolor{blue}{$\alpha_{\ast}$}}} H_{a-2,b}\left(\raisebox{-0.22cm}{\includegraphics[width=0.030\textheight]{"Crossing"}}\right)\xrightarrow{\makebox[1cm]{\textcolor{blue}{$\beta_{\ast}$}}}H_{a-3,b-1}\left(\raisebox{-0.22cm}{\includegraphics[width=0.030\textheight]{"A-Smoothing"}}\right) \\
		\xrightarrow{\makebox[2cm]{$  \textcolor{blue}{\left( \partial^{Conn}_{a,b} \right)_{\ast}}$}} H_{a-3,b+1}\left(\raisebox{-0.22cm}{\includegraphics[width=0.030\textheight]{"B-Smoothing"}}\right) & \xrightarrow{\makebox[1cm]{\textcolor{blue}{$\alpha_{\ast}$}}}H_{a-4,b}\left(\raisebox{-0.22cm}{\includegraphics[width=0.030\textheight]{"Crossing"}}\right)\xrightarrow{\makebox[1.3cm]{\textcolor{blue}{$\beta_{\ast}$}}} \cdots. \\
	\end{split}
\end{equation}


\section{Khovanov homology of some simple diagrams}\label{KhoSimpleDiag}

As we work with three-strand pretzel links $P(l,m,n)$, performing $A$- or $B$-smoothings at selected crossings often reduces the diagram to simpler pretzel links, namely one-strand pretzels $P(l)$ and two-strand pretzels $P(l,m)$. In most cases, these simplified link diagrams represent the unknot (possibly with Reidemeister I curls), the positive or negative Hopf link, a torus link of type $T(2,n)$, or a connected sum of such links. Accordingly, we summarize the corresponding Khovanov homology computations, in O. Viro's $(a,b)$-bigrading for framed link diagrams, in the following propositions.\\

Let $\pmb{\bigcirc}^{n}$ and $\pmb{\bigcirc}^{-n}$ denote the diagrams of the unknot obtained by introducing Reidemeister I $n$ positive and $n$ negative curls, respectively. Let $D_h = $ \raisebox{-2.2ex}{\includegraphics[width=0.06\linewidth]{"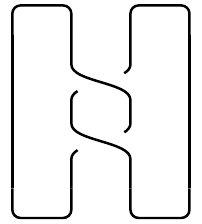"}} be the left Hopf framed link.
\vfill
\begin{proposition}
\label{kh_unknot}
For $n \geq 0$ and $a,b \in \ZZ$,
    $$H_{a,b}(\pmb{\bigcirc}^{n})=\left\{   \begin{array}{ll}	
		\mathbb{Z} & \mbox{for $(a,b)=(n,3n\pm 2)$,} \\
		0           & \mbox{otherwise.}
	\end{array}
	\right.$$\\ \mbox{}
    $$H_{a,b}(\pmb{\bigcirc}^{-n})=\left\{   \begin{array}{ll}	
		\mathbb{Z} & \mbox{for $(a,b)=(-n,-3n\pm2)$,} \\
		0           & \mbox{otherwise.}
	\end{array}
	\right.$$
\end{proposition}
\begin{proof}
    Applying the long exact sequence (\ref{LES}) and Theorem \ref{torus_thm} to the torus knot $T(2,m)$, we obtain, after performing a $B$-smoothing at a crossing, a diagram of the unknot with framing $1-m$, which we denote by $\pmb{\bigcirc}^{1-m}$. If we let $m=1-n$ we get the result. See \cite{MV2}.
\end{proof}
\begin{proposition}\label{kh_hopf} For $a,b \in \ZZ$,
    $$H_{a,b}\left(\raisebox{-2.2ex}{%
    \includegraphics[width=0.06\linewidth]{"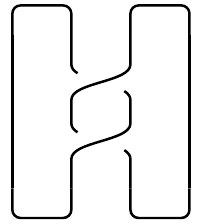"}}\right)=\left\{   \begin{array}{ll}	
		\mathbb{Z} & \mbox{for $(a,b)\in \Delta_{\pm 2}$ where $a =\pm 2$,} \\
		0           & \mbox{otherwise.}
	\end{array}
	\right.$$\\ \mbox{}
    $$H_{a,b}\left(\raisebox{-2.2ex}{%
    \includegraphics[width=0.06\linewidth]{"hopfL.pdf"}}\right)=\left\{   \begin{array}{ll}	
		\mathbb{Z} & \mbox{for $(a,b)\in \Delta_{\pm 2}$ where $a =\pm 2$,} \\
		0           & \mbox{otherwise.}
	\end{array}
	\right.$$
    That is, the supporting set for the unoriented framed Hopf link is the set $\{(-2,-6),(-2,-2),(2,2),(2,6)\}$ and each nonzero group is equal to $\ZZ$.
\end{proposition}
\begin{proof}
    The knot diagrams are those of $T(2,2)$ and its mirror image. Apply  Theorem \ref{torus_thm}, or alternatively, see for instance \cite{MV2}.
\end{proof}

\begin{figure}[t]
    \centering
\includegraphics[scale=0.68]{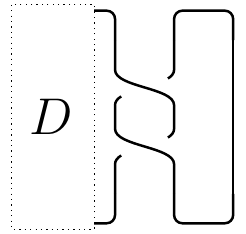} \qquad
\includegraphics[scale=0.68]{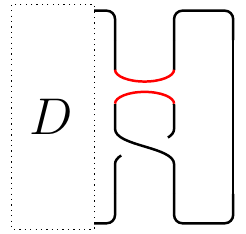} \qquad
\includegraphics[scale=0.68]{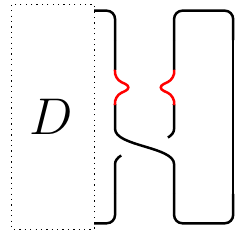}
    \caption{Diagram of $D\#D_h$ with its $A,B$-smoothings at the top crossing of the Hopf summand.}
    \label{fig:hopf_link_sum}
\end{figure}

In \cite{AP} it is shown that the following sequence is exact:
\[
0 \xrightarrow{\hspace{1cm}} H_{a+2,b+4}(D)
\xrightarrow[\hspace{1cm}]{\alpha_h}
H_{a,b}(D\#D_h)
\xrightarrow[\hspace{1cm}]{\beta_h}
H_{a-2,b-4}(D)
\xrightarrow{\hspace{1cm}} 0,
\]

\noindent where $D\#D_h$ is the connected sum of the link with diagram $D$ and the Hopf link $D_h$. This was accomplished by using the long exact sequence (\ref{LES}) and showing that the connecting homomorphisms $\left( \partial^{Conn}_{a,b} \right)_{\ast}$ are 0. Figure \ref{fig:hopf_link_sum} illustrates the $A,B$-smoothings utilized in \cite{AP}. They further  show that the sequence splits, which yields $H_{a,b}(D\#D_h) = H_{a+2,b+4}(D) \oplus H_{a-2,b-4}(D).$ Using this fact and Propositions \ref{kh_unknot} and \ref{kh_hopf}, we get the following corollary.

\begin{corollary}\label{coro_ODh}
  For $n>0$ and $a,b \in \ZZ$,
$$H_{a,b}(\pmb{\bigcirc}^{n}\#D_h) = \left\{   \begin{array}{ll}	
		\mathbb{Z} & \mbox{for $(a,b)\in \Delta_{n\pm 2}$ where $a =n\pm 2$,} \\
		0           & \mbox{otherwise.}
	\end{array}
	\right.$$\\ \mbox{}
$$H_{a,b}(\pmb{\bigcirc}^{-n}\#D_h) = \left\{   \begin{array}{ll}	
		\mathbb{Z} & \mbox{for $(a,b)\in \Delta_{-n \pm 2}$ where $a =-n \pm 2$,} \\
		0           & \mbox{otherwise.}
	\end{array}
	\right.$$
    \end{corollary}

That is, the supporting sets for the diagrams $\pmb{\bigcirc}^{n}\#D_h$ and $\pmb{\bigcirc}^{-n}\#D_h$ are the sets \[\{(n-2,3n-6),(n-2,3n-2),(n+2,3n+2),(n+2,3n+6)\}\] and\[\{(-n-2,-3n-6),(-n-2,-3n-2),(-n+2,-3n+2),(-n+2,-3n+6)\},\] respectively, and each nonzero group is equal to $\ZZ$. Among other things, this last statement implies that the support of the KH of the diagram $\pmb{\bigcirc}^{-(n-1)}\#D_h$ is exactly the set \[\{(-n-1,-3n-3), (-n-1,-3n+1), (-n+3,-3n+5), (-n+3,-3n+9)\}\] and each homology group for these gradings is equal to $\ZZ$.

\section{A Family of Pretzel Links}\label{pretzels}

\begin{figure}
    \centering
    \[\begin{array}{ccc}
     \includegraphics[scale=0.7]{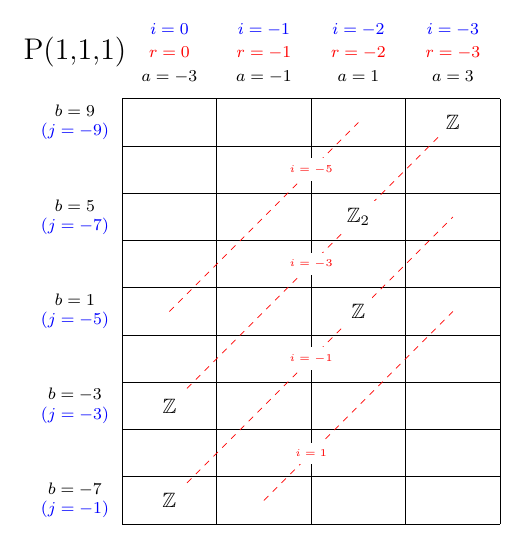}&&\includegraphics[scale=0.7]{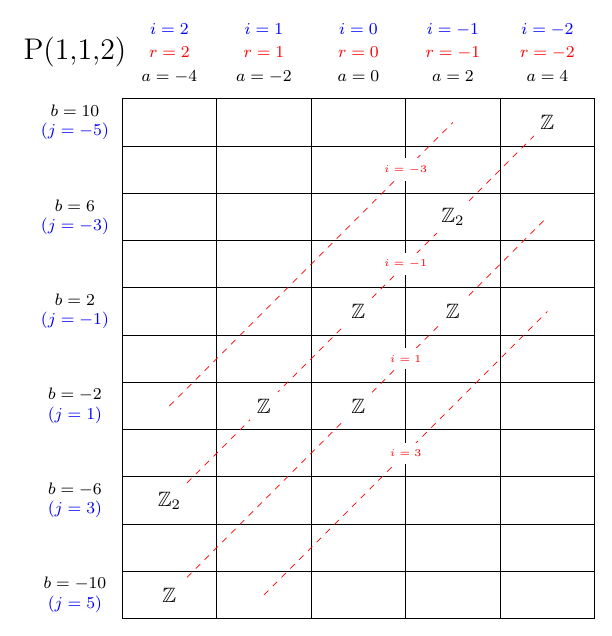}\\
     &&\\
     &&\\
     \includegraphics[scale=0.6]{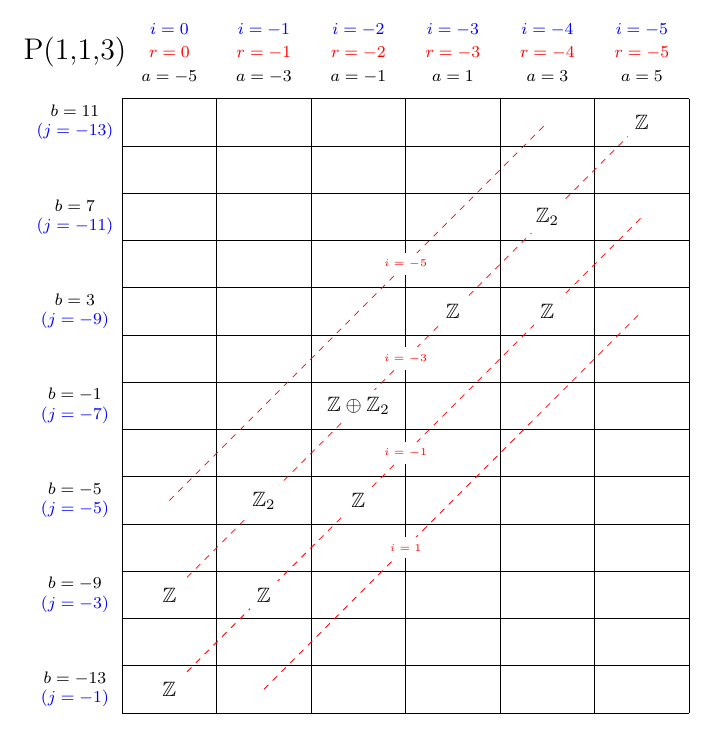}&&\includegraphics[scale=0.6]{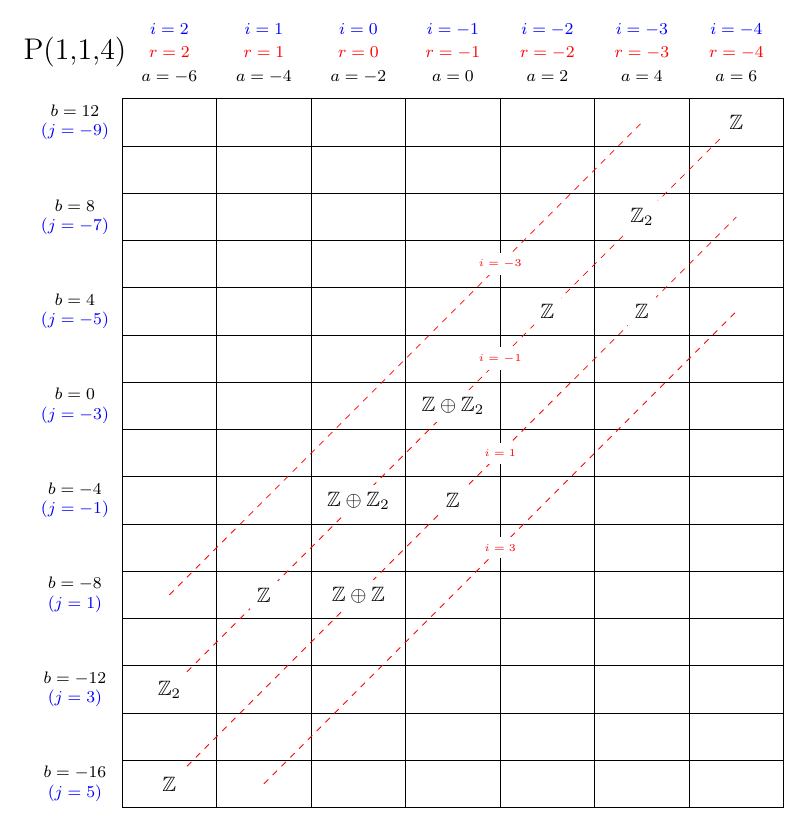}
\end{array}\]
    \caption{Khovanov homology of the pretzel knots $P(1,1,1)$, $P(1,1,2)$, $P(1,1,3)$ and $P(1,1,4)$, highlighting several bigradings found in the literature.
}
    \label{fig:kh_p111_p114}
\end{figure}

\begin{figure}[h]
\centering
\begin{subfigure}{0.2\textwidth}
    \includegraphics[width=\textwidth]{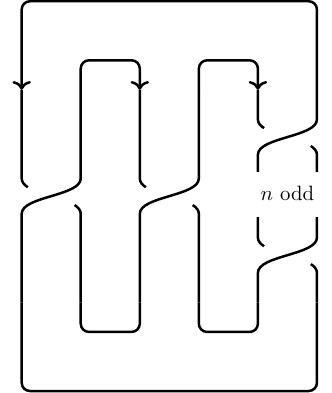}
    \caption{$P(1,1,n \ \mathrm{odd})$}
    \label{fig:first}
\end{subfigure}
\quad \quad \quad
\begin{subfigure}{0.2\textwidth}
    \includegraphics[width=\textwidth]{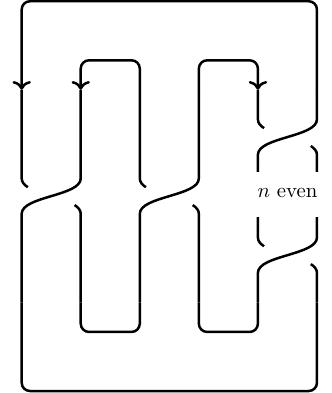}
    \caption{$P(1,1,n \ \mathrm{even})$}
    \label{fig:second}
\end{subfigure}
        
\caption{Default orientation of the pretzel diagrams $P(1,1,n)$.}
\label{fig:orient}
\end{figure}

The Khovanov homology for the first four pretzel knots $P(1,1,1)=3_1$ the trefoil knot, $P(1,1,2)=4_1$ the Figure-eight knot, $P(1,1,3)=5_2$ the Five-crossing twist knot and $P(1,1,4)=6_1$ the Stevedore knot, has been computed in several papers, see \cite{BN} and \cite{BM}, for instance. We present the results in tables that combine the three gradings $(i,j)$, $(a,b)$ and $(r,i)$ mentioned in Subsection \ref{grad_conventions}.
\begin{example}\label{eg_p111_p112}
    The Khovanov homology groups for the pretzel knots $P(1,1,1)$, $P(1,1,2)$, $P(1,1,3)$ and $P(1,1,4)$ are given in Figure \ref{fig:kh_p111_p114}. In blue  we have M. Khovanov's and E. S. Lee's \textcolor{blue}{$(i,j)$} grading, in black  we have O. Viro's $(a,b)$ grading and in red  we have the \textcolor{red}{$(r,i)$} grading as in the Knot Atlas. Also, the blue \textcolor{blue}{$j$}, the quantum grading, is the same as the one in the Knot Atlas. Using our default orientations, see Figure \ref{fig:orient}, the writhes of $P(1,1,1)$ and $P(1,1,2)$ are $w=-3$ and $w=0$, respectively. Similarly, the writhes of $P(1,1,3)$ and $P(1,1,4)$ are $w=-5$ and $w=-2$, respectively.
\end{example}

The following result which determines the circles in a Kauffman state is proven in \cite{HM}.

\begin{proposition}
    \label{Lemma4.3_Alan}
Let $v_1$ and $v_2$ denote the crossings in the first and second columns, respectively, of the pretzel link $D=P(1,1,n)$, where $n>1$ is a positive integer. The number of circles in the state $s$, $|D_s|$, is determined by the number of $B$-markers (or smoothings) in $s$ as follows.

\begin{enumerate}
\renewcommand{\labelenumi}{(\roman{enumi})}
       \item If $|s^{-1}(B)|=0$, then $|D_s|=3$.
       \item If $|s^{-1}(B)|=1$, then $|D_s|=2$.
       \item If $s(v_1)=B$ or $s(v_2)=B$ with $|s^{-1}(B)|>1$, then $|D_s|=|s^{-1}(B)|-1$.
       \item If $s(v_1) \neq B$ and $s(v_2) \neq B$ with $|s^{-1}(B)|>1$, then $|D_s|=|s^{-1}(B)|+1$.
   \end{enumerate}
\end{proposition}

\subsection{Enhanced states notation convention for pretzel diagrams}\label{eks_notation_pretzels}
\begin{figure}[ht]
    \centering
\includegraphics[scale=0.40]{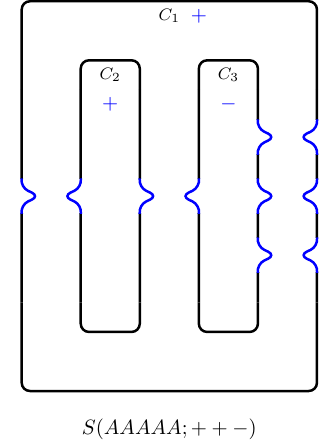} \qquad
\includegraphics[scale=0.40]{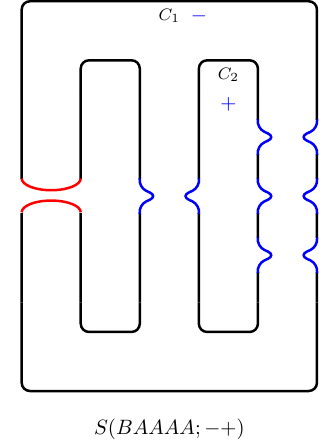} \qquad
\includegraphics[scale=0.40]{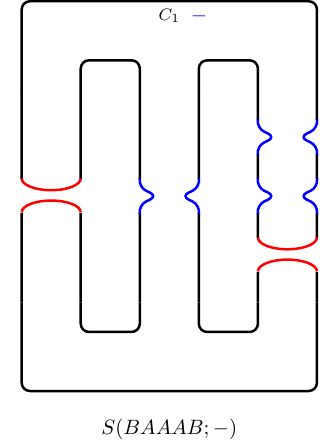} \qquad
\includegraphics[scale=0.40]{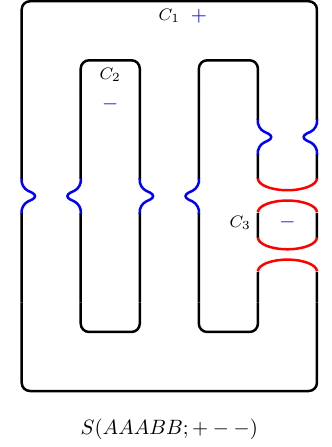}\\
\mbox{}\\
\includegraphics[scale=0.40]{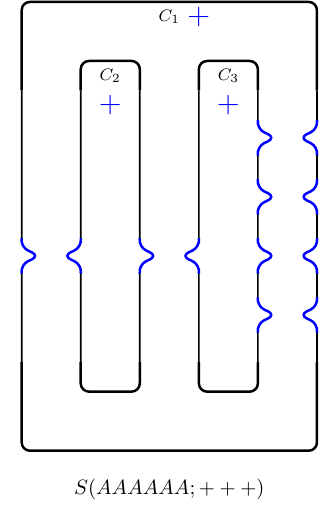} \qquad
\includegraphics[scale=0.40]{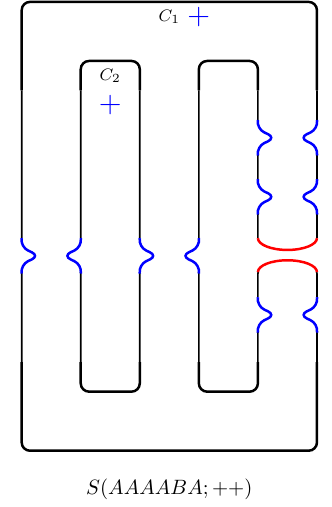} \qquad
\includegraphics[scale=0.40]{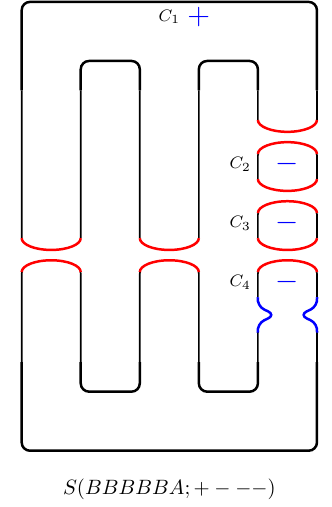} \qquad
\includegraphics[scale=0.40]{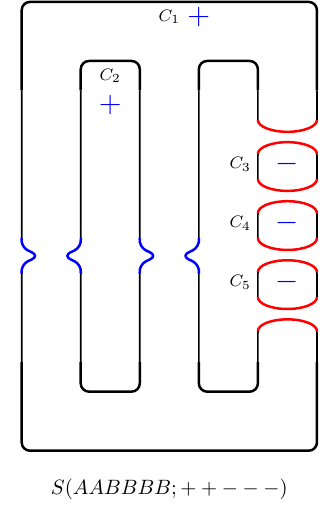}
    \caption{Examples of the EKS nomenclature for the pretzel knots $P(1,1,3)$ (top row) and $P(1,1,4)$ (bottom row) .}
    \label{fig:EKS_notation}
\end{figure}

In light of Proposition \ref{Lemma4.3_Alan}, we introduce the following notation for the enhanced Kauffman states associated with the pretzel diagram $D=P(1,1,n)$, where $n>1$. Let $S=S(s;\varepsilon)$ be an enhanced state, where $s$ denotes the associated Kauffman state and $\varepsilon$ the corresponding sign assignment on the circles of $D_s$. We encode the map
\[
 s:\{v_1,v_2,\dots,v_{n+2}\}\longrightarrow \{A,B\}
\]
by a sequence of $A$'s and $B$'s. Here, $v_1$ and $v_2$ are as in Proposition \ref{Lemma4.3_Alan}, and the remaining third column crossings are ordered from top to bottom. Similarly, we encode the map
\[
 \varepsilon:\{C_1,C_2,\dots,C_{|D_s|}\}\longrightarrow \{+,-\}.
\]
as a sequence of (+) and (-) signs, where the circles $C_i \in D_s$ are ordered from top to bottom, with ties resolved from left to right (see Figure \ref{fig:EKS_notation}). To establish this ordering, we first apply an ambient isotopy to the projection diagram $D$, positioning the vertices $v_1$ and $v_2$ below $v_{n+2}$. This adjustment is particularly useful for large values of $n$. In particular, consider a Kauffman state $s$ satisfying $s(v_1)=s(v_2)=B$. If $|s^{-1}(B)|\geq 3$, the corresponding $B$-smoothings produce two circles, $C_{\alpha}$ and $C_{\beta}$, which we wish to place first and last, respectively, in the ordering of the $|s^{-1}(B)|-1$ circles. Thus, $C_{\alpha}=C_1$ and $C_{\beta}=C_{|s^{-1}(B)|-1}$, as in case (iii) of Proposition \ref{Lemma4.3_Alan} (see the third enhanced Kauffman state in the bottom row of Figure \ref{fig:EKS_notation}).\\

Notice that, for a given $n>1$, there are four types of enhanced Kauffman states (EKSs), corresponding to cases \((i)\)–\((iv)\) in Proposition \(\ref{Lemma4.3_Alan}\), distinguished by the number of \(B\)-markers, \(|s^{-1}(B)|\), and their location in the sequence $s(v_1),s(v_2),\dots,s(v_{n+2})$. For example, consider the case $n=3$ and four possible enhanced Kauffman states, $S_1=S(AAAAA;++-)$, $S_2=S(BAAAA;-+)$, $S_3=S(BAAAB;-)$ and $S_4=S(AAABB;+--)$ as shown in the top row of Figure \ref{fig:EKS_notation}. The bidegree of each enhanced Kauffman state can be easily determined from the notation. For $S_4=S(AAABB;+--)$ we have, $a=\sigma(s_4)=\sigma(AAABB)=3-2=1$ and $b=\sigma(s_4)+2 \tau(S_4)=1+2(1-2)=-1$. Similarly, for the case $n=4$, we show four possible enhanced Kauffman states, $S_5=S(AAAAAA;+++)$, $S_6=S(AAAABA;++)$, $S_7=S(BBBBBA;+---)$ and $S_8=S(AABBBB;++---)$ in the bottom row of Figure \ref{fig:EKS_notation}. Again, given the notation, we can determine the bidegree. For $S_7=S(BBBBBA;+---)$ we have, $a=\sigma(s_7)=\sigma(BBBBBA)=1-5=-4$ and $b=\sigma(s_7)+2 \tau(S_7)=-4+2(1-3)=-8$. Thus, every EKS associated with the pretzel diagram $D=P(1,1,n)$ belongs to exactly one of the four collections (i)--(iv) described below.

\begin{enumerate}
\renewcommand{\labelenumi}{(\roman{enumi})}
       \item $S=S(s;\varepsilon)=S(\underbrace{AA\cdots A}_{n+2};\varepsilon(C_1) \varepsilon(C_2) \varepsilon(C_3))$.
       \item $S=S(s;\varepsilon)=S(s_k;\varepsilon(C_1) \varepsilon(C_2))$, where $k \in \{1,2,\dots n+2\}$ and $s_k(v_k)=B$ and where $s_k(v_i)=A$ for all $i \neq k$.
       \item $S=S(s;\varepsilon)=\left\{   \begin{array}{ll}	
		S(BA\  s(v_3)\cdots s(v_{n+2});\varepsilon(C_1) \cdots \varepsilon(C_{|s^{-1}(B)|-1})) &  \\
		S(AB\  s(v_3)\cdots s(v_{n+2});\varepsilon(C_1) \cdots \varepsilon(C_{|s^{-1}(B)|-1})) & \\
        S(BB\  s(v_3)\cdots s(v_{n+2});\varepsilon(C_1) \cdots \varepsilon(C_{|s^{-1}(B)|-1})) &
        \end{array}\right.$.
       \item $S=S(s;\varepsilon)=S(AA\  s(v_3)\cdots s(v_{n+2});\varepsilon(C_1) \cdots \varepsilon(C_{|s^{-1}(B)|+1}))$, where $|s^{-1}(B)|>1$.
   \end{enumerate}

\subsection{Enhanced states notation for chains near the bidegree (\textit{a,b})\ =\ (\textit{-n}+2,-3\textit{n}+8)}\label{eks_-n+2_-3n+8}
 Throughout this section, we assume that $n \geq 3$. The notation previously introduced applies to any enhanced Kauffman state $S$ associated with the pretzel link diagram $D=P(1,1,n)$. We now introduce further abbreviations and notation for enhanced Kauffman states in three specific bidegrees, namely $(-n+4,-3n+8)$, $(-n+2,-3n+8)$, and $(-n,-3n+8)$. Consider the chain sequence: 
\[
\begin{tikzcd}[row sep=large]
\cdots \arrow{r}{\partial}& \mathcal{C}_{-n+4,-3n+8}(D) \arrow{r}{\partial} &\mathcal{C}_{-n+2,-3n+8}(D)  \arrow{r}{\partial} &\mathcal{C}_{-n,-3n+8}(D) \arrow{r}{\partial} &\cdots  . 
  \end{tikzcd}
\]
Let,
$$\mathcal{S}^{\prime \prime}:=\mathcal{S}^{\prime \prime}_{-n+4,-3n+8}:=\mathcal{S}_{-n+4,-3n+8}(D)=\left\lbrace  S \ \in \ EKS \ \mid \  a=-n+4, \  b=-3n+8 \right\rbrace, $$

$$\mathcal{S}:=\mathcal{S}_{-n+2,-3n+8}:=\mathcal{S}_{-n+2,-3n+8}(D)=\left\lbrace  S \ \in \ EKS \ \mid \  a=-n+2, \  b=-3n+8 \right\rbrace , \ \mathrm{and} $$

$$\mathcal{S}^{\prime}:=\mathcal{S}^{\prime}_{-n,-3n+8}:=\mathcal{S}_{-n,-3n+8}(D)=\left\lbrace  S \ \in \ EKS \ \mid \  a=-n, \  b=-3n+8 \right\rbrace, $$ be the basis elements of each of the groups $\mathcal{C}_{-n+4,-3n+8}(D)$, $\mathcal{C}_{-n+2,-3n+8}(D)$ and $\mathcal{C}_{-n,-3n+8}(D)$, respectively.

\ 

\noindent\textbf{EKSs with bigrading (\textit{-n}+4,-3\textit{n}+8)}:\\ Consider the chain group $\mathcal{C}_{-n+4,-3n+8}(D)$ and its basis $\mathcal{S}^{\prime \prime}$. Since the diagram $D$ has $n+2$ crossings, any enhanced Kauffman state $S^{\prime \prime}=S^{\prime \prime}(s^{\prime \prime};\varepsilon^{\prime \prime})$ that is in $\mathcal{S}^{\prime \prime}$,  satisfies the following system of equations:    
\begin{equation}
\label{eq:bidegree_syst1}
\begin{aligned}
\sigma(s^{\prime \prime})&= -n+4 \\
\sigma(s^{\prime \prime})+2\tau(S^{\prime \prime})&= -3n+8\\
|(s^{\prime \prime})^{-1}(A)|-|(s^{\prime \prime})^{-1}(B)|&= -n+4\\
|(s^{\prime \prime})^{-1}(A)|+|(s^{\prime \prime})^{-1}(B)|&= n+2.
\end{aligned}
\end{equation}

Thus, $\tau(S^{\prime \prime})=-n+2$, $|(s^{\prime \prime})^{-1}(A)|=3$ and $|(s^{\prime \prime})^{-1}(B)|=n-1$. This implies that such states have exactly three $A$-smoothings and exactly $n-1$ $B$-smoothings. By Proposition \ref{Lemma4.3_Alan}, since $|(s^{\prime \prime})^{-1}(B)| \geq 2$, there are only two types of enhanced Kauffman states in this bidegree, namely:
\[EKS_1^{\prime \prime}=\{S^{\prime \prime}(s^{\prime \prime};\varepsilon^{\prime \prime}) \ | \ s^{\prime \prime}(v_1)=s^{\prime \prime}(v_2)=A \mathrm{\ and\ } |D_{s^{\prime \prime}}|=n  \}\]
and
\[EKS_2^{\prime \prime}=\{S^{\prime \prime}(s^{\prime \prime};\varepsilon^{\prime \prime}) \ | \ s^{\prime \prime}(v_1)=B \mathrm{\ or\ } s^{\prime \prime}(v_2)=B \mathrm{\ and\ } |D_{s^{\prime \prime}}|=n-2\}.\]

In this case, $\mathcal{S}^{\prime \prime}_{-n+4,-3n+8}(D)=\left\lbrace  S^{\prime \prime}(s^{\prime \prime};\varepsilon^{\prime \prime}) \ \in \ EKS \ \mid \  a=-n+4, \  b=-3n+8  \right\rbrace=EKS_1^{\prime \prime} \cup EKS_2^{\prime \prime} .$ \\

If $S^{\prime \prime}(s^{\prime \prime};\varepsilon^{\prime \prime}) \in EKS_1^{\prime \prime}$, then $\varepsilon^{\prime \prime}$ satisfies the following equations:
\begin{equation}
\label{eq:epsilon_syst1}
\begin{aligned}
\tau(S^{\prime \prime})&=|(\varepsilon^{\prime \prime})^{-1}(+)|-|(\varepsilon^{\prime \prime})^{-1}(-)|=-n+2\\
|D_{s^{\prime \prime}}|&=|(\varepsilon^{\prime \prime})^{-1}(+)|+|(\varepsilon^{\prime \prime})^{-1}(-)|=n.
\end{aligned}
\end{equation}

Thus, for $S^{\prime \prime}(s^{\prime \prime};\varepsilon^{\prime \prime}) \in EKS_1^{\prime \prime}$, $|(\varepsilon^{\prime \prime})^{-1}(+)|=1$ and $|(\varepsilon^{\prime \prime})^{-1}(-)|=n-1$. \\

Similarly, if $S^{\prime \prime}(s^{\prime \prime};\varepsilon^{\prime \prime}) \in EKS_2^{\prime \prime}$, then $\varepsilon^{\prime \prime}$ satisfies the following equations:
\begin{equation}
\label{eq:epsilon_syst2}
\begin{aligned}
\tau(S^{\prime \prime})&=|(\varepsilon^{\prime \prime})^{-1}(+)|-|(\varepsilon^{\prime \prime})^{-1}(-)|=-n+2\\
|D_{s^{\prime \prime}}|&=|(\varepsilon^{\prime \prime})^{-1}(+)|+|(\varepsilon^{\prime \prime})^{-1}(-)|=n-2.
\end{aligned}
\end{equation}

Thus, for $S^{\prime \prime}(s^{\prime \prime};\varepsilon^{\prime \prime}) \in EKS_2^{\prime \prime}$, $|(\varepsilon^{\prime \prime})^{-1}(+)|=0$ and $|(\varepsilon^{\prime \prime})^{-1}(-)|=n-2$. Since there are $n$ Kauffman states $s^{\prime \prime}$ having $A$-smoothings at $v_1$ and $v_2$, together with a third $A$-smoothing chosen from among the remaining $n$ crossings and since there are $n$ ways to assign exactly one $(+)$ sign to the $n$ circles of $D_s$, we obtain $|EKS_1^{\prime \prime}|=n \cdot n= n^2$.

\ 

Since there are $\binom{n}{n-2}+\binom{n}{n-3}+\binom{n}{n-2}=\binom{n}{n-2}+\binom{n+1}{n-2}$ Kauffman states $s$ satisfying $s(v_1)=B \mathrm{\ or\ } s(v_2)=B$, and since for each such state there is only $1$ way of assigning  $(-)$ signs to all of the $n-2$ circles of $D_s$, we obtain \[|EKS_2^{\prime \prime}|=\left[\binom{n}{n-2}+\binom{n+1}{n-2}\right] \cdot 1=\binom{n}{n-2}+\binom{n+1}{n-2}.\] This implies that $|\mathcal{S^{\prime \prime}}_{-n+4,-3n+8}(D)|=|EKS_1^{\prime \prime}|+|EKS_2^{\prime \prime}|=n^2+\binom{n}{n-2}+\binom{n+1}{n-2}.$

\ 

By the above discussion,  $S^{\prime \prime} \in EKS_1^{\prime \prime}$ is characterized by the position of the third $A$-smoothing at one of the crossings $\{v_3, \dots, v_{n+2}\}$ and the position of the only $(+)$ sign at one of the $n$ circles in $D_{s^{\prime \prime}}$. Thus, for the bidegree $(-n+4,-3n+8)$, we will denote $S^{\prime \prime} \in EKS_1^{\prime \prime}$ as $S^{\prime \prime}=S^{\prime \prime}(i;j)$, where $i \in \{3, \dots, n+2\}$ indicates the position of the third $A$-smoothing and $j \in \{1,\dots,n\}$ indicates the position of the only $(+)$ sign in the circles sign assignment. There are $n^2$ enhanced Kauffman states of the type $S^{\prime \prime}=S^{\prime \prime}(i;j)$. We emphasize that this notation is specific to the bidegree $(-n+4,-3n+8)$ and that its meaning depends on the value of $n$. Strictly speaking, the notation should explicitly indicate its dependence on $n$, as in $S^{\prime\prime}_{(n)}(i;j)$. However, for simplicity, we will omit the subscript $(n)$ whenever its value is clear from the context, just as we do with the differential $\partial=\partial_{a,b}=\partial_{-n+4,-3n+8}$. For instance, when $n=5$, we have
\[
\begin{aligned}
S^{\prime\prime}(4;3)
    &= S^{\prime\prime}(AABABBB;--+--),\\
S^{\prime\prime}(7;2)
    &= S^{\prime\prime}(AABBBBA;-+---).
\end{aligned}
\]
In contrast, when $n=6$, the same notation represents
\[
\begin{aligned}
S^{\prime\prime}(4;3)
    &= S^{\prime\prime}(AABABBBB;--+---),\\
S^{\prime\prime}(7;2)
    &= S^{\prime\prime}(AABBBBAB;-+----).
\end{aligned}
\]
Hence, the enhanced Kauffman states in the first pair could be denoted more precisely by $S^{\prime\prime}_{(5)}(4;3)$ and $S^{\prime\prime}_{(5)}(7;2)$, while those in the second pair could be denoted by $S^{\prime\prime}_{(6)}(4;3)$ and $S^{\prime\prime}_{(6)}(7;2)$, respectively.

\ 

Finally, in the general case, the notation $S^{\prime\prime}(i;j)$ is defined by
\[
S^{\prime\prime}(i;j)
=
S^{\prime\prime}\bigl(
AAB\cdots B
\statepos{\ A\ }{i}
B\cdots B
\,;\,
-\cdots-
\statepos{+}{j}
-\cdots-
\bigr),
\]
where the Kauffman state is encoded by a word of length $n+2$ in the alphabet $\{A,B\}$, and the sequence of signs determined by $\varepsilon^{\prime\prime}$ has length $n$. Analogously, by the above discussion,  $S^{\prime \prime} \in EKS_2^{\prime \prime}$ is characterized by the position of the three $A$-smoothings only, since all the circles in $D_{s^{\prime \prime}}$ are assigned a $(-)$ sign. Thus, for the bidegree $(-n+4,-3n+8)$, we will denote $S^{\prime \prime} \in EKS_2^{\prime \prime}$ as $S^{\prime \prime}=S^{\prime \prime}(i,j,k;*)$, where $1\leq i < j <k \leq n+2$ and where the pair $(i,j)=(1,2)$ never occurs since we must have at least one $B$-smoothing in one of the first two vertices $v_1,v_2$. Summarizing, $$\mathcal{S}^{\prime \prime}_{-n+4,-3n+8}(D)=EKS_1^{\prime \prime} \cup EKS_2^{\prime \prime}=\{S^{\prime\prime}(i;j)\}_{(i,j)\in \Lambda_1} \cup \{S^{\prime \prime}(i,j,k;*)\}_{(i,j,k)\in \Lambda_2} ,$$
where $\Lambda_1=\{3, \dots, n+2\} \times \{1, \dots, n\}$ and $\Lambda_2=\{(i,j,k) \ | \ 1\leq i < j <k \leq n+2, \ (i,j)\neq (1,2)\}.$

\ 

\noindent\textbf{EKSs with bigrading (\textit{-n}+2,-3\textit{n}+8)}: \\
Consider the chain group $\mathcal{C}_{-n+2,-3n+8}(D)$ and its basis $\mathcal{S}$. Since the diagram $D$ has $n+2$ crossings, any enhanced Kauffman state $S=S(s;\varepsilon)$ that is in $\mathcal{S}$,  satisfies the following system of equations:  
\begin{equation}
\label{eq:bidegree_syst2}
\begin{aligned}
\sigma(s)&= -n+2 \\
\sigma(s)+2\tau(S)&= -3n+8\\
|s^{-1}(A)|-|s^{-1}(B)|&= -n+2\\
|s^{-1}(A)|+|s^{-1}(B)|&= n+2.
\end{aligned}
\end{equation}
Thus, $\tau(S)=-n+3$, $|s^{-1}(A)|=2$ and $|s^{-1}(B)|=n$. By Proposition \ref{Lemma4.3_Alan}, since $|s^{-1}(B)| \geq 3$, there are only two types of enhanced Kauffman states in this bidegree, namely:
\[EKS_1=\{S(s;\varepsilon) \ | \ s(v_1)=s(v_2)=A \mathrm{\ and\ } |D_s|=n+1  \}\]
and
\[EKS_2=\{S(s;\varepsilon) \ | \ s(v_1)=B \mathrm{\ or\ } s(v_2)=B \mathrm{\ and\ } |D_s|=n-1\}.\]
In this case, $\mathcal{S}_{-n+2,-3n+8}(D)=\left\lbrace  S(s;\varepsilon) \ \in \ EKS \ \mid \  a=-n+2, \  b=-3n+8  \right\rbrace=EKS_1 \cup EKS_2$. 

\ 

If $S(s;\varepsilon) \in EKS_1$, then $\varepsilon$ satisfies the following equations:
\begin{equation}
\label{eq:epsilon_syst}
\begin{aligned}
\tau(S)&=|\varepsilon^{-1}(+)|-|\varepsilon^{-1}(-)|=-n+3\\
|D_s|&=|\varepsilon^{-1}(+)|+|\varepsilon^{-1}(-)|=n+1.
\end{aligned}
\end{equation}

Thus, for $S(s;\varepsilon) \in EKS_1$, $|\varepsilon^{-1}(+)|=2$ and $|\varepsilon^{-1}(-)|=n-1$. Since there is a unique Kauffman state $s$ with exactly two $A$-smoothings, occurring at the crossings $v_1$ and $v_2$, and since there are $\binom{n+1}{2}$ ways to assign exactly two $(+)$ signs to the $n+1$ circles of $D_s$, we obtain: \[|EKS_1|=1 \cdot \binom{n+1}{2}= \binom{n+1}{2}.\]

\ 

Similarly, if $S(s;\varepsilon) \in EKS_2$, then $\varepsilon$ satisfies the following equations:
\begin{equation}
\label{eq:epsi_syst}
\begin{aligned}
\tau(S)&=|\varepsilon^{-1}(+)|-|\varepsilon^{-1}(-)|=-n+3\\
|D_s|&=|\varepsilon^{-1}(+)|+|\varepsilon^{-1}(-)|=n-1.
\end{aligned}
\end{equation}

Thus, for $S(s;\varepsilon) \in EKS_2$, $|\varepsilon^{-1}(+)|=1$ and $|\varepsilon^{-1}(-)|=n-2$.
Since there are $2n+\binom{n}{2}=\frac{n(n+3)}{2}$ Kauffman states $s$ satisfying $s(v_1)=B \mathrm{\ or\ } s(v_2)=B$ with exactly two $A$-smoothings, and since for each such state there are $n-1$ ways of assigning exactly one $(+)$ sign to the $n-1$ circles of $D_s$, we obtain: \[|EKS_2|=\left[\frac{n(n+3)}{2}\right] \cdot (n-1).\] This implies that $|\mathcal{S}_{-n+2,-3n+8}(D)|=|EKS_1|+|EKS_2|=\binom{n+1}{2}+\left[\frac{n(n+3)}{2}\right] \cdot (n-1)=\frac{n(n^2+3n-2)}{2}.$ 

\

By the above discussion, this time for the bidegree $(-n+2,-3n+8)$,  $S \in EKS_1$ is characterized by the positions of the only two $(+)$ signs at the $n+1$ circles in $D_{s}$. Thus, for this bidegree, we will denote $S \in EKS_1$ as $S=S(*;i,j)$, where $1\leq i<j\leq n+1$ indicates the positions of the two $(+)$ signs in the circles sign assignment. There are $\binom{n+1}{2}$ enhanced Kauffman states of the type $S=S(*;i,j)$. 
As we previously did, we emphasize that this notation is specific to the bidegree $(-n+2,-3n+8)$ and that its meaning depends on the value of $n$. Recall that the notation should explicitly indicate its dependence on $n$, as in $S_{(n)}(*;i,j)$. However, for simplicity, we will omit the subscript $(n)$ whenever its value is clear from the context. For instance, when $n=5$, we have
\[
\begin{aligned}
S(*;4,5)&= S(AABBBBB;---++-),\\
S(*;1,2)&= S(AABBBBB;++----).
\end{aligned}
\]
In contrast, when $n=6$, the same notation represents
\[
\begin{aligned}
S(*;4,5)&= S(AABBBBBB;---++--),\\
S(*;1,2)&= S(AABBBBBB;++-----).
\end{aligned}
\]

\ 

In the general case, the notation $S(*;i,j)$ is given by
\[
S(*;i,j)
=
S\bigl(
AA\overbrace{B\cdots B}^{n};\,
\overbrace{-\cdots-
\statepos{+}{i}
-\cdots-
\statepos{+}{j}
-\cdots-}^{n+1}
\bigr).
\]

Similarly, $S \in EKS_2$ is characterized by the positions of the two $A$-smoothings it has and by the position of the only $(+)$ sign at the $n-1$ circles in $D_{s}$. Thus, we will denote $S \in EKS_2$ as $S=S(i,j;k)$, where $1\leq i<j\leq n+2$ indicates the position of the two $A$-smoothings and $k$ indicates which of the circles in $|D_s|$ has been assigned the $(+)$ sign. There are $\left[\frac{n(n+3)}{2}\right] \cdot (n-1)$ enhanced Kauffman states of the type $S=S(i,j;k)$. For example, if $n=5$, \[S(2,7;1)= S(BABBBBA;+---) \qquad \mathrm{and} \qquad S(1,7;3)=S(ABBBBBA;--+-).\]

In the general case, the notation $S(i,j;k)$ is given by
\[
S(i,j;k)
=
S\bigl(
B\cdots B
\statepos{\ A\ }{i}
B\cdots B
\statepos{\ A\ }{j}
B\cdots B;\,
\overbrace{-\cdots-
\statepos{+}{k}
-\cdots-}^{n-1}
\bigr).
\]

\ 

\noindent\textbf{EKSs with bigrading (\textit{-n},-3\textit{n}+8)}:\\
Consider the chain group $\mathcal{C}_{-n,-3n+8}(D)$ and its basis $\mathcal{S}^{\prime}$. Since the diagram $D$ has $n+2$ crossings, any enhanced Kauffman state $S^{\prime}=S(s^{\prime};\varepsilon^{\prime})$ that is in $\mathcal{S}^{\prime}$,  satisfies the following system of equations:
\begin{equation}
\label{eq:bidegree_syst3}
\begin{aligned}
\sigma(s^{\prime})&= -n \\
\sigma(s^{\prime})+2\tau(S^{\prime})&= -3n+8\\
|(s^{\prime})^{-1}(A)|-|(s^{\prime})^{-1}(B)|&= -n\\
|(s^{\prime})^{-1}(A)|+|(s^{\prime})^{-1}(B)|&= n+2.
\end{aligned}
\end{equation}
Thus, $\tau(S^{\prime})=-n+4$, $|(s^{\prime})^{-1}(A)|=1$ and $|(s^{\prime})^{-1}(B)|=n+1$.  By Proposition \ref{Lemma4.3_Alan}, since $|(s^{\prime \prime})^{-1}(B)| \geq 4$ and since these enhanced Kauffman states have only one $A$-smoothing, there is only one type of enhanced Kauffman states in this bidegree, namely:
\[EKS^{\prime}=\{S^{\prime}(s^{\prime};\varepsilon^{\prime}) \ | \ s^{\prime}(v_1)=B \mathrm{\ or\ } s^{\prime}(v_2)=B \mathrm{\ and\ } |D_{s^{\prime}}|=n\}.\]

We obtain, after solving the corresponding systems with the $\tau(S^{\prime})$ and $|D_{s^{\prime}}|$ as in the previous bidegrees, that for $S^{\prime}=S^{\prime}(s^{\prime},\varepsilon^{\prime}) \in EKS^{\prime}$, $|(\varepsilon^{\prime})^{-1}(+)|=2$ and $|(\varepsilon^{\prime})^{-1}(-)|=n-2$. An enhanced Kauffman state satisfying these conditions must have exactly one \(A\)-smoothing, \(n+1\) \(B\)-smoothings, and \(n\) state circles, of which exactly two carry a positive sign and \(n-2\) carry a negative sign. We will denote these enhanced Kauffman states by $S^{\prime}=S^{\prime}(i;j,k)$ where $i \in \{1,2,\dots,n+2\}$ indicates the position of the only $A$-smoothing and $1\leq j<k\leq n$ where $j,k$ indicate the position of the two (+) signs.

\subsection{Differential computations for chains near the bidegree (\textit{a,b})\ =\ (\textit{-n}+2,-3\textit{n}+8)}\label{diff_computations}

We compute the differential, for $n=3$ and $n=4$, of some of the enhanced Kauffman states in the bases $\mathcal{S}^{\prime \prime}_{-n+4,-3n+8}(D)$ and $\mathcal{S}_{-n+2,-3n+8}(D)$.

For $n=3$, the bigrading is  $(a,b)=(-n+4,-3n+8)=(1,-1)$ and the differential of each $S^{\prime \prime} \in EKS_1^{\prime \prime} \subset \mathcal{S}^{\prime \prime}_{1,-1}(D)$ is given by:
\[
\begin{aligned}
\partial_{1,-1}(S^{\prime \prime}(3;1))&= S(1,3;1)+S(2,3;1)+S(*;1,3)\\
\partial_{1,-1}(S^{\prime \prime}(3;2))&= S(1,3;1)+S(2,3;1)+S(*;1,2)+S(*;2,3)\\
\partial_{1,-1}(S^{\prime \prime}(3;3))&= S(1,3;2)+S(2,3;2)+S(*;1,4)+S(*;3,4)\\
\partial_{1,-1}(S^{\prime \prime}(4;1))&= S(1,4;1)+S(2,4;1)-S(*;1,3)-S(*;1,4)\\
\partial_{1,-1}(S^{\prime \prime}(4;2))&= S(1,4;1)+S(2,4;1)-S(*;2,3)-S(*;2,4)\\
\partial_{1,-1}(S^{\prime \prime}(4;3))&= S(1,4;2)+S(2,4;2)-S(*;3,4)\\
\partial_{1,-1}(S^{\prime \prime}(5;1))&= S(1,5;1)+S(2,5;1)+S(*;1,4)\\
\partial_{1,-1}(S^{\prime \prime}(5;2))&= S(1,5;1)+S(2,5;1)+S(*;1,2)+S(*;2,4)\\
\partial_{1,-1}(S^{\prime \prime}(5;3))&= S(1,5;2)+S(2,5;2)+S(*;1,3)+S(*;2,4).
\end{aligned}
\]

 Notice that each result can be expressed as the sum of two formal linear combinations of basis elements: one consisting of elements in $EKS_1\subset\mathcal{S}_{-1,-1}(D)$, which we denote by $\hat{X}_n(i,j)$, for it will depend on $n$, and the other consisting of elements in $EKS_2\subset\mathcal{S}_{-1,-1}(D)$, which we denote by $\hat{Y}_n(i,j)$.  Thus, 

 \begin{equation}\label{diff_decomp}
\partial_{1,-1}(S^{\prime \prime}(i;j))=\hat{X}_n(i,j)+\hat{Y}_n(i,j)= \sum_{S \in EKS_1} x_S S + \sum_{S \in EKS_2} y_S S .
\end{equation}
Furthermore, we compute the differential of a particular chain of bidegree $(1,-1)$. Specifically, for $n=3$, consider the chain
\[
\alpha=\sum_{k=3}^{5}\left(S^{\prime\prime}(k;2)-S^{\prime\prime}(k;1)\right).
\]
By the linearity of the differential, we obtain

\begin{equation}\label{border3}
\begin{split}
\partial_{-n+4,-3n+8}(\alpha) &= \partial_{1,-1}\left(\sum_{k=3}^{5} S^{\prime \prime}(k;2)-S^{\prime \prime}(k;1)\right) \\
&= \partial_{1,-1}\left(S^{\prime \prime}(3;2)-S^{\prime \prime}(3;1)+S^{\prime \prime}(4;2)-S^{\prime \prime}(4;1)+S^{\prime \prime}(5;2)-S^{\prime \prime}(5;1)\right) \\
&= \left[S(1,3;1)+S(2,3;1)+S(*;1,2)+S(*;2,3)\right]\\
&\qquad - \left[S(1,3;1)+S(2,3;1)+S(*;1,3)\right]\\
&\qquad + \left[S(1,4;1)+S(2,4;1)-S(*;2,3)-S(*;2,4)\right]\\
&\qquad - \left[S(1,4;1)+S(2,4;1)-S(*;1,3)-S(*;1,4)\right]\\
&\qquad + \left[S(1,5;1)+S(2,5;1)+S(*;1,2)+S(*;2,4)\right]\\
&\qquad - \left[S(1,5;1)+S(2,5;1)+S(*;1,4)\right]\\
&=2S(*;1,2)=2S_1.
\end{split}
\end{equation}
Consider $D=P(1,1,3)$. If $S_1=S(*;1,2) \notin \operatorname{im}(\partial_{1,-1})$, then it is an element of order two in $\mathcal{C}_{-1,-1}(D)/\operatorname{im}(\partial_{1,-1})$. Furthermore, if $S_1 \in \operatorname{ker}(\partial_{-1,-1})$, then it is an element of order two in $H_{-1,-1}(D)$.

\ 

For $n=4$, the bigrading is  $(a,b)=(-n+4,-3n+8)=(0,-4)$ and the differential of each $S^{\prime \prime} \in EKS_2^{\prime \prime} \subset \mathcal{S}^{\prime \prime}_{0,-4}(D)$ is given by:

\[
\begin{aligned}
\partial(S^{\prime\prime}(1,3,4;*))
&=S(1,3;1)+S(1,3;2)+S(1,4;1)+S(1,4;2)
-S(3,4;1)-S(3,4;3)\\
\partial(S^{\prime\prime}(1,3,5;*))
&=-S(1,3;2)-S(1,3;3)+S(1,5;1)+S(1,5;2)
-S(3,5;1)-S(3,5;3)\\
\partial(S^{\prime\prime}(1,3,6;*))
&=S(1,3;1)+S(1,3;3)+S(1,6;1)+S(1,6;2)
-S(3,6;1)-S(3,6;3)\\
\partial(S^{\prime\prime}(1,4,5;*))
&=-S(1,4;2)-S(1,4;3)-S(1,5;1)-S(1,5;2)
-S(4,5;1)-S(4,5;3)\\
\partial(S^{\prime\prime}(1,4,6;*))
&=S(1,4;1)+S(1,4;3)-S(1,6;2)-S(1,6;3)
-S(4,6;1)-S(4,6;3)\\
\partial(S^{\prime\prime}(1,5,6;*))
&=S(1,5;1)+S(1,5;3)+S(1,6;1)+S(1,6;3)
-S(5,6;1)-S(5,6;3)\\
\partial(S^{\prime\prime}(2,3,4;*))
&=S(2,3;1)+S(2,3;2)+S(2,4;1)+S(2,4;2)
+S(3,4;1)+S(3,4;3)\\
\partial(S^{\prime\prime}(2,3,5;*))
&=-S(2,3;2)-S(2,3;3)+S(2,5;1)+S(2,5;2)
+S(3,5;1)+S(3,5;3)\\
\partial(S^{\prime\prime}(2,3,6;*))
&=S(2,3;1)+S(2,3;3)+S(2,6;1)+S(2,6;2)
+S(3,6;1)+S(3,6;3)\\
\partial(S^{\prime\prime}(2,4,5;*))
&=-S(2,4;2)-S(2,4;3)-S(2,5;2)-S(2,5;3)
+S(4,5;1)+S(4,5;3)\\
\partial(S^{\prime\prime}(2,4,6;*))
&=S(2,4;1)+S(2,4;3)-S(2,6;2)-S(2,6;3)
+S(4,6;1)+S(4,6;3)\\
\partial(S^{\prime\prime}(2,5,6;*))
&=S(2,5;1)+S(2,5;3)+S(2,6;1)+S(2,6;3)
+S(5,6;1)+S(5,6;3)\\
\partial(S^{\prime\prime}(3,4,5;*))
&=-S(3,4;1)-S(3,4;2)-S(3,5;1)-S(3,5;2)
-S(4,5;1)-S(4,5;2)\\
\partial(S^{\prime\prime}(3,4,6;*))
&=S(3,4;2)+S(3,4;3)-S(3,6;1)-S(3,6;2)
-S(4,6;1)-S(4,6;2)\\
\partial(S^{\prime\prime}(3,5,6;*))
&=S(3,5;2)+S(3,5;3)+S(3,6;2)+S(3,6;3)
-S(5,6;1)-S(5,6;2)\\
\partial(S^{\prime\prime}(4,5,6;*))
&=S(4,5;2)+S(4,5;3)+S(4,6;2)+S(4,6;3)
+S(5,6;2)+S(5,6;3).
\end{aligned}
\]

Notice that each result can be expressed as the sum of three formal linear combinations of basis elements: all consisting of elements in $EKS_2\subset\mathcal{S}_{-2,-4}(D)$ but dependent on pairs of subscripts from $i,j,k$, which we denote by $\hat{U}_n(j,k)$,  $\hat{V}_n(i,k)$ and $\hat{W}_n(i,j)$.  Thus, 
\begin{equation}\label{diff_decomp2}
\partial_{0,-4}(S^{\prime \prime}(i,j,k;*))=\hat{U}_n(j,k)+\hat{V}_n(i,k)+\hat{W}_n(i,j).
\end{equation} 

Now, we compute the differential of a particular chain of bidegree $(0,-4)$. Specifically, for $n=4$, consider the chain
\[
\beta=\sum_{3 \leq j <k \leq 6}S^{\prime \prime}(2,j,k;*) \ + \sum_{3 \leq i <j <k \leq 6}S^{\prime \prime}(i,j,k;*).
\]
By the linearity of the differential, we obtain

\begin{equation}\label{border4}
\begin{split}
\partial_{-n+4,-3n+8}(\beta)
&= \partial_{0,-4} \left( \sum_{3 \leq j < k \leq 6} S^{\prime\prime}(2,j,k;*)
+ \sum_{3 \leq i < j < k \leq 6} S^{\prime\prime}(i,j,k;*) \right)\\
&= \partial_{0,-4} \left(
\begin{aligned}
& S^{\prime\prime}(2,3,4;*)+S^{\prime\prime}(2,3,5;*)+S^{\prime\prime}(2,3,6;*)\\
&+S^{\prime\prime}(2,4,5;*)+S^{\prime\prime}(2,4,6;*)+S^{\prime\prime}(2,5,6;*)
\end{aligned}
\right)\\
&\qquad+\partial_{0,-4} \left(
S^{\prime\prime}(3,4,5;*)+S^{\prime\prime}(3,4,6;*)
+S^{\prime\prime}(3,5,6;*)+S^{\prime\prime}(4,5,6;*)
\right)\\
&= \left[S(2,3;1)+S(2,3;2)+S(2,4;1)+S(2,4;2)
+S(3,4;1)+S(3,4;3)\right]\\
&\qquad + \left[-S(2,3;2)-S(2,3;3)+S(2,5;1)+S(2,5;2)
+S(3,5;1)+S(3,5;3)\right]\\
&\qquad + \left[S(2,3;1)+S(2,3;3)+S(2,6;1)+S(2,6;2)
+S(3,6;1)+S(3,6;3)\right]\\
&\qquad + \left[-S(2,4;2)-S(2,4;3)-S(2,5;2)-S(2,5;3)
+S(4,5;1)+S(4,5;3)\right]\\
&\qquad + \left[S(2,4;1)+S(2,4;3)-S(2,6;2)-S(2,6;3)
+S(4,6;1)+S(4,6;3)\right]\\
&\qquad + \left[S(2,5;1)+S(2,5;3)+S(2,6;1)+S(2,6;3)
+S(5,6;1)+S(5,6;3)\right]\\
&\qquad + \left[-S(3,4;1)-S(3,4;2)-S(3,5;1)-S(3,5;2)
-S(4,5;1)-S(4,5;2)\right]\\
&\qquad + \left[S(3,4;2)+S(3,4;3)-S(3,6;1)-S(3,6;2)
-S(4,6;1)-S(4,6;2)\right]\\
&\qquad + \left[S(3,5;2)+S(3,5;3)+S(3,6;2)+S(3,6;3)
-S(5,6;1)-S(5,6;2)\right]\\
&\qquad + \left[S(4,5;2)+S(4,5;3)+S(4,6;2)+S(4,6;3)
+S(5,6;2)+S(5,6;3)\right]\\
&=2\left(\sum_{k=3}^{6}S(2,k;1)
+\sum_{3 \leq i < j \leq 6}S(i,j;3)\right)=2T_1.
\end{split}
\end{equation}

Let $D=P(1,1,4)$, if $T_1=\left(\sum_{k=3}^{6}S(2,k;1) + \sum_{3 \leq i < j \leq 6}S(i,j;3)\right) \notin \operatorname{im}(\partial_{0,-4})$, then it is an element of order two in $\mathcal{C}_{-2,-4}(D)/\operatorname{im}(\partial_{0,-4})$. Furthermore, if $T_1 \in \operatorname{ker}(\partial_{-2,-4})$, then it is an element of order two in $H_{-2,-4}(D)$.\\

To further understand the decompositions found in Equations (\ref{diff_decomp}) and (\ref{diff_decomp2}), we make a few definitions.

\begin{definition}\label{def_prebordes1} 
    For $n\geq3$, \ $3\leq i \leq n+2$ \ and \ $1 \leq j \leq n$  define:
    \begin{enumerate}
\renewcommand{\labelenumi}{(\roman{enumi})}
\item $k_j=\max\{1,j-1\}$,
\item $Y_n(i,j)= S(1,i;k_j)+S(2,i;k_j)$,
\item For $i=3$, \[
X_n(i,j)=X_n(3,j)=
\begin{cases}
S(*;1,3),&j=1,\\[2mm]
S(*;1,2)+S(*;2,3),&j=2,\\[2mm]
S(*;1,j+1)+S(*;3,j+1),&3\leq j\leq n.
\end{cases}
\]
\item For $i=n+2$, \[
X_n(i,j)=X_n(n+2,j)=
\begin{cases}
S(*;1,n+1),&j=1,\\[2mm]
S(*;1,j)+S(*;j,n+1),
&2\leq j\leq n.
\end{cases}
\]
\item For $4 \leq i \leq n+1$, \[
X_n(i,j)=
\begin{cases}
S(*;j,i-1)+S(*;j,i),
&1\leq j\leq i-2,\\[2mm]
S(*;i-1,i),
&j=i-1,\\[2mm]
S(*;i-1,j+1)+S(*;i,j+1),
&i\leq j\leq n.
\end{cases}
\]
   \end{enumerate}
\end{definition}

\begin{proposition}\label{diff_map_eks1}
Let $D=P(1,1,n)$, $n \geq 3$ and $\partial_{-n+4,-3n+8}: \mathcal{C}_{-n+4,-3n+8}(D) \longrightarrow \mathcal{C}_{-n+2,-3n+8}(D)$ be the differential map. If \  $i,j,k_j$, $Y_n$, and $X_n$ are as in Definition \ref{def_prebordes1}, then the differential of
the enhanced Kauffman state $S^{\prime\prime}(i,j)$
is given by:
    \begin{enumerate}
\renewcommand{\labelenumi}{(\roman{enumi})}
\item For $n$ odd, 
\[
\partial_{-n+4,-3n+8}(S^{\prime\prime}(i;j)) = (-1)^{n+i}X_n(i,j) + 
Y_n(i,j).
\]
\item For $n$ even, 
       \[
\partial_{-n+4,-3n+8}(S^{\prime\prime}(i;j)) = (-1)^{n+i}X_n(i,j) -
Y_n(i,j).
\]
   \end{enumerate}
\end{proposition}
\begin{proof} 
We claim that for all $n \geq 3$,
\begin{equation}\label{eq_eks1}
    \partial_{-n+4,-3n+8}(S^{\prime\prime}(i;j)) = (-1)^{n+i}X_n(i,j) + (-1)^{n-1}Y_n(i,j).
\end{equation}

From this, (i) and (ii) will follow. For convenience we omit the subscript of the differential $\partial_{-n+4,-3n+8}$. Observe that the results are determined by the location of the third $A$-marker. Let the set of vertices in the third column of $D$ be the set $\{v_3,v_4,\ldots,v_{n+2}\}$, where the crossings are listed in descending order. We refer to $v_3$ and $v_{n+2}$ as the \emph{end vertices} and to $v_4,\ldots,v_{n+1}$ as the \emph{interior vertices}. We proceed with the proof by considering the following cases.

\begin{itemize}
    \item {\bf Case 1}: $A$-marker at the end vertex $v_3$. Consider $\partial(S^{\prime\prime}(3;j))$ with $1 \leq j \leq n$. It follows from Figure~\ref{fig:s"(3;1)} that 
\begin{align*}
    \partial(S^{\prime\prime}(3;1))&=(-1)^{n-1}S(*;1,3)+(-1)^{n-1}S(1,3;1)+(-1)^{n-1}S(2,3;1)\\
    &=(-1)^{n-1} X_n(3,1) + (-1)^{n-1} Y_n(3,1)\\
    &=(-1)^{n+3} X_n(3,1) + (-1)^{n-1} Y_n(3,1).
\end{align*}
In the last equality, we use the fact that $n-1 \equiv n+3 \pmod{2}$. It follows from Figure~\ref{fig:s"(3;2)} that 
\begin{align*}
    \partial(S^{\prime\prime}(3;2))&=(-1)^{n-1}S(*;1,2) + (-1)^{n-1}S(*;2,3)+(-1)^{n-1}S(1,3;1)+(-1)^{n-1}S(2,3;1)\\
    &=(-1)^{n-1} X_n(3,2) + (-1)^{n-1} Y_n(3,2)\\
    &=(-1)^{n+3} X_n(3,2) + (-1)^{n-1} Y_n(3,2).
\end{align*}
Now, suppose that $3 \leq j \leq n$. It follows from Figure~\ref{fig:s"(3;j)} that 
\begin{align*}
    \partial(S^{\prime\prime}(3;j))&=(-1)^{n-1}S(*;1,j+1) + (-1)^{n-1}S(*;3,j+1)+(-1)^{n-1}S(1,3;j-1)+(-1)^{n-1}S(2,3;j-1)\\
    &=(-1)^{n-1} X_n(3,j) + (-1)^{n-1} Y_n(3,j)\\
    &=(-1)^{n+3} X_n(3,j) + (-1)^{n-1} Y_n(3,j).
\end{align*}

\item {\bf Case 2}: $A$-marker at the end vertex $v_{n+2}$. Consider $\partial(S^{\prime\prime}(n+2;j))$ with $1 \leq j \leq n$. It follows from Figure~\ref{fig:s"(n+2;1)} that 
\begin{align*}
    \partial(S^{\prime\prime}(n+2;1))&=S(*;1,n+1)+(-1)^{n-1}S(1,n+2;1)+(-1)^{n-1}S(2,n+2;1)\\
    &=X_n(n+2,1) + (-1)^{n-1} Y_n(n+2,1)\\
    &=(-1)^{2n+2} X_n(n+2,1) + (-1)^{n-1} Y_n(n+2,1).
\end{align*}

It follows from Figure~\ref{fig:s"(n+2;2)} that
\begin{align*}
    \partial(S^{\prime\prime}(n+2;2))&=S(*;1,2) + S(*;2,n+1)+(-1)^{n-1}S(1,n+2;1)+(-1)^{n-1}S(2,n+2;1)\\
    &= X_n(n+2,2) + (-1)^{n-1} Y_n(n+2,2)\\
    &=(-1)^{2n+2} X_n(n+2,2) + (-1)^{n-1} Y_n(n+2,2).
\end{align*}

Now, suppose that $3 \leq j \leq n$. It follows from Figure~\ref{fig:s"(n+2;j)} that 
\begin{align*}
    \partial(S^{\prime\prime}(n+2;j))&=S(*;1,j) + S(*;j,n+1)+(-1)^{n-1}S(1,n+2;j-1)+(-1)^{n-1}S(2,n+2;j-1)\\
    &= X_n(n+2,j) + (-1)^{n-1} Y_n(n+2,j)\\
    &=(-1)^{2n+2} X_n(n+2,j) + (-1)^{n-1} Y_n(n+2,j).
\end{align*}

\item {\bf Case 3}: $A$-marker at the interior vertices $v_i$, $i=4, \dots, n+1$. Consider $\partial(S^{\prime\prime}(i;j))$ for $4 \leq i \leq n+1$ and $1 \leq j \leq n$. Let $k_j=\max\{1,j-1\}$. Note that $k_j=1$ for
$j\in\{1,2\}$ and $k_j=j-1$ for $j\geq 3$. For $1\leq j\leq i-2$, from 
Figure~\ref{fig:s"(i;j1)} it follows that
\begin{align*}
    \partial(S^{\prime\prime}(i;j))&=(-1)^{n+2-i}S(*;j,i-1)+(-1)^{n+2-i}S(*;j,i)+(-1)^{n-1}S(1,i;k_j)+(-1)^{n-1}S(2,i;k_j)\\
    &=(-1)^{n+2-i}X_n(i,j) + (-1)^{n-1} Y_n(i,j)\\
    &=(-1)^{n+i} X_n(i,j) + (-1)^{n-1} Y_n(i,j).
\end{align*}
In the last equality, we use the fact that $n+2-i \equiv n+i \pmod{2}$.
For $j=i-1$, from 
Figure~\ref{fig:s"(i;j2)} it follows that
\begin{align*}
    \partial(S^{\prime\prime}(i;j))&=(-1)^{n+2-i}S(*;i-1,i)+(-1)^{n-1}S(1,i;j-1)+(-1)^{n-1}S(2,i;j-1)\\
    &=(-1)^{n+2-i} X_n(i,j) + (-1)^{n-1} Y_n(i,j)\\
   &=(-1)^{n+i} X_n(i,j) + (-1)^{n-1} Y_n(i,j).
\end{align*}

Now, suppose that $i \leq j \leq n$. It follows from Figure~\ref{fig:s"(i;j3)} that 
\begin{align*}
    \partial(S^{\prime\prime}(i;j))&=(-1)^{n+2-i}S(*;i-1,j+1) + (-1)^{n+2-i}S(*;i,j+1)+(-1)^{n-1}S(1,i;j-1)+(-1)^{n-1}S(2,i;j-1)\\
    &= (-1)^{n+2-i}X_n(i,j) + (-1)^{n-1} Y_n(i,j)\\
    &=(-1)^{n+i} X_n(i,j) + (-1)^{n-1} Y_n(i,j).
\end{align*}

\end{itemize}

Therefore, Equation~(\ref{eq_eks1}) is true for all admissible pairs $(i,j)$.
\end{proof}

\begin{corollary}\label{borde_alpha}
    Let $D=P(1,1,n)$, $n \geq 3$ and $\partial_{-n+4,-3n+8}: \mathcal{C}_{-n+4,-3n+8}(D) \longrightarrow \mathcal{C}_{-n+2,-3n+8}(D)$ be the differential map. If \  $i,j,k_j$, $Y_n$, and $X_n$ are as in Definition \ref{def_prebordes1}. Then, for $n$ odd \[\partial_{-n+4,-3n+8}\left(\sum_{k=3}^{n+2} S^{\prime \prime}(k;2)-S^{\prime \prime}(k;1)\right)=2S_{(n)}(*;1,2).\]
\end{corollary}
\begin{proof}
    Since $n$ is odd, we use part (i) of Proposition \ref{diff_map_eks1}. Let $\alpha_n= \sum_{k=3}^{n+2} S^{\prime \prime}(k;2)-S^{\prime \prime}(k;1)$. Then by part (i) of the previous proposition, \[\partial_{-n+4,-3n+8}\left(\alpha_n\right)=\partial\left(\alpha_n\right)=\sum_{k=3}^{n+2}\left[(-1)^{n+k}X_n(k,2) + 
Y_n(k,2)\right]-\sum_{k=3}^{n+2}\left[(-1)^{n+k}X_n(k,1) + 
Y_n(k,1)\right].\]

By  Definition \ref{def_prebordes1}(ii),
\begin{align*}
    Y_n(k;1)&=S(1,k;1)+S(2,k;1),\\
    Y_n(k;2)&=S(1,k;1)+S(2,k;1).
\end{align*}
This implies that $Y_n(k;2)-Y_n(k;1)=0$, for all $k=3,4,\dots,n+2$. By  Definition \ref{def_prebordes1}(iii)-(iv), at the endpoint indices $i=3,n+2$,
\begin{align*}
    X_n(3;1)&=S(*;1,3),\\
    X_n(3;2)&=S(*;1,2)+S(*;2,3),\\
    X_n(n+2;1)&=S(*;1,n+1),\\
    X_n(n+2;2)&=S(*;1,2)+S(*;2,n+1).
\end{align*}
Thus,
\[\begin{split}
 X_n(3,2)-X_n(3,1)+X_n(n+2,2)-X_n(n+2,1) &=   2S(*;1,2)+S(*;2,3)+S(*;2,n+1)\\
 &\qquad  -S(*;1,3)-S(*;1,n+1).
\end{split}
 \]   
 By  Definition \ref{def_prebordes1}(v), at the interior indices $4 \leq i \leq n+1$, the following sum telescopes
 \[\begin{split}
 \sum_{k=4}^{n+1}(-1)^{k+1}\left(X_n(k,2)-X_n(k,1)\right) &= -S(*;2,3)-S(*;2,n+1)\\
 &\qquad  +S(*;1,3)+S(*;1,n+1).
\end{split}
 \] 
 Therefore,
 \[\begin{split}
 \partial(\alpha_n) &= \sum_{k=3}^{n+2}\left[(-1)^{n+k}X_n(k,2) + 
Y_n(k,2)\right]\\
&\qquad -\sum_{k=3}^{n+2}\left[(-1)^{n+k}X_n(k,1) + 
Y_n(k,1)\right]\\
&= X_n(3,2)-X_n(3,1) +
 \sum_{k=4}^{n+1}(-1)^{k+1}\left(X_n(k,2)-X_n(k,1)\right)\\
 &\qquad  + X_n(n+2,2)-X_n(n+2,1).\\
 &= \sum_{k=3, \ n+2}\left(X_n(k,2)-X_n(k,1)\right) + \sum_{k=4}^{n+1}(-1)^{k+1}\left(X_n(k,2)-X_n(k,1)\right)\\
 &=2S(*;1,2)+S(*;2,3)+S(*;2,n+1)-S(*;1,3)-S(*;1,n+1)\\
 &\qquad -S(*;2,3)-S(*;2,n+1) + S(*;1,3)+S(*;1,n+1)\\
 &=2S(*;1,2)=2S_{(n)}(*;1,2).
\end{split}
 \]
\end{proof}

\begin{definition}\label{def_prebordes2} 
    For $n\geq3$, \ and $1\leq i<j<k\leq n+2$, with $(i,j)\neq(1,2)$,  define:
    \begin{enumerate}
\renewcommand{\labelenumi}{(\roman{enumi})}
\item $\rho_n(r)=1+((r-1)\bmod(n-1)).$
\item For $i\in\{1,2\}$, let \begin{equation*}
\begin{aligned}
U_n(j,k)
  &=S(j,k;1)+S(j,k;n-1),\\
V_n(i,k)
  &=S(i,k;\rho_n(j-2))
    +S(i,k;\rho_n(j-1)),\\
W_n(i,j)
  &=S(i,j;\rho_n(k-3))
    +S(i,j;\rho_n(k-2)).
\end{aligned}
\end{equation*}
\item For $3\leq i<j<k\leq n+2$, let  \begin{equation*}
\begin{aligned}
U_n(j,k)
  &=S(j,k;i-2)+S(j,k;i-1),\\
V_n(i,k)
  &=S(i,k;j-3)+S(i,k;j-2),\\
W_n(i,j)
  &=S(i,j;k-4)+S(i,j;k-3).
\end{aligned}
\end{equation*}
   \end{enumerate}
\end{definition}

\begin{remark}
    The function $\rho_n$ accounts for the renumbering of the circles resulting from the splitting of a negative circle associated with one of the three $A$-markers of an enhanced Kauffman state of the form $S^{\prime\prime}(i,j,k;*)$. Since $S^{\prime\prime}(i,j,k;*)$ consists of $n-2$ circles, splitting a negative circle results in exactly $n-1$ circles to be renumbered. 
\end{remark}
For example, consider the enhanced Kauffman state $S^{\prime\prime}(1,j,k;*)$, which consists of $n-2$ circles arranged in the following cyclic order:
\[
\{\cdots C_1C_2 \cdots C_{n-3}C_{n-2}
C_1C_2 \cdots C_{n-3}C_{n-2} \cdots\}.
\]
Upon splitting the negative circle $C_1$ and inserting a new circle $C_{\ast}$ between $C_{n-2}$ and $C_1$, we obtain the cyclic arrangement
\[
\{\cdots C_{\ast}C_1C_2 \cdots C_{n-3}C_{n-2}
C_{\ast}C_1C_2 \cdots C_{n-3}C_{n-2} \cdots\}.
\]
After renumbering the resulting $n-1$ circles according to the cyclic indexing function $\rho_n$, this arrangement becomes
\[
\begin{aligned}
\{\cdots &C_{\ast}C_{\rho_n(1)}C_{\rho_n(2)}
\cdots C_{\rho_n(n-3)}C_{\rho_n(n-2)}\\
&C_{\ast}C_{\rho_n(1)}C_{\rho_n(2)}
\cdots C_{\rho_n(n-3)}C_{\rho_n(n-2)}
\cdots\}.
\end{aligned}
\]
Consequently, the newly created circle $C_{\ast}$ is assigned the label $C_{\rho_n(0)}=C_{n-1}$, while $C_{\rho_n(1)}=C_1$; see Figure~\ref{fig:s"(1,j,k;*)}. If we split the negative circle $C_{j-2}$ and add a new circle $C_{\ast}$ between $C_{j-3}$ and $C_{j-2}$ we obtain the cyclic arrangement
\[\{\cdots C_1C_2 \cdots C_{j-3}C_{\ast}C_{j-2} \cdots C_{n-2}C_1 \cdots \},\]
which after renumbering we get
\[\{\cdots C_{\rho_n(1)}C_{\rho_n(2)} \cdots C_{\rho_n(j-3)}C_{\ast}C_{j-2} \cdots \}.\]
Thus, $C_{\ast}=C_{\rho_n(j-2)}$ and $C_{j-2}=C_{\rho_n(j-1)}$; see Figure~\ref{fig:s"(1,j,k;*)}. If we split the negative circle $C_{k-3}$ and add a new circle $C_{\ast}$ between $C_{k-4}$ and $C_{k-3}$ we obtain the cyclic arrangement
\[\{\cdots C_1C_2 \cdots C_{k-4}C_{\ast}C_{k-3} \cdots C_{n-2}C_1 \cdots \},\]
which after renumbering we get
\[\{\cdots C_{\rho_n(1)}C_{\rho_n(2)} \cdots C_{\rho_n(k-4)}C_{\ast}C_{k-3} \cdots \}.\]
Thus, $C_{\ast}=C_{\rho_n(k-3)}$ and $C_{k-3}=C_{\rho_n(k-2)}$; see Figure~\ref{fig:s"(1,j,k;*)}.
\begin{proposition}\label{diff_map_eks2}
Let $D=P(1,1,n)$, $n \geq 3$ and $\partial_{-n+4,-3n+8}: \mathcal{C}_{-n+4,-3n+8}(D) \longrightarrow \mathcal{C}_{-n+2,-3n+8}(D)$ be the differential map. If $1\leq i<j<k\leq n+2$,
with $(i,j)\neq(1,2)$, $U_n$, $V_n$ and $W_n$ are as in Definition \ref{def_prebordes2}, then the differential of
the enhanced Kauffman state $S^{\prime\prime}(i,j,k;*)$
is given by:
    \begin{enumerate}
\renewcommand{\labelenumi}{(\roman{enumi})}

\item For $n$ odd, \[
\begin{aligned}
\partial_{-n+4,-3n+8}(S^{\prime\prime}(i,j,k;*))
={}&(-1)^{n+i}U_n(j,k)\\
&+(-1)^{j}V_n(i,k)\\
&+(-1)^{n+k}W_n(i,j).
\end{aligned}
\]

\item For $n$ even, \[
\begin{aligned}
\partial_{-n+4,-3n+8}(S^{\prime\prime}(i,j,k;*))
={}&(-1)^{n+i}U_n(j,k)\\
&+(-1)^{j+1}V_n(i,k)\\
&+(-1)^{n+k}W_n(i,j).
\end{aligned}
\]
   \end{enumerate}
\end{proposition}
\begin{proof}
We claim that for all $n \geq 3$,
\begin{equation}\label{eq_eks2}
    \partial_{-n+4,-3n+8}(S^{\prime\prime}(i,j,k;*))=(-1)^{n+i}U_n(j,k)+(-1)^{n+j+1}V_n(i,k)+(-1)^{n+k}W_n(i,j).
\end{equation}

From this, (i) and (ii) will follow. We omit the subscript of the differential $\partial_{-n+4,-3n+8}$.

\begin{itemize}

\item {\bf Case 1:} $1= i<2<j<k\leq n+2$. Consider $\partial(S^{\prime\prime}(1,j,k;*))$ with $3 \leq j <k\leq n+2$. The enhanced Kauffman state for $S^{\prime\prime}(1,j,k;*)$ is as follows:
\[S^{\prime\prime}(1,j,k;*)=
S^{\prime\prime}\bigl(
AB\cdots B
\statepos{\ A\ }{j}
B\cdots B
\statepos{\ A\ }{k}
B\cdots B
\,;\,
-\cdots-
\bigr).
\]
Let $B_1$ be the number of $B$-markers after vertex $v_1$, $B_j$ be the number of $B$-markers after vertex $v_j$ and $B_k$ be the number of $B$-markers after vertex $v_k$. Since there are $n+2$ vertices and $|(s^{\prime \prime})^{-1}(B)|=n-1$, we have 
\[
\begin{aligned}
    B_1 &= n-1 \equiv n+1 \pmod{2},\\
    B_j &= (n+2)-(j+1)=n+1-j \equiv n+j+1 \pmod{2},\\
    B_k &= (n+2)-k=n+2-k \equiv n+k \pmod{2}.
\end{aligned}
\]
Suppose that $3\leq j \leq n$ and that $j<k\leq n+1$. It follows from Figure~\ref{fig:s"(1,j,k;*)} that
\[
\begin{aligned}
    \partial(S^{\prime\prime}(1,j,k;*))&=(-1)^{B_1}S(j,k;1)+(-1)^{B_1}S(j,k;n-1)\\
    & \quad +(-1)^{B_j}S(1,k;j-2)+(-1)^{B_j}S(1,k;j-1)\\
    & \quad +(-1)^{B_k}S(1,j;k-3)+(-1)^{B_k}S(1,j;k-2).
\end{aligned}
\]
By Definition~\ref{def_prebordes2} and the congruences ($\bmod{\ 2}$) on $B_1, B_j$ and $B_k$ shown before, we have
\[\partial(S^{\prime\prime}(1,j,k;*))=(-1)^{n+i}U_n(j,k)+(-1)^{n+j+1}V_n(1,k)+(-1)^{n+k}W_n(1,j).\]
Suppose that $4\leq j\leq n$ and $k=n+2$. Since $S^{\prime\prime}(1,j,k;*)$ consists of $n-2$ cyclically numbered circles, the circle associated with $v_k$ is $C_{k-3}=C_{n-1}=C_1$. On the other hand, the circle associated with $v_j$ is $C_{j-2}$. Since $2\leq j-2\leq n-2$, it follows that $C_{j-2}\neq C_1$. Thus, the circles associated with $v_j$ and $v_k$ are distinct. It follows from Figure~\ref{fig:s"(1,j,k;*)} that
\[
\begin{aligned}
    \partial(S^{\prime\prime}(1,j,n+2;*))&=(-1)^{B_1}S(j,n+2;1)+(-1)^{B_1}S(j,n+2;n-1)\\
    & \quad +(-1)^{B_j}S(1,n+2;j-2)+(-1)^{B_j}S(1,n+2;j-1)\\
    & \quad +(-1)^{B_k}S(1,j;1)+(-1)^{B_k}S(1,j;n-1).
\end{aligned}
\]
Notice that $\rho_n(k-3)=\rho_n(n-1)=n-1$ and $\rho_n(k-2)=\rho_n(n)=1$. Again, by Definition~\ref{def_prebordes2} and the congruences ($\bmod{\ 2}$) on $B_1, B_j$ and $B_k$ shown before, we have
\[\partial(S^{\prime\prime}(1,j,n+2;*))=(-1)^{n+i}U_n(j,n+2)+(-1)^{n+j+1}V_n(1,n+2)+(-1)^{n+k}W_n(1,j).\]
Suppose now that $j=3$ and $k=n+2$. In this case, we have $
C_{j-2}=C_1=C_{n-1}=C_{k-3}.$ It follows from Figure~\ref{fig:s"(1,j,k;*)} that
\[
\begin{aligned}
    \partial(S^{\prime\prime}(1,3,n+2;*))&=(-1)^{B_1}S(3,n+2;1)+(-1)^{B_1}S(3,n+2;n-1)\\
    & \quad +(-1)^{B_j}S(1,n+2;1)+(-1)^{B_j}S(1,n+2;2)\\
    & \quad +(-1)^{B_k}S(1,3;1)+(-1)^{B_k}S(1,3;n-1).
\end{aligned}
\]
As before, notice that $\rho_n(k-3)=\rho_n(n-1)=n-1$, $\rho_n(k-2)=\rho_n(n)=1$, $\rho_n(j-2)=\rho_n(1)=1$ and $\rho_n(j-1)=\rho_n(2)=2$. By Definition~\ref{def_prebordes2} and the congruences ($\bmod{\ 2}$) on $B_1, B_j$ and $B_k$ shown before, we have
\[\partial(S^{\prime\prime}(1,3,n+2;*))=(-1)^{n+i}U_n(3,n+2)+(-1)^{n+j+1}V_n(1,n+2)+(-1)^{n+k}W_n(1,3).\]

Thus, for $1= i<2<j<k\leq n+2$, Equation~(\ref{eq_eks2}) is true.

\item {\bf Case 2:} $2= i<j<k\leq n+2$. The argument in this case is analogous to that of Case~1,
with $i=1$ replaced by $i=2$ and
Figure~\ref{fig:s"(2,j,k;*)} used instead.
In this case, $B_2$, the number of $B$-markers after
vertex $v_2$, is equal to $n-2$. Thus,
\[
B_2=n-2\equiv n+2\pmod{2}.
\]
The values of $B_j$ and $B_k$ remain unchanged from Case~1.

\item {\bf Case 3:} $3\leq i<j<k\leq n+2$. Consider $\partial(S^{\prime\prime}(i,j,k;*))$ with $3 \leq i < j <k\leq n+2$. The enhanced Kauffman state for $S^{\prime\prime}(i,j,k;*)$ is:
\[S^{\prime\prime}(i,j,k;*)=
S^{\prime\prime}\bigl(
BB\cdots B
\statepos{\ A\ }{i}
B\cdots B
\statepos{\ A\ }{j}
B\cdots B
\statepos{\ A\ }{k}
B\cdots B
\,;\,
-\cdots-
\bigr).
\]
Let $B_i$ be the number of $B$-markers after vertex $v_i$, $B_j$ be the number of $B$-markers after vertex $v_j$ and $B_k$ be the number of $B$-markers after vertex $v_k$. Since there are $n+2$ vertices and $|(s^{\prime \prime})^{-1}(B)|=n-1$, we have 
\[
\begin{aligned}
    B_i &= (n+2)-i-2=n-i \equiv n+i \pmod{2}\\
    B_j &= (n+2)-j-1=n+1-j \equiv n+j+1 \pmod{2}\\
    B_k &= (n+2)-k=n+2-k \equiv n+k \pmod{2}
\end{aligned}
\] It follows from Figure~\ref{fig:s"(i,j,k;*)} that
\[
\begin{aligned}
    \partial(S^{\prime\prime}(i,j,k;*))&=(-1)^{B_i}S(j,k;i-2)+(-1)^{B_i}S(j,k;i-1)\\
    & \quad +(-1)^{B_j}S(i,k;j-3)+(-1)^{B_j}S(i,k;j-2)\\
    & \quad +(-1)^{B_k}S(i,j;k-4)+(-1)^{B_k}S(i,j;k-3).
\end{aligned}
\]
By Definition~\ref{def_prebordes2} and the congruences ($\bmod{\ 2}$) on $B_i, B_j$ and $B_k$ shown before, we have
\[\partial(S^{\prime\prime}(i,j,k;*))=(-1)^{n+i}U_n(j,k)+(-1)^{n+j+1}V_n(i,k)+(-1)^{n+k}W_n(i,j).\]

\end{itemize}

Therefore, Equation~(\ref{eq_eks2}) is true for all admissible triples $(i,j,k)$.
\end{proof}

\begin{corollary}\label{borde_beta}
    Let $D=P(1,1,n)$, $n \geq 3$ and $\partial_{-n+4,-3n+8}: \mathcal{C}_{-n+4,-3n+8}(D) \longrightarrow \mathcal{C}_{-n+2,-3n+8}(D)$ be the differential map. If $1\leq i<j<k\leq n+2$, with $(i,j)\neq(1,2)$, $U_n$, $V_n$ and $W_n$ are as in Definition \ref{def_prebordes2}. Then, for $n$ even \[\partial_{-n+4,-3n+8}\left(\sum_{3 \leq j <k \leq n+2}S^{\prime \prime}(2,j,k;;*) \ + \sum_{3 \leq i <j <k \leq n+2}S^{\prime \prime}(i,j,k;;*)\right)=2T_n,\] where $T_n=\left(\sum_{k=3}^{n+2}S(2,k;1) + \sum_{3 \leq i < j \leq n+2}S(i,j;n-1)\right)$.
\end{corollary}

\begin{proof}
 Since $n$ is even, we use part (ii) of Proposition \ref{diff_map_eks2}.\\ Let $ \beta_n= \sum_{3 \leq j <k \leq n+2}S^{\prime \prime}(2,j,k;;*) \ + \sum_{3 \leq i <j <k \leq n+2}S^{\prime \prime}(i,j,k;;*)$. Then by part (ii) of the previous proposition, \[\partial_{-n+4,-3n+8}\left(\beta_n\right)=\partial\left(\beta_n\right)=\sum_{3 \leq j <k \leq n+2}\partial \left(S^{\prime \prime}(2,j,k;;*)\right)+\sum_{3 \leq i <j <k \leq n+2}\partial \left(S^{\prime \prime}(i,j,k;;*)\right).\] 
 By (ii) in Proposition \ref{diff_map_eks2} and since $n$ is even,
 \begin{align*}
    \partial(S^{\prime\prime}(2,j,k;*))&=U_n(j,k) +(-1)^{j+1}V_n(2,k)+(-1)^{k}W_n(2,j), \\
    \partial(S^{\prime\prime}(i,j,k;*))&=(-1)^{i}U_n(j,k) +(-1)^{j+1}V_n(i,k)+(-1)^{k}W_n(i,j).
 \end{align*}
 Then, By Definition \ref{def_prebordes2}(ii),
 
 \begin{align*}
&\sum_{3\leq j<k\leq n+2}
\partial\bigl(S^{\prime\prime}(2,j,k;*)\bigr)=\sum_{3\leq j<k\leq n+2}
\bigl[S(j,k;1)+S(j,k;n-1)\bigr]
+2\sum_{k=3}^{n+2}S(2,k;1),
\end{align*}
and
\begin{align*}
\sum_{3\leq i<j<k\leq n+2}
\partial\bigl(S^{\prime\prime}(i,j,k;*)\bigr)
&=\sum_{3\leq j<k\leq n+2}
\bigl[S(j,k;n-1)-S(j,k;1)\bigr].
\end{align*}

Adding the last two results, we obtain
\begin{align*}
    \partial(\beta_n) &= 2\left(\sum_{k=3}^{n+2}S(2,k;1) + \sum_{3 \leq i < j \leq n+2}S(i,j;n-1)\right)=2T_n.
\end{align*}

\end{proof}

\begin{proposition}\label{torsion_lemma}
    Let $D=P(1,1,n)$ be a pretzel link with $n\geq3$. 
Then $H_{-n+2,-3n+8}(D)$  has  $\Zd$ torsion.
\end{proposition}
\begin{proof}
    Let $n\geq3$, and consider the chain group $\mathcal{C}_{a,b}(D)$, where $(a,b)=(-n+2,-3n+8)$. 

\begin{itemize}
    \item \textbf{Suppose that $n$ is odd}. Consider the enhanced Kauffman state $S_1=S_{(n)}(*;1,2) \in EKS_1$ with bidegree $(-n+2,-3n+8)$. We claim that:
\begin{enumerate}
\renewcommand{\labelenumi}{(\roman{enumi})}
       \item  $S_1 \in \operatorname{ker}(\partial_{-n+2,-3n+8})$,
       \item  $2S_1 \in \operatorname{im}(\partial_{-n+4,-3n+8})$, and
       \item  $S_1 \notin \operatorname{im}(\partial_{-n+4,-3n+8})$.
   \end{enumerate}

   \ 

(\underline{$S_1 \in \operatorname{ker}(\partial_{-n+2,-3n+8})$}): By definition, $$\partial_{-n+2,-3n+8}(S_1)= \sum_{S' \ \in \ \mathcal{S}_{-n,-3n+8}}^{}(-1)^{t(S_1,S')}(S_1,S')S'.$$ Since $S_1=S_{(n)}(*;1,2)=S(AA\underbrace{B\cdots B}_{n};++\underbrace{-\cdots -}_{n-1})$, the only possible enhanced Kauffman states $S^{\prime}$ in this differential formula that differ from $S_1$ in one single crossing $v$ where $s_1(v)=A$ and $s^{\prime}(v)=B$ are, \[S^{\prime}(BA\underbrace{B\cdots B}_{n};+\underbrace{-\cdots -}_{n-1}) \qquad \mathrm{and} \qquad S^{\prime}(AB\underbrace{B\cdots B}_{n};+\underbrace{-\cdots -}_{n-1}).\]

For each of these, we see that $\tau(S^{\prime})=-n+2$, and, since $\tau(S_1)=-n+3$, this will imply that $\tau(S^{\prime}) \neq \tau(S_1)+1$. Therefore, the incidence number $(S_1,S')$ is $0$ for all $S' \ \in \ \mathcal{S}_{-n,-3n+8}(D)$. Thus, $\partial_{-n+2,-3n+8}(S_1)=0$ and hence $S_1 \in \operatorname{ker}(\partial_{-n+2,-3n+8})$. 

\ 

(\underline{$2S_1 \in \operatorname{im}(\partial_{-n+4,-3n+8})$}):  Consider the chain $\alpha_n= \sum_{k=3}^{n+2} S^{\prime \prime}(k;2)-S^{\prime \prime}(k;1)$ of bidegree $(a,b)=(-n+4,-3n+8)$. By Corollary~\ref{borde_alpha}, $\partial_{-n+4,-3n+8}(\alpha_n)=2S_1$.
Therefore, $2S_1 \in \operatorname{im}(\partial_{-n+4,-3n+8})$.

\ 

(\underline{$S_1 \notin \operatorname{im}(\partial_{-n+4,-3n+8})$}): Consider the homomorphism $\varphi_n: \mathcal C_{-n+2,-3n+8}(D)\longrightarrow \Zd$, defined on the basis of enhanced Kauffman states by
\[
\varphi_n(S)=
\begin{cases}
1,&S=S(*;1,2),\\
1,&S=S(*;2,j),\quad 3\leq j\leq n+1,\\
0,&\text{otherwise}.
\end{cases}
\]

We will show that \(\varphi_n\) vanishes on every boundary. First, consider the states \(S^{\prime\prime}(i;j)\). For \(j=1\), by Definition \ref{def_prebordes1}, none of the terms in \(X_n(i,1)\) belongs to the support of \(\varphi_n\). Hence, $\varphi_n(X_n(i,1))=0$. For \(j=2\), the definitions give
\[
\begin{aligned}
X_n(3,2)&=S(*;1,2)+S(*;2,3),\\
X_n(i,2)&=S(*;2,i-1)+S(*;2,i),
&&4\leq i\leq n+1,\\
X_n(n+2,2)&=S(*;1,2)+S(*;2,n+1).
\end{aligned}
\]

Each expression contains exactly two basis elements on which \(\varphi_n\) takes the value \(1\). Therefore,
\[
\varphi_n(X_n(i,2))=1+1=0\pmod2.
\]

For \(3\leq j\leq n\), again by Definition \ref{def_prebordes1}, no term of \(X_n(i,j)\) belongs to the support of \(\varphi_n\). Thus, $\varphi_n(X_n(i,j))=0.$ Furthermore, \(Y_n(i,j)\) consists exclusively of basis elements of the form \(S(r,s;t)\). Consequently, $\varphi_n(Y_n(i,j))=0.$ Using the differential formula (i) in Proposition \ref{diff_map_eks1}, we conclude that $\varphi_n\bigl(\partial(S^{\prime\prime}(i;j))\bigr)=0$, for every \(3\leq i\leq n+2\) and \(1\leq j\leq n\). Next, consider the triple states \(S^{\prime\prime}(i,j,k;*)\).
Using the differential formula (i) in Proposition \ref{diff_map_eks2},
\[
\begin{aligned}
\partial(S^{\prime\prime}(i,j,k;*))
={}&(-1)^{n+i}U_n(j,k)\\
&+(-1)^jV_n(i,k)\\
&+(-1)^{n+k}W_n(i,j).
\end{aligned}
\]

By Definition \ref{def_prebordes2}, \(U_n,V_n,W_n\) are linear combinations exclusively of basis elements \(S(r,s;t)\), rather than elements of the form \(S(*;r,s)\). Therefore,
\[
\varphi_n(U_n(j,k))
=\varphi_n(V_n(i,k))
=\varphi_n(W_n(i,j))=0.
\]

It follows that
\[
\varphi_n\bigl(\partial(S^{\prime\prime}(i,j,k;*))\bigr)=0.
\]

Since the states \(S^{\prime\prime}(i;j)\) and \(S^{\prime\prime}(i,j,k;*)\) constitute all the generators of \(\mathcal C_{-n+4,-3n+8}(D)\), we conclude that
\[
\varphi_n\circ\partial_{-n+4,-3n+8}=0.
\]
In particular,\ $
\operatorname{im}(\partial_{-n+4,-3n+8})
\subseteq \operatorname{ker}(\varphi_n)$. However, by construction, $\varphi_n(S(*;1,2))=1$. Therefore,
\[
S_1=S(*;1,2)\notin
\operatorname{im}(\partial_{-n+4,-3n+8}).
\]

Taken together, (i)–(iii) establish that, for every odd integer $n\geq 3$, the homology class $[S_1]$ has order exactly two in $H_{-n+2,-3n+8}(D)$.

\ 

\item \textbf{Suppose that $n$ is even}. Consider the chain $T_n=\sum_{j=3}^{n+2}S(2,j;1) + \sum_{3 \leq i < j \leq n+2}S(i,j;n-1) \in \mathcal{C}_{-n+2,-3n+8}$ with bidegree $(-n+2,-3n+8)$. We claim that:
\begin{enumerate}
\renewcommand{\labelenumi}{(\roman{enumi})}
       \item  $2T_n \in \operatorname{im}(\partial_{-n+4,-3n+8})$, and
       \item  $T_n \notin \operatorname{im}(\partial_{-n+4,-3n+8})$.
   \end{enumerate}

   \ 

(\underline{$2T_n \in \operatorname{im}(\partial_{-n+4,-3n+8})$}):  Consider the chain $$\beta_n= \sum_{3 \leq j <k \leq n+2}S^{\prime \prime}(2,j,k;*) \ + \sum_{3 \leq i <j <k \leq n+2}S^{\prime \prime}(i,j,k;*)$$ of bidegree $(a,b)=(-n+4,-3n+8)$. By Corollary~\ref{borde_beta}, $\partial_{-n+4,-3n+8}(\beta_n)=2T_n$. Therefore, $2T_n \in \operatorname{im}(\partial_{-n+4,-3n+8})$.

\ 

(\underline{$T_n \notin \operatorname{im}(\partial_{-n+4,-3n+8})$}): Consider the homomorphism $\psi_n:
\mathcal C_{-n+2,-3n+8}(D)
\longrightarrow \Zd$ defined by
\[
\psi_n(S)=
\begin{cases}
1,&S=S(3,4;r),\quad 1\leq r\leq n-1,\\
0,&\text{otherwise}.
\end{cases}
\]
We show that $\psi_n\circ\partial=0$. For the $EKS_1^{\prime \prime}$ states \(S^{\prime\prime}(i;j)\), the differential, by (ii) in Proposition \ref{diff_map_eks1}, is given by
\[
\partial(S^{\prime\prime}(i;j))
=(-1)^iX_n(i,j)-Y_n(i,j).
\]
Every term in \(X_n(i,j)\) is of the form \(S(*;r,s)\), while every term in \(Y_n(i,j)\) has crossing indices \((1,i)\) or \((2,i)\). Thus, none of these terms belongs to the support of \(\psi_n\), and thus
\[
\psi_n(\partial(S^{\prime\prime}(i;j)))=0.
\]
For the $EKS_2^{\prime \prime}$ states \(S^{\prime\prime}(i,j,k;*)\), the differential, by (ii) in Proposition \ref{diff_map_eks2}, is a signed sum of \(U_n,V_n,W_n\). By Definition \ref{def_prebordes2}, each of \(U_n,V_n,W_n\) is the sum of two basis elements having the same pair of crossing indices. Consequently, if one of these expressions involves the pair \((3,4)\), both of its terms are mapped to \(1\) by \(\psi_n\). Their sum is $1+1=0\pmod2$. If the pair is different from \((3,4)\), both terms are mapped to zero.
Therefore,
\[
\psi_n(U_n(j,k))
=\psi_n(V_n(i,k))
=\psi_n(W_n(i,j))=0.
\]
It follows that
\[
\psi_n(\partial(S^{\prime\prime}(i,j,k;*)))=0.
\]
Since the two families, $EKS_1^{\prime \prime}$ and $EKS_2^{\prime \prime}$, constitute all the generators in the domain of \(\partial\), we conclude that
\[
\operatorname{im}(\partial)\subseteq \operatorname{ker}(\psi_n).
\]
However, \(T_n\) contains exactly one basis element in the support of \(\psi_n\), namely $S(3,4;n-1)$. Hence,
\[
\psi_n(T_n)=1\pmod2.
\]
Therefore, $T_n\notin\operatorname{im}(\partial)$.

\end{itemize}

Taken together, (i)–(ii) establish that, for every even integer $n\geq 3$, the chain class $[T_n]$ has order exactly two in $\mathcal C_{-n+2,-3n+8}(D)/\operatorname{im}(\partial_{-n+4,-3n+8})$. Since  \[
\operatorname{Tor}(H_{-n+2,-3n+8}(D))
\cong
\operatorname{Tor}\left(
\frac{\mathcal C_{-n+2,-3n+8}(D)}
{\operatorname{im}(\partial_{-n+4,-3n+8})}
\right),
\]
by Lemma~\ref{splitting_lemma}, $H_{-n+2,-3n+8}(D)$ has an element of order two. Thus, in any case for $n \geq 3$ even or odd, $H_{-n+2,-3n+8}(D)$  has  $\Zd$-torsion.

\end{proof}

\begin{theorem} \label{thm_los_p11n}
Let $K=P(1,1,n)$ be a pretzel link with $n\geq3$. 	
 \begin{enumerate}
\renewcommand{\labelenumi}{(\roman{enumi})}
\item If $n$ is odd, then the Khovanov homology of $K$ is given by:
\[ 
	H_{a,b}(K)=  \left\{   \begin{array}{ll}
        \mathbb{Z}   & \mbox{for $(a,b)\in \Delta_{4-n}$ where $a=n\pm 2$ or $-n-2$,}\\
		\mathbb{Z}_2 & \mbox{for $(a,b)\in \Delta_{4-n}$ where $a=\pm n$,} \\
		\mathbb{Z} \oplus \mathbb{Z}_2  & \mbox{for $(a,b)\in \Delta_{4-n}$ where $a \equiv n\hspace{-0.8em}\pmod{2}$ and $-n+2\leq a \leq n-4$,} \\	
       \mathbb{Z} & \mbox{for $(a,b)\in \Delta_{-n}$ where $a \equiv n\hspace{-0.8em}\pmod{2}$ and $a \neq n\pm 2$,}\\
		0           & \mbox{otherwise.}
	\end{array}
	\right.
	\]  
\item If $n$ is even, then the Khovanov homology of $K$ is given by:
\[ 
	H_{a,b}(K)=  \left\{   \begin{array}{ll}
        \mathbb{Z}   & \mbox{for $(a,b)\in \Delta_{4-n}$ where $a=n\pm 2$ or $-n$,}\\
		\mathbb{Z}_2 & \mbox{for $(a,b)\in \Delta_{4-n}$ where $a=n$ or $-n-2$,} \\
		\mathbb{Z} \oplus \mathbb{Z}_2  & \mbox{for $(a,b)\in \Delta_{4-n}$ where $a \equiv n\hspace{-0.8em}\pmod{2}$ and $-n+2\leq a \leq n-4$,} \\
        \mathbb{Z} \oplus \mathbb{Z}  & \mbox{for $(a,b)\in \Delta_{-n}$ where $a = -n+2$,} \\
       \mathbb{Z} & \mbox{for $(a,b)\in \Delta_{-n}$ where $a \equiv n\hspace{-0.8em}\pmod{2}$ and $a \neq -n+2,-n$ nor $n\pm2$,}\\
		0           & \mbox{otherwise.}
	\end{array}
	\right.
	\]  
\end{enumerate}	
	
\end{theorem}

\begin{proof}
We will do an induction argument on $n$. The cases $n=3$ and $n=4$ can be checked directly (see Example \ref{eg_p111_p112} and Figure \ref{fig:kh_p111_p114}). Notice that for the pretzel knot diagram $K=P(1,1,n)$, with our default orientations (Figure \ref{fig:orient}), the writhe is $w=-n-2$, if $n$ is odd and $w=-n+2$, if $n$ is even. By Lemma \ref{prop_supp_rectangle}, we have maximum bigrading $M=(n+2,n+8)$, minimum bigrading $m=(-n-2,-3n-4)$, supporting rectangle $\Gamma(K)=[-n-2,n+2] \times [-3n-4,n+8]$ and diagonals $\Delta_{4-n}$ and $\Delta_{-n}$. Also note that these knots are alternating; thus, by Theorem 4.2 in \cite{Lee1}, $H_{a,b}(K)$ is supported on the diagonal lines $\Delta_{4-n}$ and $\Delta_{-n}$. Now, let $n\geq5$. Since $-n-2\leq a\leq n+2$ in the supporting rectangle, as we go along both diagonals $\Delta_{4-n}$ and $\Delta_{-n}$  the values of $a$ in the $(a,b)$ bigrading are the following, indicating that several cases must be considered:\[-n-2, -n, -n+2, -n+4, \dots, n-4, n-2, n, n+2.\]

\begin{itemize}

\item ({\bf Case 1} : We compute $H_{a,b}(K)$ for $a>-n+3$, the top quadrant): Let $v_3$ be the top crossing in the third column of the pretzel knot $K=P(1,1,n)$. If we do an $A$-smoothing at $v_3$ we get a diagram of the pretzel knot $P(1,1,n-1)$. If we do a $B$-smoothing at $v_3$ we get a diagram of  the knot $\pmb{\bigcirc}^{-(n-1)}\#D_h$. In this case, near the typical $(a,b)$ bigrading, the long exact sequence in (\ref{LES}) looks as:

    \begin{equation}\label{LESv3}
    \begin{tikzcd}[row sep=large,font=\footnotesize]
H_{a+1,b+1}\left(\pmb{\bigcirc}^{-(n-1)}\#D_h\right) \arrow{r}{\textcolor{blue}{\alpha_*}} &H_{a,b}\left(P(1,1,n)\right)  \arrow{r}{\textcolor{blue}{\beta_*}} &H_{a-1,b-1}\left(P(1,1,n-1)\right)  \arrow{r}{\textcolor{blue}{\partial_{\ast}}}& H_{a-1,b+1}\left(\pmb{\bigcirc}^{-(n-1)}\#D_h\right), 
  \end{tikzcd}
\end{equation}
where, from now on, we will put $\partial_{\ast}$ instead of $\partial^{Conn}_{a,b} \mbox{}_{\ast}$.

Suppose that $a>-n+3$, then \[a-1 > -n+2 \quad \mathrm{and} \quad a+1>-n+4.\] 
This implies that $a-1 \in\{-n+4, \dots, n-4, n-2, n, n+2\}$.

By Corollary~\ref{coro_ODh},
\[H_{a-1,b+1}\left(\pmb{\bigcirc}^{-(n-1)}\#D_h\right)=0 \quad \mathrm{and} \quad H_{a+1,b+1}\left(\pmb{\bigcirc}^{-(n-1)}\#D_h\right)=0.\]

Thus, the long exact sequence in (\ref{LESv3}) is as follows:
\begin{center}
\begin{tikzcd}[row sep=large]
0 \arrow{r}{\textcolor{blue}{\alpha_*}} &H_{a,b}\left(P(1,1,n)\right)  \arrow{r}{\textcolor{blue}{\beta_*}} &H_{a-1,b-1}\left(P(1,1,n-1)\right)  \arrow{r}{\textcolor{blue}{\partial_{\ast}}}& 0.
  \end{tikzcd}
  \end{center}
Therefore, for any bigrading $(a,b)$, where $a>-n+3$,
\[H_{a,b}\left(P(1,1,n)\right) \cong H_{a-1,b-1}\left(P(1,1,n-1)\right).\]
In other words, the Khovanov homology groups of the pretzel knot $P(1,1,n-1)$ are isomorphic to the Khovanov homology groups of $P(1,1,n)$ (including the cases where they are trivial), only shifted by one in each coordinate, as long as the coordinate $a$ in the $(a,b)$ bigrading is to the right of the vertical line $a=-n+3$. For example, Figure~\ref{fig:quadrants} illustrates the case $n=7$, where the vertical line $a=-7+3=-4$ is shown in dark green. 

\begin{figure}[H]
    \centering
\includegraphics[scale=0.60]{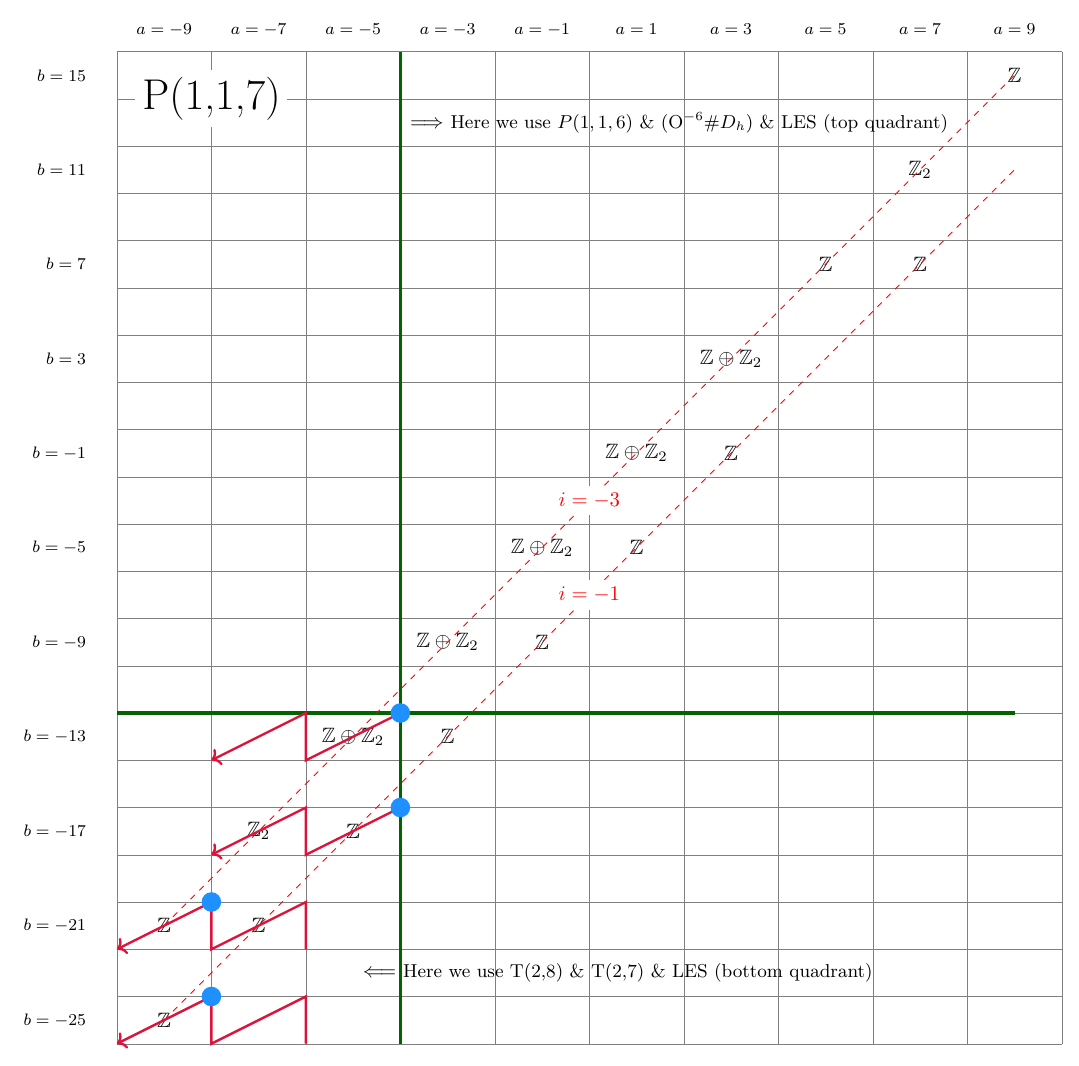}
    \caption{The upper-right and lower-left quadrants for the pretzel knot $P(1,1,7)$ are bounded by dark green lines. The exceptional bigradings lie along the red paths, which pass through the bigradings appearing in the long exact sequence~(\ref{LESv3}) and intersect the support of $\mathrm{O}^{-6}\#D_h$.}
    \label{fig:quadrants}
\end{figure}

Note also that the four blue points represent the support of $\mathrm{O}^{-6}\#D_h$, while the red paths pass through the bidegrees appearing in the long exact sequence (\ref{LESv3}). In either case, whether $n$ is odd or even, along the diagonal $\Delta_{4-n}$, we obtain by induction that:
    \[H_{-n+4,-3n+12}\left(K\right) \cong H_{-n+6,-3n+16}\left(K\right) \cong \cdots \cong H_{n-4,n-4}\left(K\right) \cong \mathbb{Z} \oplus \mathbb{Z}_2,\] and \[H_{n-2,n}\left(K\right) \cong \mathbb{Z} \quad H_{n,n+4}\left(K\right) \cong \mathbb{Z}_2 \quad H_{n+2,n+8}\left(K\right) \cong \mathbb{Z}.\]

    Moreover, whether $n$ is odd or even, along the subdiagonal $\Delta_{-n}$, we obtain by induction that:
    \[H_{-n+4,-3n+8}\left(K\right) \cong H_{-n+6,-3n+12}\left(K\right) \cong \cdots \cong H_{n-4,n-8}\left(K\right) \cong \mathbb{Z},\] and \[H_{n-2,n-4}\left(K\right) \cong 0 \quad H_{n,n}\left(K\right) \cong \mathbb{Z} \quad H_{n+2,n+4}\left(K\right) \cong 0.\]

    At this point, whether $n$ is odd or even, we only have six exceptional $(a,b)$ bigradings left in order to complete the computation of the $H_{a,b}\left(K\right)$ groups, namely:
\[(-n-2,-3n), (-n,-3n+4), (-n+2,-3n+8)\mathrm{\ along \ the\  diagonal\ } \Delta_{4-n}.\]
and 
\[(-n-2,-3n-4), (-n,-3n), (-n+2,-3n+4)\mathrm{\ along \ the\  subdiagonal\ } \Delta_{-n}.\]

\item  ({\bf Case 2} : We compute $H_{a,b}(K)$ for $(a, b)= (-n,-3n+4)$,  in the bottom quadrant along $\Delta_{4-n}$): Resolving at vertex $v_3$, we get the long exact sequence  as in (\ref{LESv3}). In order to simplify the notation and to reduce the bigrading overlap for different knot diagrams, we will denote the KH groups of the pretzel knots in sequence (\ref{LESv3}) by $H_{x,y}\left(P(1,1,m)\right)$ when invoking the induction hypothesis in our computations. For this bigrading, we have two cases.

\begin{itemize}
\item [(i)]$n$ odd, that is $n=2k+1$ for some integer $k$: By Corollary~\ref{coro_ODh},
\[H_{-n+1,-3n+5}\left(\pmb{\bigcirc}^{-(n-1)}\#D_h\right)=0 \quad \mathrm{and} \quad H_{-n-1, -3n+5}\left(\pmb{\bigcirc}^{-(n-1)}\#D_h\right)=0.\]

Thus, the long exact sequence in (\ref{LESv3}) is as follows:
\begin{equation*}\label{LESv3_2}
\begin{tikzcd}[row sep=large]
0 \arrow{r}{\textcolor{blue}{\alpha_*}} &H_{-n,-3n+4}\left(P(1,1,n)\right)  \arrow{r}{\textcolor{blue}{\beta_*}} &H_{-n-1,-3n+3}\left(P(1,1,n-1)\right)  \arrow{r}{\textcolor{blue}{\partial_{\ast}}}& 0. 
  \end{tikzcd}
  \end{equation*}
Now by induction we have,  $H_{x,y}\left(P(1,1,m)\right)=H_{-n-1,-3n+3}\left(P(1,1,n-1)\right)\cong \Zd$, since $m=n-1$ is even and the bigrading $(x,y)=(-n-1,-3n+3)=(-m-2,-3m)$ is in the diagonal $\Delta_{4-m}$ with $x=-m-2$. Therefore, for $n$ odd,
\[H_{-n,-3n+4}\left(P(1,1,n)\right) \cong \Zd.\]

\item [(ii)] $n$ even, that is $n=2k$ for some integer $k$:  We get the same long exact sequence as in the previous case. By induction we have,  $H_{x,y}\left(P(1,1,m)\right)=H_{-n-1,-3n+3}\left(P(1,1,n-1)\right)\cong \ZZ$, since $m=n-1$ is odd and the bigrading $(x,y)=(-n-1,-3n+3)=(-m-2,-3m)$ is in the diagonal $\Delta_{4-m}$ with $x=-m-2$.

Therefore, for $n$ even,
\[H_{-n,-3n+4}\left(P(1,1,n)\right) \cong \ZZ.\]

We now have, whether $n$ is odd or even, only five ``\emph{distinguished or exceptional}'' $(a,b)$ bigradings left in order to complete the computation of the $H_{a,b}\left(K\right)$ groups, namely:
\[(-n-2,-3n), (-n+2,-3n+8)\mathrm{\ along \ the\  diagonal\ } \Delta_{4-n}.\]
and 
\[(-n-2,-3n-4), (-n,-3n), (-n+2,-3n+4)\mathrm{\ along \ the\  subdiagonal\ } \Delta_{-n}.\]

These bigradings, when considered in the context of the long exact sequence (\ref{LESv3}), are precisely the bigradings that interact with the support of the diagram $\pmb{\bigcirc}^{-(n-1)}\#D_h$. 

\end{itemize}

\item ({\bf Case 3} : We compute $H_{a,b}(K)$ for $(a, b)= (-n-2,-3n-4)$,  the bottom bigrading along $\Delta_{-n}$): If we look at the long exact sequence (\ref{LESv3})  one group further to the left, whether $n$ is odd or even, we get the following:
\def\AAA{-n-2}
\def\BBB{-3n-4}
\begin{equation*}\label{LESv3_3}
    \begin{tikzcd}[row sep=1 cm,column sep=1 cm,font=\footnotesize]
\underbrace{H_{-n-1,-3n-5}\left(P(1,1,n-1)\right)}_{I}
\arrow{r}{\textcolor{blue}{\partial_{\ast}}}
&
\underbrace{H_{-n-1,-3n-3}\left(\pmb{\bigcirc}^{-(n-1)}\#D_h\right)}_{J}
\arrow{d}{\textcolor{blue}{\alpha_*}}
\\
&
\underbrace{H_{-n-2,-3n-4}\left(K\right)}_{G}
\arrow{r}{\textcolor{blue}{\beta_*}}
&
\underbrace{H_{-n-3,-3n-5}\left(P(1,1,n-1)\right)}_{L}
\end{tikzcd}
\end{equation*}

\begin{itemize}
\item  [(i)] $n$ odd, that is $n=2k+1$ for some integer $k$: We claim that groups $I$ and $L$ are $0$ and that $J=\ZZ$. Denote the KH groups of the pretzel knots in this sequence by $H_{x,y}\left(P(1,1,m)\right)$ for $m=n-1$. Group $I$ is $0$, by induction, since the bigrading $(x,y)=(-n-1,-3n-5)=(-m-2,-3m-8)$ is not on the diagonals $\Delta_{4-m}$ and $\Delta_{-m}$. Group $L$ is $0$, by induction, since the bigrading $(x,y)=(-n-3,-3n-5)=(-m-4,-3m-8)$ is not on the supporting rectangle $\Gamma(P(1,1,m))$. By Corollary~\ref{coro_ODh}, group $J=\ZZ$, since the bigrading $(x,y)=(-n-1,-3n-3)$ is in the supporting set of the KH of $\pmb{\bigcirc}^{-(n-1)}\#D_h$. Therefore, since $I=L=0$, $J=\ZZ$ and the sequence is exact, $G=H_{-n-2,-3n-4}\left(P(1,1,n)\right)=\ZZ$.

\item  [(ii)] $n$ even, that is $n=2k$ for some integer $k$: The argument is identical, except that in the induction step we invoke the statement for $P(1,1,n-1)$, where $n-1$ is odd rather than even as in the previous case. The supporting diagonals and the supporting rectangle are unchanged.  Therefore, $I=L=0$, $J=\ZZ$ and hence, $G=H_{-n-2,-3n-4}\left(P(1,1,n)\right)=\ZZ$.

\end{itemize}

\item ({\bf Case 4} : We compute $H_{a,b}(K)$ for $(a, b)= (-n,-3n)$,  the bottom quadrant along $\Delta_{-n}$): Let $v_1$ be the first crossing in the first column of the pretzel knot $K=P(1,1,n)$. If we do an $A$-smoothing at $v_1$ we get a diagram of the torus knot $R_{1-}\left(T(2,n)\right)$, where $R_{1-}\left(T(2,n)\right)$ is the result of performing a Reidemeister move of type 1 in the negative direction of the torus knot $T(2,n)$. If we do a $B$-smoothing at $v_1$ we get a diagram of  the torus knot $T(2,n+1)$. In this case, near the typical $(a,b)$ bigrading, the long exact sequence in Equation (\ref{LES}), after performing the shifts $H_{a,b}(R_{1-}(T(2,n)))=H_{a-1,b-3}(T(2,n))$ via a homomorphism $\gamma_{\ast}:H_{a,b}(R_{1-}(T(2,n)))\rightarrow H_{a-1,b-3}(T(2,n))$ (see Theorem 6.2 in \cite{APS}), looks as follows:
\begin{equation}\label{LESv1}
	\begin{split}
		\cdots \xrightarrow{\makebox[1cm]{}} H_{a+1,b+1}(T(2,n+1)) & \xrightarrow{\makebox[1cm]{\textcolor{blue}{$\alpha_{\ast}$}}} H_{a,b}(P(1,1,n))\xrightarrow{\makebox[1.3cm]{\textcolor{blue}{$\hat{\beta}_{\ast}$}}}H_{a-2,b-4}(T(2,n)) \\
		\xrightarrow{\makebox[2cm]{$  \textcolor{blue}{\hat{\partial}_{\ast}}$}} H_{a-1,b+1}(T(2,n+1)) & \xrightarrow{\makebox[1cm]{\textcolor{blue}{$\alpha_{\ast}$}}} H_{a-2,b}(P(1,1,n))\xrightarrow{\makebox[1cm]{\textcolor{blue}{$\hat{\beta}_{\ast}$}}}H_{a-4,b-4}(T(2,n)) \\
		\xrightarrow{\makebox[2cm]{$  \textcolor{blue}{\hat{\partial}_{\ast}}$}} H_{a-3,b+1}(T(2,n+1)) & \xrightarrow{\makebox[1cm]{\textcolor{blue}{$\alpha_{\ast}$}}}H_{a-4,b}(P(1,1,n))\xrightarrow{\makebox[1cm]{\textcolor{blue}{$\hat{\beta}_{\ast}$}}} \cdots, \\
	\end{split}
\end{equation}
 where $\hat{\beta}_{\ast}=\gamma_{\ast} \circ \beta_{\ast} $ and $\hat{\partial}_{\ast}=\partial_{\ast} \circ \gamma_{\ast}^{-1}$.

\begin{itemize}
\item [(i)] $n$ odd, that is $n=2k+1$ for some integer $k$: In this case we look at the following portion of the long exact sequence (\ref{LESv1}):

\def\AAA{-n}
\def\BBB{-3n}

\begin{equation*}\label{LES_odd_case2}
\begin{tikzcd}[row sep=1cm,column sep=1cm,font=\small]
\underbrace{H_{\AAA,\BBB-4}\left(T(2,n)\right)}_{I}
\arrow{r}{\textcolor{blue}{\hat{\partial}_{\ast}}}
&
\underbrace{H_{\AAA+1,\BBB+1}\left(T(2,n+1)\right)}_{J}
\arrow{d}{\textcolor{blue}{\alpha_*}}
\\
&
\underbrace{H_{\AAA,\BBB}\left(P(1,1,n)\right)}_{G}
\arrow{r}{\textcolor{blue}{\hat{\beta}_{\ast}}}
&
\underbrace{H_{\AAA-2,\BBB-4}\left(T(2,n)\right)}_{L}.
\end{tikzcd}
\end{equation*}

We claim that groups $I$ and $L$ are $0$ and that $J=\ZZ$. Denote the KH groups of the torus knots in this sequence by $H_{x,y}\left(T(2,m)\right)$ when invoking Theorem \ref{torus_thm} in our computations. Group $I$ is $0$ since the bigrading $(x,y)=(-n,-3n-4)$ is outside of the supporting rectangle $\Gamma(T(2,n))$ of $T(2,n)$ which has minimum bigrading $(-n,-3n)$. The same happens with group $L$ since its bigrading $(x,y)=(-n-2,-3n-4)$ is outside of the supporting rectangle $\Gamma(T(2,n))$ of $T(2,n)$. To compute $J$, we need $H_{x,y}\left(T(2,m)\right)$, where $m=n+1$ and $(x,y)=(-n+1,-3n+1)=(-m+2,-3m+4)$. In this case we can see that $(x,y) \in \Delta_{-m}$, $x\equiv m-2 \pmod{4}$ and $$m-2-4\left\lfloor\frac{m-1}{2}\right\rfloor=(n+1)-2-4\left\lfloor\frac{(n+1)-1}{2}\right\rfloor=2k-4\left\lfloor\frac{2k+1}{2}\right\rfloor=-2k=x.$$ Thus, by Theorem \ref{torus_thm}, $J=H_{x,y}\left(T(2,m)\right)=\ZZ$. Since $I=L=0$ and the sequence is exact, $G=H_{-n,-3n}\left(P(1,1,n)\right)=\ZZ$.

\item [(ii)] $n$ even, that is $n=2k$ for some integer $k$: In this case we look at the following portion of the long exact sequence (\ref{LESv1}):
\def\AAA{-n}
\def\BBB{-3n}

\begin{equation*}\label{LES_even_case2}
\begin{tikzcd}[row sep=1cm,column sep=1cm,font=\footnotesize]
\underbrace{H_{\AAA+1,\BBB+1}\left(T(2,n+1)\right)}_{I}
\arrow{r}{\textcolor{blue}{\alpha_*}}
&
\underbrace{H_{\AAA,\BBB}\left(P(1,1,n)\right)}_{G}
\arrow{d}{\textcolor{blue}{\hat{\beta}_{\ast}}}
\\
&
\underbrace{H_{\AAA-2,\BBB-4}\left(T(2,n)\right)}_{J}
\arrow{r}{\textcolor{blue}{\hat{\partial}_{\ast}}}
&
\underbrace{H_{\AAA-1,\BBB+1}\left(T(2,n+1)\right)}_{L}.
\end{tikzcd}
\end{equation*}

We claim that groups $I,J$ and $L$ are $0$. Again,  we denote the KH groups of the torus knots in this sequence by $H_{x,y}\left(T(2,m)\right)$ when invoking Theorem \ref{torus_thm} in our computations. Group $J$ is $0$ since the bigrading $(x,y)=(-n-2,-3n-4)$ is outside of the supporting rectangle $\Gamma(T(2,n))$ of $T(2,n)$ which has minimum bigrading $(-n,-3n)$. To find $I$, we need to compute $H_{x,y}\left(T(2,m)\right)$, where $x=-n+1, y=-3n+1$ and $m=n+1$. Notice that in this case $(x,y)\in \Delta_{-m}$ but  none of the following is true $x= m$, $x = -m$, nor $x \equiv m-2\hspace{-0.4em}\pmod{4}$. Thus, by Theorem \ref{torus_thm}, $J=H_{x,y}\left(T(2,m)\right)=0$. To compute $L$, we need $H_{x,y}\left(T(2,m)\right)$, where $x=-n-1, y=-3n+1$ and $m=n+1$. In this case we can see that $(x,y)$ is not in the diagonals $\Delta_{4-m}$ and $\Delta_{-m}$. Thus, by Theorem \ref{torus_thm}, $L=H_{x,y}\left(T(2,m)\right)=0$. Since $I=J=L=0$ and the sequence is exact, $G=H_{-n,-3n}\left(P(1,1,n)\right)=0$.
\end{itemize}

\item ({\bf Case 5} : We compute $H_{a,b}(K)$ for $(a, b)= (-n+2,-3n+4)$,  the bottom quadrant along $\Delta_{-n}$): If we look at the long exact sequence (\ref{LESv3})  one group further to the left, whether $n$ is odd or even, we get the following:
\def\AAA{-n-2}
\def\BBB{-3n-4}
\begin{equation}\label{LESv3_4}
    \begin{tikzcd}[row sep=1cm,column sep=1cm,font=\footnotesize]
\underbrace{H_{-n+3,-3n+3}\left(P(1,1,n-1)\right)}_{I}
\arrow{r}{\textcolor{blue}{\partial_{\ast}}}
&
\underbrace{H_{-n+3,-3n+5}\left(\pmb{\bigcirc}^{-(n-1)}\#D_h\right)}_{J}
\arrow{d}{\textcolor{blue}{\alpha_*}}
\\
&
\underbrace{H_{-n+2,-3n+4}\left(K\right)}_{G}
\arrow{r}{\textcolor{blue}{\beta_*}}
&
\underbrace{H_{-n+1,-3n+3}\left(P(1,1,n-1)\right)}_{L}.
\end{tikzcd}
\end{equation}

\begin{itemize}
\item [(i)] $n$ odd, that is $n=2k+1$ for some integer $k$: We claim that groups $I$ and $L$ are $0$ and that $J=\ZZ$.  Group $I$ is $0$, by induction, since the bigrading $(x,y)=(-n+3,-3n+3)=(-m+2,-3m)$ is not on the diagonals $\Delta_{4-m}$ and $\Delta_{-m}$. Group $L$ is $0$, by induction, since the bigrading $(x,y)=(-n+1,-3n+3)=(-m,-3m)$ although  on the diagonal $\Delta_{-m}$ for $m$ is even, $x=-m$ is one of the exceptions on the subdiagonal where the KH group is zero. By Corollary~\ref{coro_ODh}, group $J=\ZZ$, since the bigrading $(x,y)=(-n+3,-3n+5)$ is in the supporting set of the KH of $\pmb{\bigcirc}^{-(n-1)}\#D_h$. Therefore, since $I=L=0$, $J=\ZZ$ and the sequence is exact, $G=H_{-n+2,-3n+4}\left(P(1,1,n)\right)=\ZZ$.

\item [(ii)] $n$ even, that is $n=2k$ for some integer $k$: In this case we expand further the long exact sequence (\ref{LESv3_4}) and add the group that corresponds at the right end:

\begin{equation*}\label{LESv3_5}
    \begin{tikzcd}[row sep=large,font=\footnotesize]
I  \arrow{r}{\textcolor{blue}{\partial_{\ast}}}&J \arrow{r}{\textcolor{blue}{\alpha_*}} &\underbrace{H_{-n+2,-3n+4}\left(K\right)}_{G}  \arrow{r}{\textcolor{blue}{\beta_*}} &L \arrow{r}{\textcolor{blue}{\partial_{\ast}}}& \underbrace{H_{-n+1,-3n+5}\left(\pmb{\bigcirc}^{-(n-1)}\#D_h\right)}_{M}.
  \end{tikzcd}
\end{equation*}

We claim that groups $I$ and $M$ are $0$ and that groups $J$ and $L$ are $\ZZ$.  Group $I$ is $0$, by induction, since the bigrading $(x,y)=(-n+3,-3n+3)=(-m+2,-3m)$ is not on the diagonals $\Delta_{4-m}$ and $\Delta_{-m}$. Group $M$ is $0$, by Corollary~\ref{coro_ODh}, since the bigrading $(x,y)=(-n+1,-3n+5)=(-m,-3m+2)$ is not in the supporting set of the KH of $\pmb{\bigcirc}^{-(n-1)}\#D_h$. By Corollary~\ref{coro_ODh}, group $J=\ZZ$, since the bigrading $(x,y)=(-n+3,-3n+5)=(-m+2,-3m+2)$ is in the supporting set of the KH of $\pmb{\bigcirc}^{-(n-1)}\#D_h$. Lastly, $L=\ZZ$, by induction, since the bigrading $(x,y)=(-n+1,-3n+3)=(-m,-3m)$ is on the subdiagonal $\Delta_{-m}$ and $m=n-1$ is odd. Therefore, since $I=M=0$, $J=L=\ZZ$ and the sequence is exact, $G=H_{-n+2,-3n+4}\left(P(1,1,n)\right)=\ZZ \oplus \ZZ$.
\end{itemize}

\item  ({\bf Case 6} : We compute $H_{a,b}(K)$ for $(a, b)= (-n-2,-3n)$,  the bottom quadrant along $\Delta_{4-n}$): In this case, smoothing at crossing $v_1$ as we did in case 4, whether $n$ is odd or even, we obtain the following portion of the long exact sequence (\ref{LESv1}):
\def\AAA{-n}
\def\BBB{-3n}
\begin{equation*}\label{LES_odd_case60}
    \begin{tikzcd}[row sep=1cm,column sep=1cm,font=\small]
\underbrace{H_{-n-2,-3n-4}\left(T(2,n)\right)}_{I}
\arrow{r}{\textcolor{blue}{\hat{\partial}_{\ast}}}
&
\underbrace{H_{-n-1,-3n+1}\left(T(2,n+1)\right)}_{J}
\arrow{d}{\textcolor{blue}{\alpha_*}}
\\
&
\underbrace{H_{-n-2,-3n}\left(P(1,1,n)\right)}_{G}
\arrow{r}{\textcolor{blue}{\hat{\beta}_{\ast}}}
&
\underbrace{H_{-n-4,-3n-4}\left(T(2,n)\right)}_{L}.
\end{tikzcd}
\end{equation*}

\begin{itemize}
\item [(i)] $n$ odd, that is $n=2k+1$ for some integer $k$: We claim that groups $I$ and $L$ are $0$ and that $J=\ZZ$. Group $I$ is $0$ since the bigrading $(x,y)=(-n-2,-3n-4)$ is outside of the supporting rectangle $\Gamma(T(2,n))$ which has minimum bigrading $(-n,-3n)$. The same happens with group $L$ since its bigrading $(x,y)=(-n-4,-3n-4)$ is outside of the supporting rectangle $\Gamma(T(2,n))$. To compute $J$, we need $H_{x,y}\left(T(2,m)\right)$, where $(x,y)=(-n-1,-3n+1)=(-m,-3m+4)$ and $m=n+1$. In this case we can see that $(x,y) \in \Delta_{4-m}$, $x\equiv m \pmod{4}$ and $$m-4\left\lfloor\frac{m}{2}\right\rfloor=(n+1)-4\left\lfloor\frac{(n+1)}{2}\right\rfloor=2k+2-4\left\lfloor\frac{2k+2}{2}\right\rfloor=-2k-2=x.$$ Thus, by Theorem \ref{torus_thm}, $J=H_{x,y}\left(T(2,m)\right)=\ZZ$. Since $I=L=0$ and the sequence is exact, $G=H_{-n-2,-3n}\left(P(1,1,n)\right)=\ZZ$.

\item [(ii)]$n$ even, that is $n=2k$ for some integer $k$: We claim that groups $I$ and $L$ are $0$ and that $J=\Zd$. Group $I$ is $0$ since the bigrading $(x,y)=(-n-2,-3n-4)$ is outside of the supporting rectangle $\Gamma(T(2,n))$ which has minimum bigrading $(-n,-3n)$. The same happens with group $L$ since its bigrading $(x,y)=(-n-4,-3n-4)$ is outside of the supporting rectangle $\Gamma(T(2,n))$. To compute $J$, we need $H_{x,y}\left(T(2,m)\right)$, where $(x,y)=(-n-1,-3n+1)=(-m,-3m+4)$ and $m=n+1$. In this case we can see that $(x,y) \in \Delta_{4-m}$, $x\equiv m-2 \pmod{4}$ and $$m-2-4\left\lfloor\frac{m-1}{2}\right\rfloor=(n+1)-2-4\left\lfloor\frac{(n+1)-1}{2}\right\rfloor=2k-1-4\left\lfloor\frac{2k}{2}\right\rfloor=-2k-1=x.$$ Thus, by Theorem \ref{torus_thm}, $J=H_{x,y}\left(T(2,m)\right)=\Zd$. Since $I=L=0$ and the sequence is exact, $G=H_{-n-2,-3n}\left(P(1,1,n)\right)=\Zd$.
\end{itemize}

\item ({\bf Case 7} : We compute $H_{a,b}(K)$ for $(a, b)= (-n+2,-3n+8)$,  the bottom quadrant along $\Delta_{4-n}$):

\begin{itemize}
\item [(i)] $n$ odd, that is $n=2k+1$ for some integer $k$: In this case we do the smoothings at crossing $v_1$ to obtain the following portion of the long exact sequence (\ref{LESv1}):

\begin{equation}\label{LES_odd_case71}
    \begin{tikzcd}[row sep=1cm,column sep=1cm,font=\small]
\underbrace{H_{-n+2,-3n+4}\left(T(2,n)\right)}_{I}
\arrow{r}{\textcolor{blue}{\hat{\partial}_{\ast}}}
&
\underbrace{H_{-n+3,-3n+9}\left(T(2,n+1)\right)}_{J}
\arrow{d}{\textcolor{blue}{\alpha_*}}
\\
&
\underbrace{H_{-n+2,-3n+8}\left(K\right)}_{G}
\arrow{r}{\textcolor{blue}{\hat{\beta}_{\ast}}}
&
\underbrace{H_{-n,-3n+4}\left(T(2,n)\right)}_{L}
\end{tikzcd}
\end{equation}

We claim that $I=0$, $J=\ZZ$ and that $L=\Zd$. By Theorem \ref{torus_thm}, group $I$ is $0$, since the bigrading $(x,y)=(-n+2,-3n+4)$ although  on the subdiagonal $\Delta_{-n}$, $x=-n+2$ is one of the exceptions on the subdiagonal where the KH group is zero. To compute $J$, we need $H_{x,y}\left(T(2,m)\right)$, where $m=n+1$ and $(x,y)=(-n+3,-3n+9)=(-m+4,-3m+12)$. In this case we can see that $(x,y) \in \Delta_{4-m}$, $x\equiv m \pmod{4}$ and $$m-4\left\lfloor\frac{m}{2}\right\rfloor=(n+1)-4\left\lfloor\frac{(n+1)}{2}\right\rfloor=2k+2-4\left\lfloor\frac{2k+2}{2}\right\rfloor=-2k-2\leq x.$$ Thus, by Theorem \ref{torus_thm}, $J=H_{x,y}\left(T(2,m)\right)=\ZZ$. To compute $L$, we need $H_{x,y}\left(T(2,m)\right)$, where $m=n$ and $(x,y)=(-n,-3n+4)=(-m,-3m+4)$. In this case we can see that $(x,y) \in \Delta_{4-m}$, $x\equiv m-2 \pmod{4}$ and $$m-2-4\left\lfloor\frac{m-1}{2}\right\rfloor=n-2-4\left\lfloor\frac{n-1}{2}\right\rfloor=2k-1-4\left\lfloor\frac{2k}{2}\right\rfloor=-2k-1=x.$$ Thus, by Theorem \ref{torus_thm}, $L=H_{x,y}\left(T(2,m)\right)=\Zd$. Now we expand further the long exact sequence (\ref{LES_odd_case71}) by adding the group that corresponds to the right to obtain:

\begin{equation*}
    \begin{tikzcd}[row sep=large,font=\small]
I  \arrow{r}{\textcolor{blue}{\hat{\partial}_{\ast}}}&J \arrow{r}{\textcolor{blue}{\alpha_*}} &\underbrace{H_{-n+2,-3n+8}\left(K\right)}_{G}  \arrow{r}{\textcolor{blue}{\hat{\beta}_{\ast}}} &L \arrow{r}{\textcolor{blue}{\hat{\partial}_{\ast}}}& \underbrace{H_{-n+1,-3n+9}\left(T(2,n+1)\right)}_{M}.
  \end{tikzcd}
\end{equation*}

We claim that $M=0$ and that the sequence splits. To compute $M$, we need $H_{x,y}\left(T(2,m)\right)$, where $m=n+1$ and $(x,y)=(-n+1,-3n+9)=(-m+2,-3m+12)$. In this case $M=0$, by Theorem \ref{torus_thm}, since the bigrading $(x,y)$ is not on the diagonals $\Delta_{4-m}$ nor $\Delta_{-m}$. Since $J=\ZZ$ and $L=\Zd$ the only possibilities for $G$ are $\ZZ$ or $\ZZ \oplus \Zd$. By Proposition \ref{torsion_lemma}, $G$ has $\Zd$ torsion, therefore $G=\ZZ \oplus \Zd$ and the sequence splits.

\item [(ii)] $n$ even, that is $n=2k$ for some integer $k$: Again, we do the smoothings at crossing $v_1$ to obtain  the long exact sequence (\ref{LES_odd_case71}) as in the previous case, which we write already expanded to the right:

\begin{equation*}
    \begin{tikzcd}[row sep=large,font=\small]
I  \arrow{r}{\textcolor{blue}{\hat{\partial}_{\ast}}}&J \arrow{r}{\textcolor{blue}{\alpha_*}} &\underbrace{H_{-n+2,-3n+8}\left(K\right)}_{G}  \arrow{r}{\textcolor{blue}{\hat{\beta}_{\ast}}} &L \arrow{r}{\textcolor{blue}{\hat{\partial}_{\ast}}}& \underbrace{H_{-n+1,-3n+9}\left(T(2,n+1)\right)}_{M}.
  \end{tikzcd}
\end{equation*}

$I, J,G,L$ are defined as in the sequence (\ref{LES_odd_case71}) and $M$ is defined above. We claim that, in this case, $I=\ZZ, \ J=\Zd, \ L=\ZZ$ and that $M=0$. To compute $I$, we need $H_{x,y}\left(T(2,m)\right)$, where $m=n$ and $(x,y)=(-n+2,-3n+4)=(-m+2,-3m+4)$. In this case we can see that $(x,y) \in \Delta_{-m}$, $x\equiv m-2 \pmod{4}$ and $$m-2-4\left\lfloor\frac{m-1}{2}\right\rfloor=n-2-4\left\lfloor\frac{n-1}{2}\right\rfloor=2k-2-4\left\lfloor\frac{2k-1}{2}\right\rfloor=2k-2-4(k-1)=-2k+2= x.$$ Thus, by Theorem \ref{torus_thm}, $I=H_{x,y}\left(T(2,m)\right)=\ZZ$. To compute $J$, we need $H_{x,y}\left(T(2,m)\right)$, where $m=n+1$ and $(x,y)=(-n+3,-3n+9)=(-m+4,-3m+12)$. In this case we can see that $(x,y) \in \Delta_{4-m}$, $x\equiv m-2 \pmod{4}$ and $$m-2-4\left\lfloor\frac{m-1}{2}\right\rfloor=n-1-4\left\lfloor\frac{n}{2}\right\rfloor=2k-1-4\left\lfloor\frac{2k}{2}\right\rfloor=-2k-1\leq x=-m+4 \leq m-6.$$ Thus, by Theorem \ref{torus_thm}, $J=H_{x,y}\left(T(2,m)\right)=\Zd$. To compute $L$, we need $H_{x,y}\left(T(2,m)\right)$, where $m=n$ and $(x,y)=(-n,-3n+4)=(-m,-3m+4)$. In this case we can see that $(x,y) \in \Delta_{4-m}$, $x\equiv m \pmod{4}$ and $$m-4\left\lfloor\frac{m}{2}\right\rfloor=n-4\left\lfloor\frac{n}{2}\right\rfloor=2k-4\left\lfloor\frac{2k}{2}\right\rfloor=-2k=x.$$ Thus, by Theorem \ref{torus_thm}, $L=H_{x,y}\left(T(2,m)\right)=\ZZ$. Moreover, $M=0$ by exactly the same reasoning as in (i). Thus we have the exact sequence:
\begin{equation}\label{LES_even_case72}
    \begin{tikzcd}[row sep=large,font=\small]
\ZZ  \arrow{r}{\textcolor{blue}{\hat{\partial}_{\ast}}}&\Zd \arrow{r}{\textcolor{blue}{\alpha_*}} &G  \arrow{r}{\textcolor{blue}{\hat{\beta}_{\ast}}} &\ZZ \arrow{r}{\textcolor{blue}{\hat{\partial}_{\ast}}}& 0.
  \end{tikzcd}
\end{equation}

The only possibilities for the first $\hat{\partial}_{\ast}$ in the sequence (\ref{LES_even_case72}) are $\hat{\partial}_{\ast}=0$ or $\hat{\partial}_{\ast}$ is surjective.\\
Suppose that $\hat{\partial}_{\ast}$ is surjective. Then $\operatorname{im}(\hat{\partial}_{\ast})=\operatorname{ker}(\alpha_{\ast})=\Zd$, so $\alpha_{\ast}=0$. Hence, $\hat{\beta}_{\ast}$ is an isomorphism, and therefore $G \cong \ZZ$, contradicting Proposition \ref{torsion_lemma}, which states that $G$ has nontrivial $\Zd$ torsion. Thus $\hat{\partial}_{\ast}=0$ and we have the following short exact sequence 
\begin{equation*}
    \begin{tikzcd}[row sep=large,font=\small]
0  \arrow{r}{\textcolor{blue}{\hat{\partial}_{\ast}}}&\Zd \arrow{r}{\textcolor{blue}{\alpha_*}} &G  \arrow{r}{\textcolor{blue}{\hat{\beta}_{\ast}}} &\ZZ \arrow{r}{\textcolor{blue}{\hat{\partial}_{\ast}}}& 0,
  \end{tikzcd}
\end{equation*}
and since $\ZZ$ is free, we conclude that $G=\ZZ \oplus \Zd$. 

\end{itemize}

\end{itemize}

\end{proof}

\begin{corollary} \label{p11n_ranks}
    Let $K=P(1,1,n)$ be a pretzel link with $n\geq3$ and let $c_{a,b}=\operatorname{rank}_{\mathbb Z}
H_{a,b}(K)$. Then

     \begin{enumerate}
\renewcommand{\labelenumi}{(\roman{enumi})}
\item If $n$ is odd, then :
\[ 
	c_{a,b}=  \left\{   \begin{array}{ll}
        1   & \mbox{for $(a,b)\in \Delta_{4-n}$ where $a=n\pm 2$ or $-n-2$,}\\
		0 & \mbox{for $(a,b)\in \Delta_{4-n}$ where $a=\pm n$,} \\
		1  & \mbox{for $(a,b)\in \Delta_{4-n}$ where $a \equiv n\hspace{-0.8em}\pmod{2}$ and $-n+2\leq a \leq n-4$,} \\	
       1 & \mbox{for $(a,b)\in \Delta_{-n}$ where $a \equiv n\hspace{-0.8em}\pmod{2}$ and $a \neq n\pm 2$,}\\
		0           & \mbox{otherwise.}
	\end{array}
	\right.
	\]  
\item If $n$ is even, then :
\[ 
	c_{a,b}=  \left\{   \begin{array}{ll}
        1   & \mbox{for $(a,b)\in \Delta_{4-n}$ where $a=n\pm 2$ or $-n$,}\\
		0 & \mbox{for $(a,b)\in \Delta_{4-n}$ where $a=n$ or $-n-2$,} \\
		1  & \mbox{for $(a,b)\in \Delta_{4-n}$ where $a \equiv n\hspace{-0.8em}\pmod{2}$ and $-n+2\leq a \leq n-4$,} \\
        2  & \mbox{for $(a,b)\in \Delta_{-n}$ where $a = -n+2$,} \\
       1 & \mbox{for $(a,b)\in \Delta_{-n}$ where $a \equiv n\hspace{-0.8em}\pmod{2}$ and $a \neq -n+2,-n$ nor $n\pm2$,}\\
		0           & \mbox{otherwise.}
	\end{array}
	\right.
	\]  
\end{enumerate}	
\end{corollary}

\begin{remark}
Let 
\[
\mathcal P_{K}(t,A)
=\sum_{(a,b)\in\Delta_{4-n}}c_{a,b}
t^aA^{b}+\sum_{(a,b)\in\Delta_{-n}}c_{a,b}
t^aA^{b},
\]
be the two variable Poincar\'e polynomial of $K$. Then, since $(-i)^a(i)^b=i^{b-a}$,

\[
\begin{aligned}
\mathcal P_{K}(-i,iA)
&=\sum_{(a,b)\in\Delta_{4-n}}c_{a,b}
i^{b-a}A^{b}+\sum_{(a,b)\in\Delta_{-n}}c_{a,b}
i^{b-a}A^{b}\\
\\
&= \sum_{(a,b)\in\Delta_{4-n}}
(-1)^{\frac{b-a}{2}} c_{a,b}A^{b}+\sum_{(a,b)\in\Delta_{-n}}
(-1)^{\frac{b-a}{2}}c_{a,b}A^{b}\\
\\
&= \sum_{(a,b)\in\Delta_{4-n}}
(-1)^{\tau(S)} c_{a,b}A^{b}+\sum_{(a,b)\in\Delta_{-n}}
(-1)^{\tau(S)}c_{a,b}A^{b}\\
\\
&=[K].
\end{aligned}
\]
For the first diagonal, we have
\[
\frac{b-a}{2}
=\frac{a+4-n}{2}
=\frac{a-n}{2}+2.
\]

Consequently,
\[
(-1)^{\frac{b-a}{2}}
=(-1)^{\frac{a-n}{2}}.
\]

For the second diagonal, we have
\[
\frac{b-a}{2}=\frac{a-n}{2}.
\]
Thus, 
\[
\begin{aligned}
  [K] &=\sum_{(a,b)\in\Delta_{4-n}}
(-1)^{\frac{a-n}{2}} c_{a,b}A^{2a+4-n}+\sum_{(a,b)\in\Delta_{-n}}
(-1)^{\frac{a-n}{2}}c_{a,b}A^{2a-n}\\
\\
&= \sum_{a=-n-2}^{n+2}
(-1)^{\frac{a-n}{2}} c_{a,b}A^{2a+4-n}+\sum_{a=-n-2}^{n+2}
(-1)^{\frac{a-n}{2}}c_{a,b}A^{2a-n},
\end{aligned}
\]
where both summations are restricted to $a\equiv n\pmod 2$ as in the proof of Theorem~\ref{thm_los_p11n}.
\end{remark}

\begin{corollary}
Let $K=P(1,1,n)$, where $n\geq 3$.
The graded Euler characteristic of the Khovanov homology groups computed above yields the unreduced Kauffman bracket polynomial of $K$,
\[
 [K]
=-A^{n+8}+A^{n-4}+(-1)^{n+1}
\left(A^{-3n+4}+A^{-3n-4}\right).
\]
Moreover, this expression agrees with the Kauffman
bracket polynomial obtained in \cite{HM}.
\end{corollary}

\begin{proof}
    Consider the following geometric sums.
    \[S_1=\sum_{a=-n-2}^{n+2}
(-1)^{\frac{a-n}{2}} A^{2a+4-n}=-A^{n+8}+A^{n+4}-A^n+A^{n-4}-A^{n-8}
+\cdots+(-1)^n A^{-3n+4}+(-1)^{n+1}A^{-3n},\] and
\[S_2= \sum_{a=-n-2}^{n+2}
(-1)^{\frac{a-n}{2}} A^{2a-n}=-A^{n+4}+A^n-A^{n-4}+A^{n-8}-A^{n-12}+\cdots+(-1)^n A^{-3n}+(-1)^{n+1}A^{-3n-4}.\]
Again, both summations are restricted to $a\equiv n\pmod{2}$. For $n$ odd, Corollary~\ref{p11n_ranks} implies that, along the diagonal $\Delta_{4-n}$, all ranks $c_{a,b}$ are equal to $1$, except when $a=\pm n$, in which case $c_{a,b}=0$. Similarly, along the diagonal $\Delta_{-n}$, all ranks $c_{a,b}$ are equal to $1$, except when $a=n\pm 2$, in which case $c_{a,b}=0$. Thus, accounting for these exceptional cases, for $n$ odd, we obtain:
\[
\begin{aligned}
    [K] &= S_1-\left(A^{n+4}-A^{-3n+4}\right) + S_2 - \left(-A^{n+4}-A^{n-4}\right)\\
    &=-A^{n+8}+A^{n-4}+A^{-3n+4}+A^{-3n-4}.
\end{aligned}
\]
In the last equality we use the fact that $S_1+S_2$ telescopes.
For $n$ even, Corollary~\ref{p11n_ranks} implies that, along the diagonal $\Delta_{4-n}$, all ranks $c_{a,b}$ are equal to $1$, except when $a=-n-2, n$, in which case $c_{a,b}=0$. Similarly, along the diagonal $\Delta_{-n}$, all ranks $c_{a,b}$ are equal to $1$, except when $a=-n, -n+2, n-2,n+2$, in which case $c_{a,b}=0$ for $a=-n, n-2, n+2$ and $c_{a,b}=2$ for $a=-n+2$. Thus, accounting for these exceptional cases, for $n$ even, we obtain:
\[
\begin{aligned}
    [K] &= S_1-\left(A^{n+4}-A^{-3n}\right) + S_2 - \left(A^{-3n}-A^{n-4}+A^{n+4}\right) +\left(-A^{-3n+4}\right)\\
    &=-A^{n+8}+A^{n-4}-A^{-3n+4}-A^{-3n-4}.
\end{aligned}
\]
Therefore,
\[
[K]=-A^{n+8}+A^{n-4}+(-1)^{n+1}
\left(A^{-3n+4}+A^{-3n-4}\right).
\]

Now, by Theorem 4.4 in \cite{HM},
\[
\begin{aligned}
\langle K\rangle
={}&A^{n+2}(-A^2-A^{-2})^2+(n+2)A^n(-A^2-A^{-2})\\
&+\sum_{j=2}^{n+2}
\left[\binom{n+1}{j-1}+\binom{n}{j-1}\right]\\
&\qquad\cdot A^{n+2(1-j)}
(-A^2-A^{-2})^{j-2}\\
&+\sum_{j=2}^{n}\binom{n}{j}
A^{n+2(1-j)}(-A^2-A^{-2})^j.
\end{aligned}
\]

In the above formula $\binom{n}{k}=0$ for $k>n$. Let $w=-A^2-A^{-2}$, then
\[
\begin{aligned}
\langle K\rangle
={}&A^{n+2}w^2+(n+2)A^nw\\
&+\sum_{j=2}^{n+2}
\left[\binom{n+1}{j-1}+\binom{n}{j-1}\right]\cdot A^{n+2-2j}
w^{j-2}\\
&+\sum_{j=2}^{n}\binom{n}{j}
A^{n+2-2j}w^j.
\end{aligned}
\]

Let $y=A^{-2}w=-1-A^{-4}$, then $1+y=-A^{-4}$. Let \[\Sigma_1= \sum_{j=2}^{n+2}
\left[\binom{n+1}{j-1}+\binom{n}{j-1}\right]\cdot A^{n+2-2j}
w^{j-2} \qquad \mathrm{and} \qquad \Sigma_2=\sum_{j=2}^{n}\binom{n}{j}
A^{n+2-2j}w^j.\]

Then 
\[
\begin{aligned}
    w\Sigma_1 &= \sum_{j=2}^{n+2}
\left[\binom{n+1}{j-1}+\binom{n}{j-1}\right]\cdot A^{n+2-2j}
w^{j-1}\\
&=A^{n}\left[\sum_{j=2}^{n+2}
\left[\binom{n+1}{j-1}+\binom{n}{j-1}\right]\cdot \left(A^{-2}w\right)^{j-1}\right]\\
&\overset{(k=j-1)}{=} A^{n}\left[\sum_{k=1}^{n+1}
\left[\binom{n+1}{k}+\binom{n}{k}\right]\cdot y^{k}\right]\\
&=A^{n}\left[(1+y)^{n+1}-1+(1+y)^{n}-1\right]\\
&=A^{n}\left[(1+y)^{n}(2+y)-2\right].
\end{aligned}
\]
Moreover,
\[
\begin{aligned}
    \Sigma_2 &= \sum_{j=2}^{n}\binom{n}{j}
A^{n+2-2j}w^j\\
&=A^{n+2} \sum_{j=2}^{n}\binom{n}{j}
\left(A^{-2}w\right)^j\\
&=A^{n+2} \sum_{j=2}^{n}\binom{n}{j}
y^j\\
&=A^{n+2}\left[(1+y)^{n}-1-ny\right].
\end{aligned}
\]
Thus, $w\Sigma_2=A^{n+2}w\left[(1+y)^{n}-1-ny\right].$ This implies that,
\[
\begin{aligned}
w \cdot \langle K\rangle
={}&A^{n+2}w^3+(n+2)A^nw^2+w\Sigma_1 + w\Sigma_2\\
&= A^{n+2}w^3+(n+2)A^nw^2\\
&+A^{n}\left[(1+y)^{n}(2+y)-2\right]\\
&+ A^{n+2}w\left[(1+y)^{n}-1-ny\right]\\
\\
&= A^{n+2}w^3+(n+2)A^nw^2\\
&+A^{n}\left[(-A^{-4})^{n}(1-A^{-4})-2\right]\\
&+ A^{n+2}w\left[(-A^{-4})^{n}-1-n\left(-1-A^{-4}\right)\right]\\
\\
&= -A^{n+8}+A^{n-4}+(-1)^{n+1}
\left(A^{-3n+4}+A^{-3n-4}\right)\\
&=[K].
\end{aligned}
\]

That is, $(-A^2-A^{-2})\langle K\rangle=[K]$.
\end{proof}
For completeness, the corresponding reduced Kauffman bracket polynomial is given by:
\[
\begin{aligned}
\langle K\rangle&=\frac{-A^{n+8}+A^{n-4}+(-1)^{n+1}
\left(A^{-3n+4}+A^{-3n-4}\right)}{(-A^2-A^{-2})}\\
\\
&= A^{n+6}-A^{n+2}+A^{n-2}+2\sum_{k=1}^{n-2}(-1)^k A^{n-2-4k}+(-1)^{n+1}A^{-3n+2}+(-1)^nA^{-3n-2}.
\end{aligned}
\]

\section{Future Directions}\label{FutureDirections}

A natural direction for further research is to extend the inductive techniques developed in this article to determine the integral Khovanov homology of the families of pretzel knots $P(1,1,\ldots,1,n)$, $P(l,m,n)$, and $P(-2,3,2n+1)$. In particular, one may seek to describe their torsion subgroups and the supporting diagonals. The latter family is especially interesting because it contains homologically thick knots, including $8_{19}=P(-2,3,3)$, $10_{124}=P(-2,3,5)$, and the nonalternating pretzel knot $P(-2,3,7)$; see A. Manion~\cite{Man}.

\ 

Beyond these specific families, it would be worthwhile to investigate whether the inductive framework developed here can be adapted to other constructions of knots and links. In particular, one may explore how skein exact sequences interact with satellite operations and whether suitable recursive descriptions can be obtained at the level of chain complexes, rather than solely at the level of homology. Such an approach could provide a systematic way to study the behavior of integral Khovanov homology under these constructions, potentially revealing relationships between the homological features of a knot and those of the knots obtained from it through cabling or Whitehead doubling.

\

Indeed, another direction would be to investigate the Khovanov homology of satellite knots whose companion knots belong to the family $P(1,1,n)$. In particular, one could consider the two families
\[
K_{n,m}=\big(P(1,1,n)\big)_{2,2m+1}
\quad\text{and}\quad
W_{n,m}=\operatorname{Wh}_m(P(1,1,n)),
\]
where the former denotes the $(2,2m+1)$-cable of $P(1,1,n)$ and the latter its $m$-twisted Whitehead double, with a fixed clasp convention. For results concerning the Khovanov homology of cable links and twisted Whitehead doubles, see K. Tagami~\cite{Tag}. It would be particularly interesting to investigate whether the inductive techniques developed here can be adapted to these satellite constructions and whether the resulting homology groups exhibit regular patterns in their supporting diagonals, free ranks, and torsion subgroups.

\addtocontents{toc}{\protect\setcounter{tocdepth}{0}}
\section*{Acknowledgements}
GMV acknowledges the support from the National Science Foundation (DMS-2212736) during the initial stages of this work.
\addtocontents{toc}{\protect\setcounter{tocdepth}{2}} 

\addtocontents{toc}{\protect\setcounter{tocdepth}{0}}
\section*{Declaration of AI Use}
ChatGPT was used to assist with editing portions of the manuscript and developing the code used to generate some of the figures.
\addtocontents{toc}{\protect\setcounter{tocdepth}{2}} 

\printauthoraddresses

\newpage
\appendix

\numberwithin{figure}{section}
\renewcommand{\thefigure}{\thesection.\arabic{figure}}

\appendixcover{Differentials of Enhanced Kauffman States with bidegree $(-n+4,-3n+8)$}\label{Apdx}


\begin{figure}[H]
    \centering
    \includegraphics[width=0.95\linewidth]{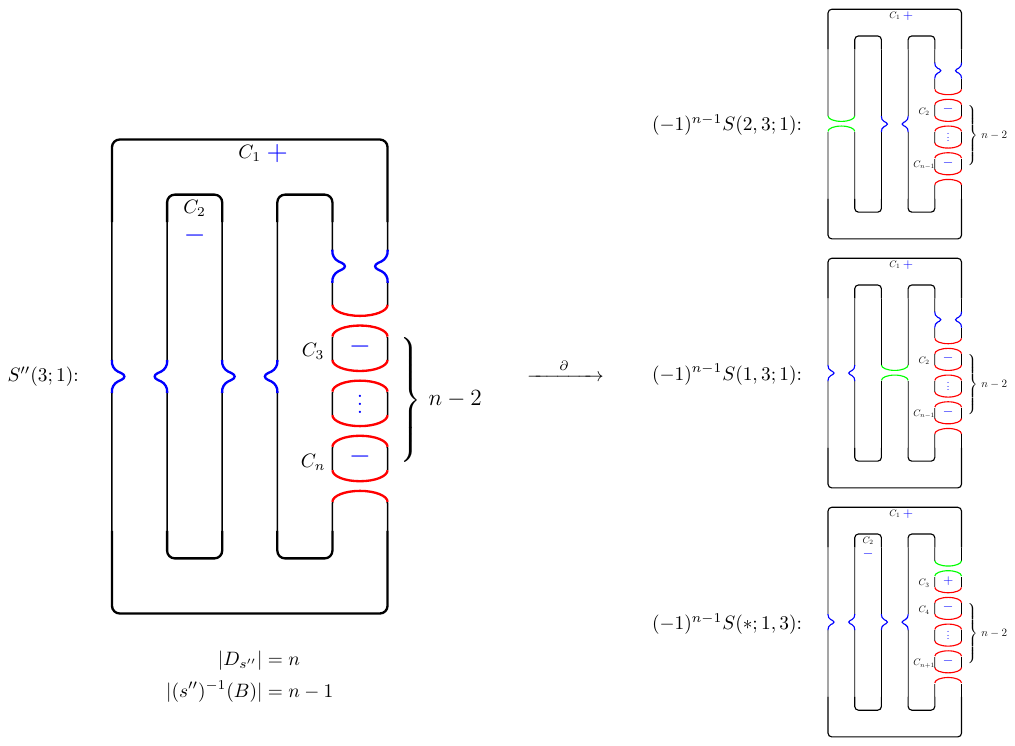}
    \caption{Differential of the enhanced Kauffman state 
$S^{\prime\prime}(3;1)$. The differential decomposes as the sum of
$X_n(3,1)=S(*;1,3)$ multiplied by $(-1)^{n-1}$ and $Y_n(3,1)=S(1,3;1)+S(2,3;1)$ multiplied by $(-1)^{n-1}$. See Definition~\ref{def_prebordes1}.}
    \label{fig:s"(3;1)}
\end{figure}

\begin{figure}
    \centering
    \includegraphics[width=0.95\linewidth]{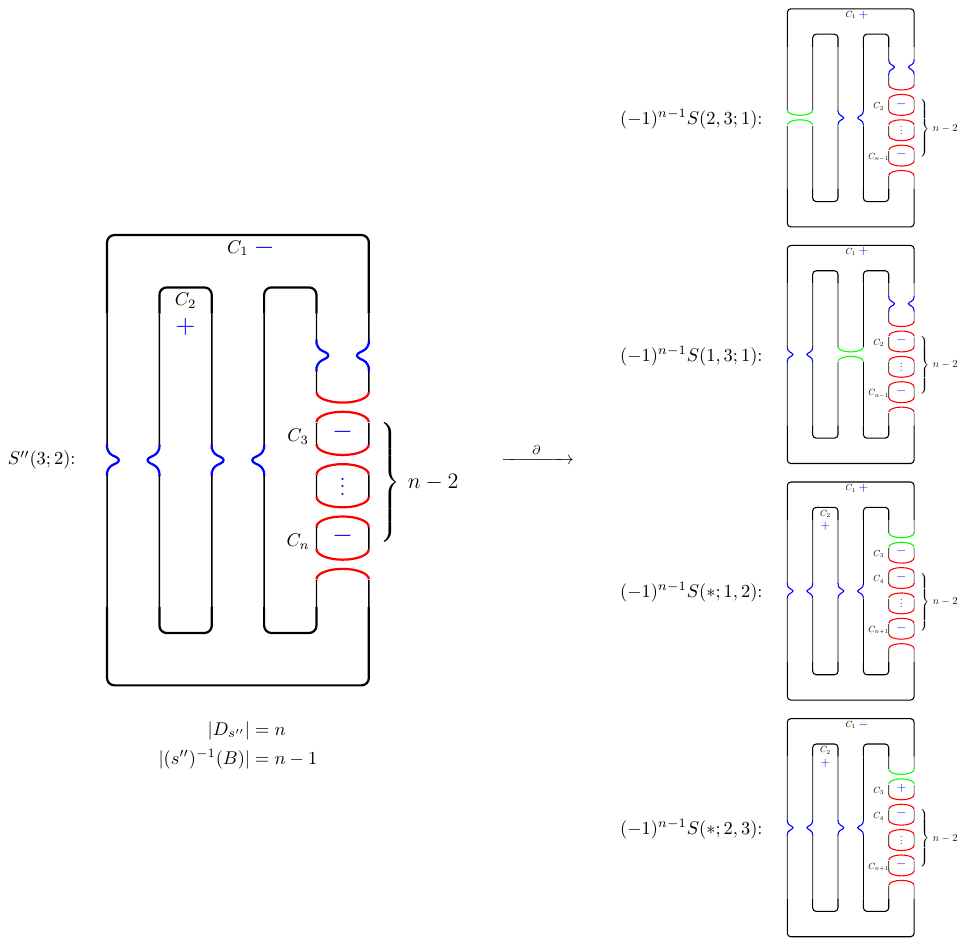}
    \caption{Differential of the enhanced Kauffman state 
$S^{\prime\prime}(3;2)$. The differential decomposes as the sum of
$X_n(3,2)=S(*;1,2) + S(*;2,3)$ multiplied by $(-1)^{n-1}$ and $Y_n(3,2)=S(1,3;1)+S(2,3;1)$ multiplied by $(-1)^{n-1}$. See Definition~\ref{def_prebordes1}.}
    \label{fig:s"(3;2)}
\end{figure}

\begin{figure}
    \centering
    \includegraphics[width=0.95\linewidth]{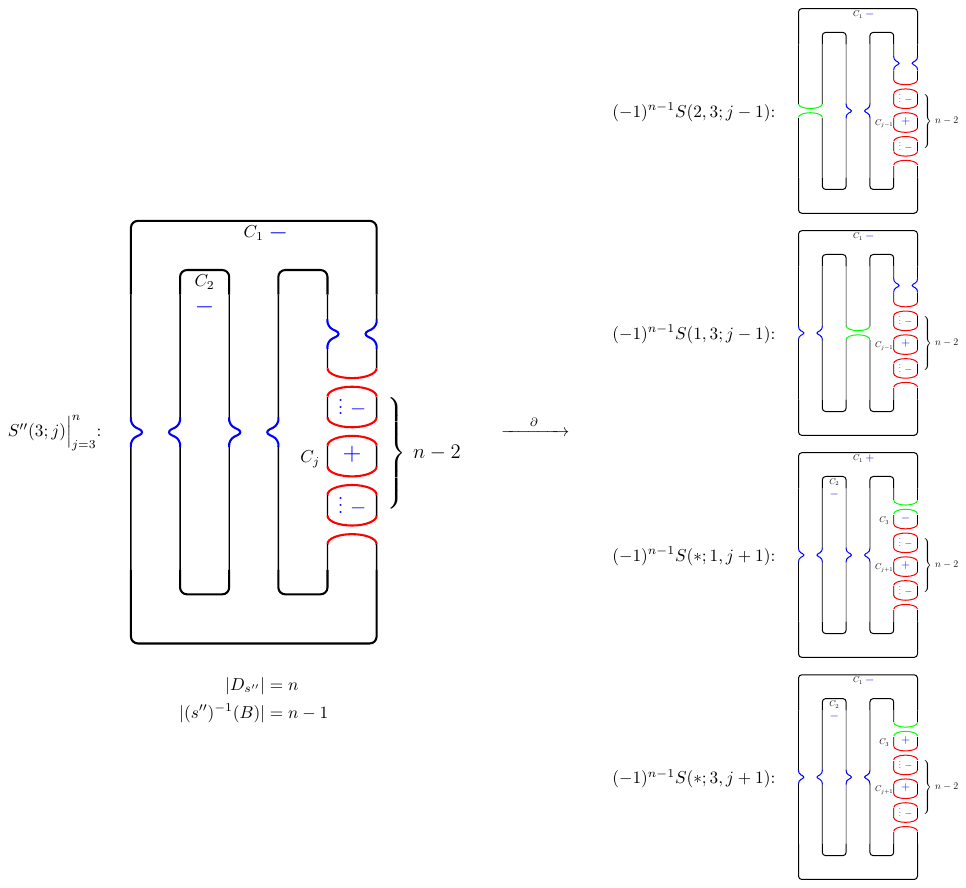}
    \caption{Differential of the enhanced Kauffman states 
$S^{\prime\prime}(3;j) \big\vert_{j=3}^{n}$. The differential decomposes as the sum of
$X_n(3,j)=S(*;1,j+1) + S(*;3,j+1)$ multiplied by $(-1)^{n-1}$ and $Y_n(3,j)=S(1,3;j-1)+S(2,3;j-1)$ multiplied by $(-1)^{n-1}$. See Definition~\ref{def_prebordes1}.}
    \label{fig:s"(3;j)}
\end{figure}

\begin{figure}
    \centering
    \includegraphics[width=0.95\linewidth]{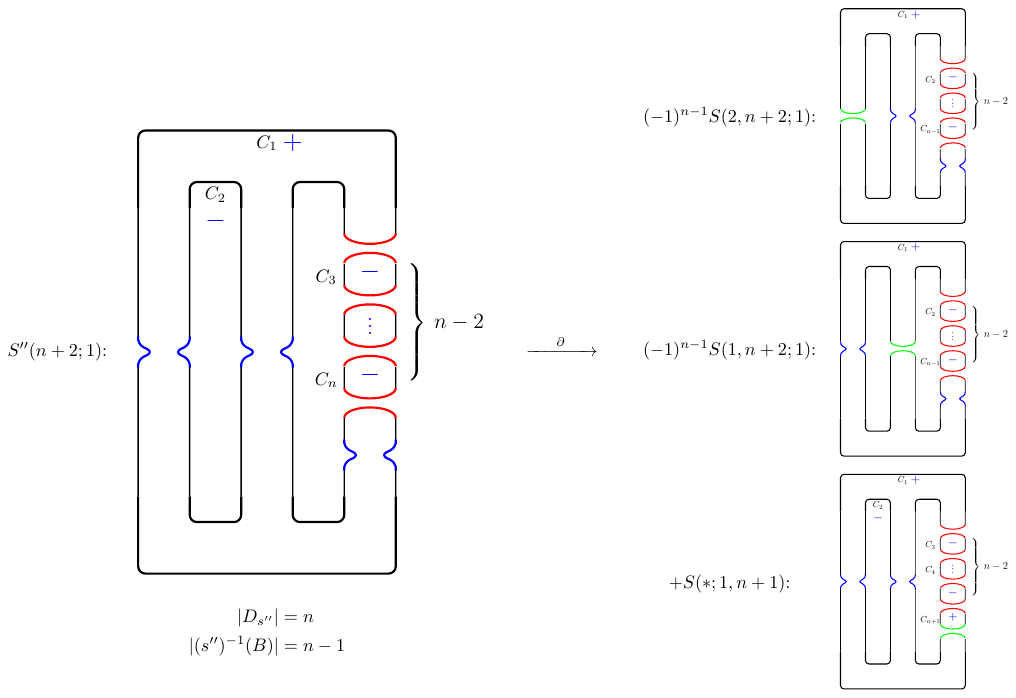}
    \caption{Differential of the enhanced Kauffman state 
$S^{\prime\prime}(n+2;1)$. The differential decomposes as the sum of
$X_n(n+2,1)=S(*;1,n+1)$ and $Y_n(n+2,1)=S(1,n+2;1)+S(2,n+2;1)$ multiplied by $(-1)^{n-1}$. See Definition~\ref{def_prebordes1}.}
    \label{fig:s"(n+2;1)}
\end{figure}

\begin{figure}
    \centering
    \includegraphics[width=0.95\linewidth]{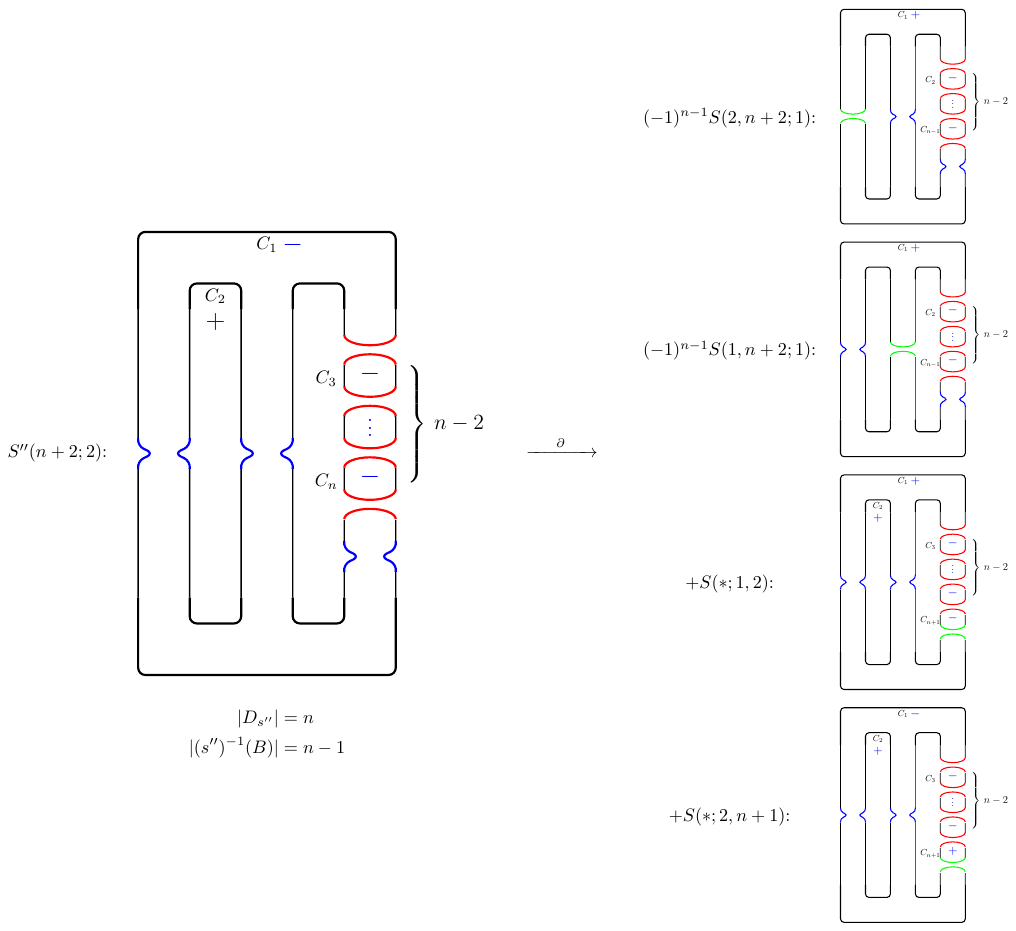}
    \caption{Differential of the enhanced Kauffman state 
$S^{\prime\prime}(n+2;2)$. The differential decomposes as the sum of
$X_n(n+2,2)=S(*;1,2) + S(*;2,n+1)$ and $Y_n(n+2,2)=S(1,n+2;1)+S(2,n+2;1)$ multiplied by $(-1)^{n-1}$. See Definition~\ref{def_prebordes1}.}
    \label{fig:s"(n+2;2)}
\end{figure}

\begin{figure}
    \centering
    \includegraphics[width=0.95\linewidth]{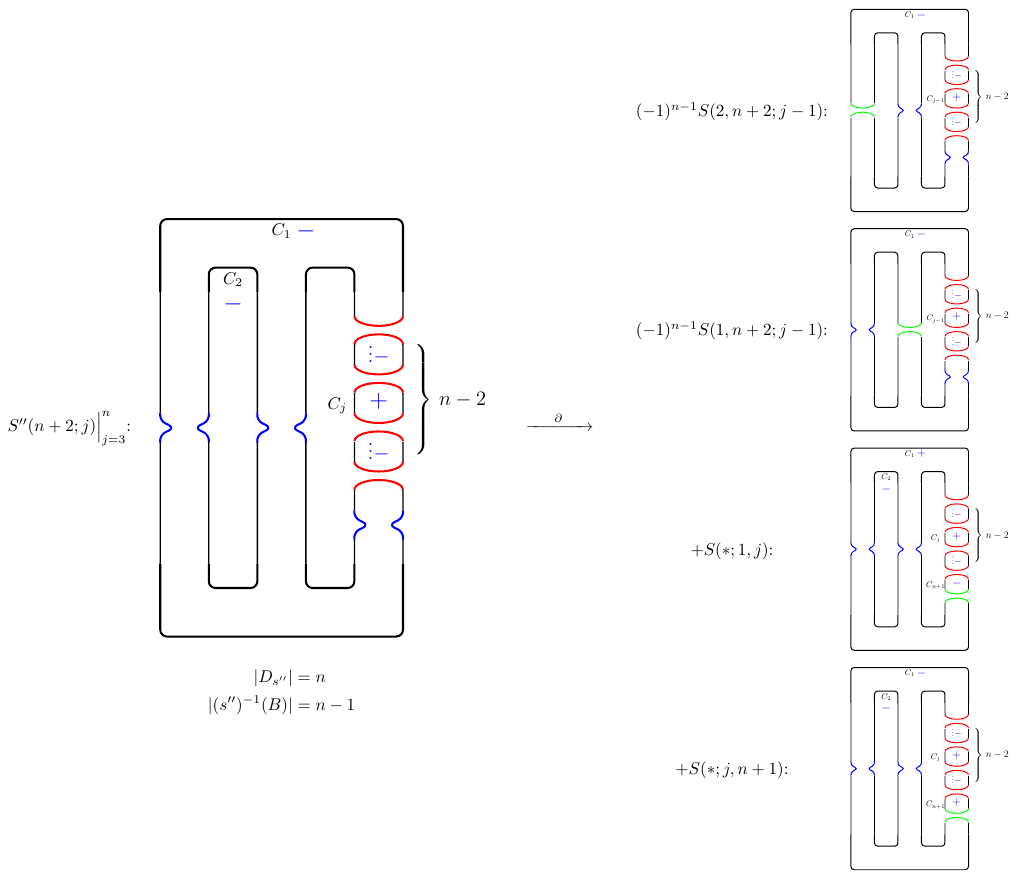}
    \caption{Differential of the enhanced Kauffman states 
$S^{\prime\prime}(n+2;j) \big\vert_{j=3}^{n}$. The differential decomposes as the sum of
$X _n(n+2,j)=S(*;1,j) + S(*;j,n+1)$ and $Y_n(n+2,j)=S(1,n+2;j-1)+S(2,n+2;j-1)$ multiplied by $(-1)^{n-1}$. See Definition~\ref{def_prebordes1}.}
    \label{fig:s"(n+2;j)}
\end{figure}

\begin{figure}
    \centering
    \includegraphics[width=0.90\linewidth]{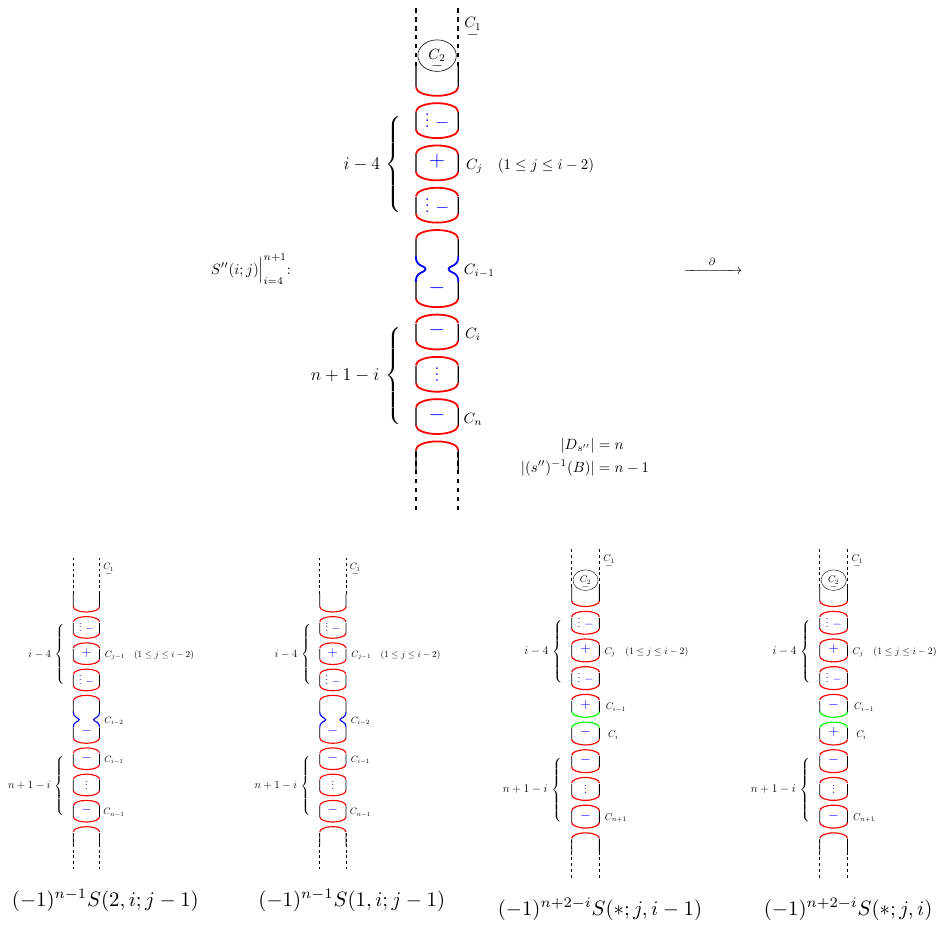}
    \caption{Differential of the enhanced Kauffman states 
$S^{\prime\prime}(i;j) \big\vert_{i=4}^{n+1}$. For $3 \leq j \leq i-2$, the differential decomposes as the sum of
$X_n(i,j)=S(*;j,i-1) + S(*;j,i)$ multiplied by $(-1)^{n+2-i}=(-1)^{n+i}$  and $Y_n(i,j)=S(1,i;j-1)+S(2,i;j-1)$ multiplied by $(-1)^{n-1}$. For $j=1,2$, the differential decomposes as the sum of
$X_n(i,j)=S(*;j,i-1) + S(*;j,i)$ multiplied by $(-1)^{n+2-i}=(-1)^{n+i}$  and $Y_n(i,j)=S(1,i;1)+S(2,i;1)$ multiplied by $(-1)^{n-1}$. If we define $k_j=\max\{1,j-1\}$ then we can describe the $X_n(i,j)$ and the $Y_n(i,,j)$ with a single formula for all $j$ that satisfy $1 \leq j \leq i-2$. See Definition~\ref{def_prebordes1}.}
    \label{fig:s"(i;j1)}
\end{figure}

\begin{figure}
    \centering
    \includegraphics[width=0.95\linewidth]{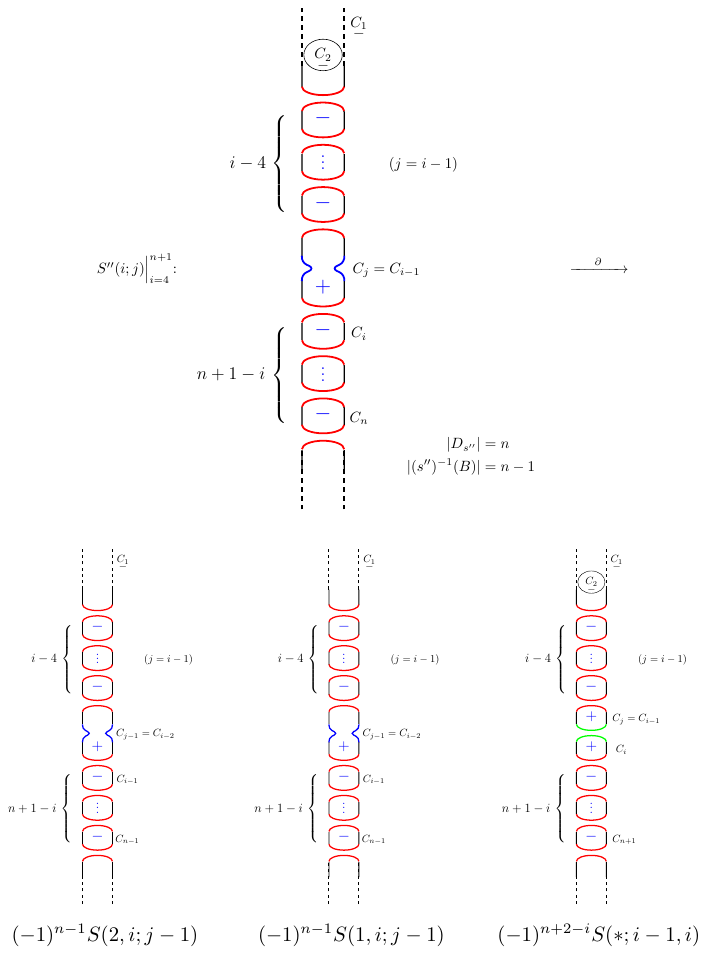}
    \caption{Differential of the enhanced Kauffman states 
$S^{\prime\prime}(i;j) \big\vert_{i=4}^{n+1}$. For $j=i-1$, the differential decomposes as the sum of
$X_n(i,j)=S(*;i-1,i)$ multiplied by $(-1)^{n+2-i}=(-1)^{n+i}$  and $Y_n(i,j)=S(1,i;j-1)+S(2,i;j-1)$ multiplied by $(-1)^{n-1}$. See Definition~\ref{def_prebordes1}.}
    \label{fig:s"(i;j2)}
\end{figure}

\begin{figure}
    \centering
    \includegraphics[width=0.95\linewidth]{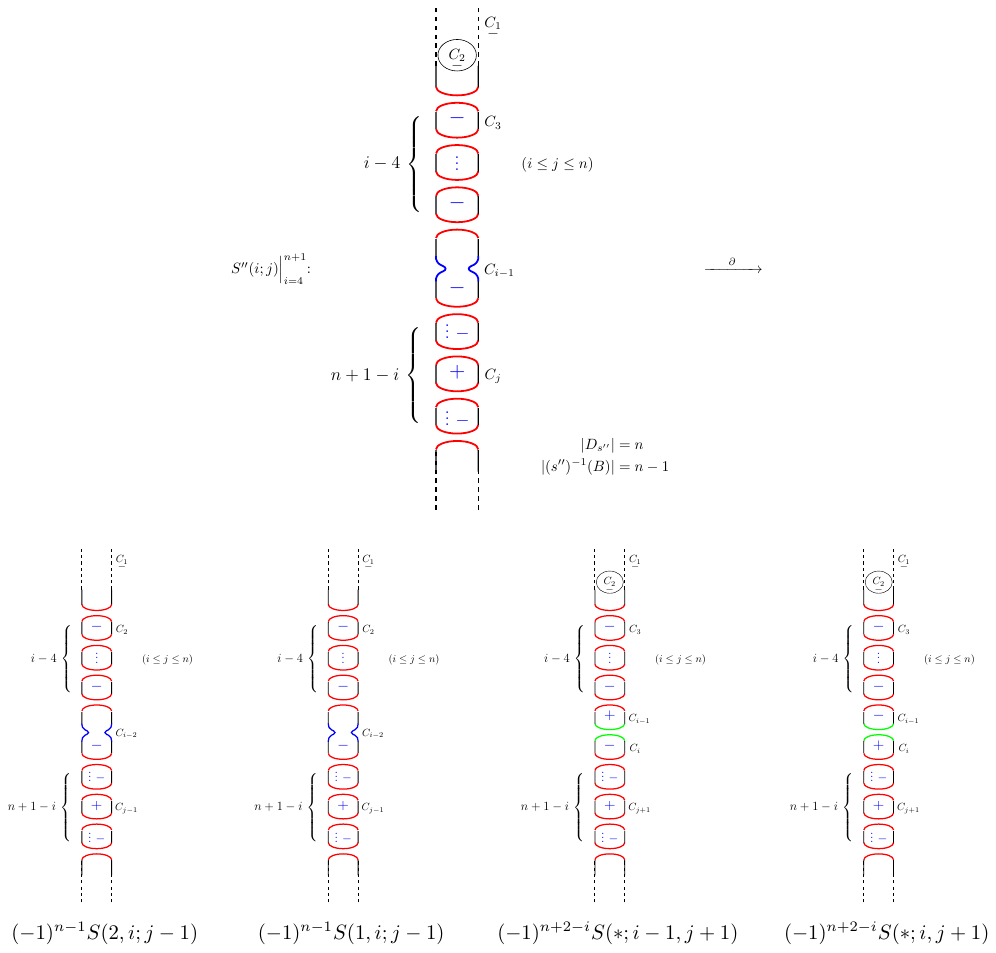}
    \caption{Differential of the enhanced Kauffman states 
$S^{\prime\prime}(i;j) \big\vert_{i=4}^{n+1}$. For $i \leq j \leq n$, the differential decomposes as the sum of
$X_n(i,j)=S(*;i-1,j+1) + S(*;i,j+1)$ multiplied by $(-1)^{n+2-i}=(-1)^{n+i}$  and $Y_n(i,j)=S(1,i;j-1)+S(2,i;j-1)$ multiplied by $(-1)^{n-1}$. See Definition~\ref{def_prebordes1}.}
    \label{fig:s"(i;j3)}
\end{figure}

\begin{figure}
    \centering
    \includegraphics[width=0.90\linewidth]{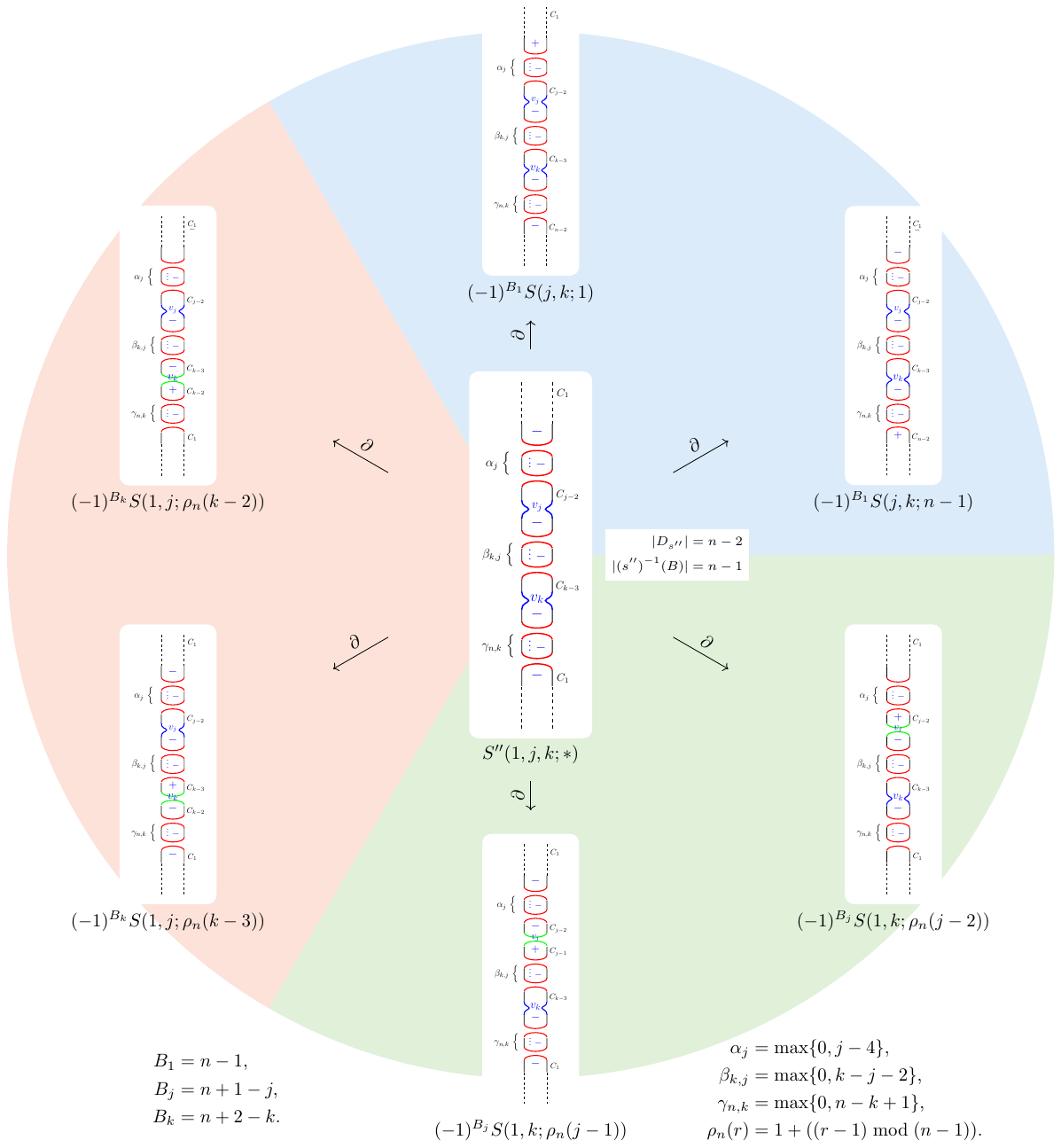}
    \caption{Differential of the enhanced Kauffman states 
$S^{\prime\prime}(1,j,k;*)$, which has $n-2$ circles. The differential decomposes as the sum of
$U_n(j,k)=S(j,k;1) + S(j,k;n-1)$ multiplied by $(-1)^{B_i}$ (on blue background), $V_n(1,k)=S(1,k;\rho_n(j-2))+S(1,k;\rho_n(j-1))$ multiplied by $(-1)^{B_j}$ (on green background) and $W_n(1,j)=S(1,j;\rho_n(k-3))+S(1,j;\rho_n(k-2))$ multiplied by $(-1)^{B_k}$ (on peach background). See Definition~\ref{def_prebordes2}.}
    \label{fig:s"(1,j,k;*)}
\end{figure}

\begin{figure}
    \centering
    \includegraphics[width=0.90\linewidth]{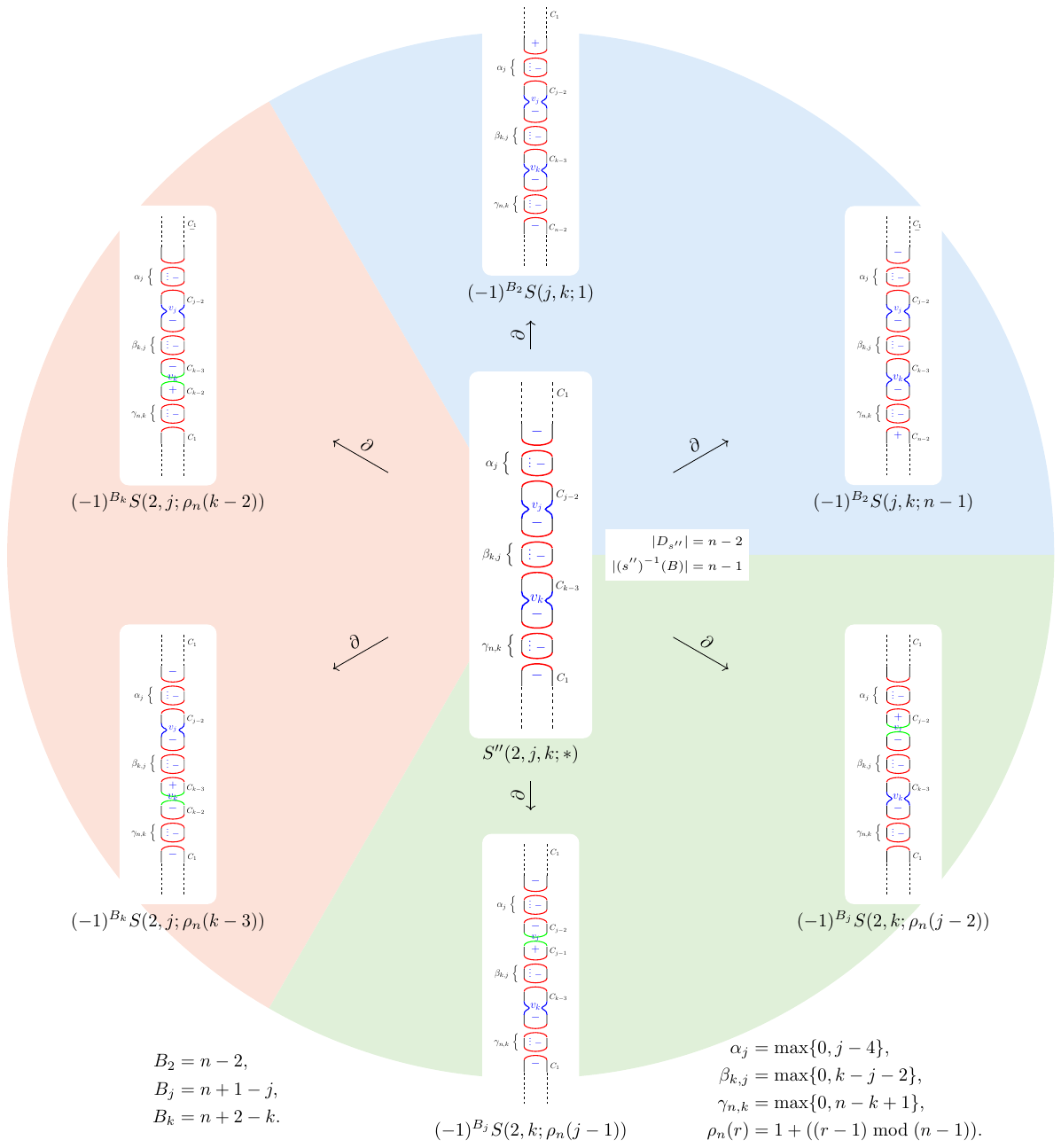}
    \caption{Differential of the enhanced Kauffman states 
$S^{\prime\prime}(2,j,k;*)$, which has $n-2$ circles. The differential decomposes as the sum of
$U_n(j,k)=S(j,k;1) + S(j,k;n-1)$ multiplied by $(-1)^{B_i}$ (on blue background), $V_n(2,k)=S(2,k;\rho_n(j-2))+S(2,k;\rho_n(j-1))$ multiplied by $(-1)^{B_j}$ (on green background) and $W_n(2,j)=S(2,j;\rho_n(k-3))+S(2,j;\rho_n(k-2))$ multiplied by $(-1)^{B_k}$ (on peach background). See Definition~\ref{def_prebordes2}.}
    \label{fig:s"(2,j,k;*)}
\end{figure}

\begin{figure}
    \centering
    \includegraphics[width=0.90\linewidth]{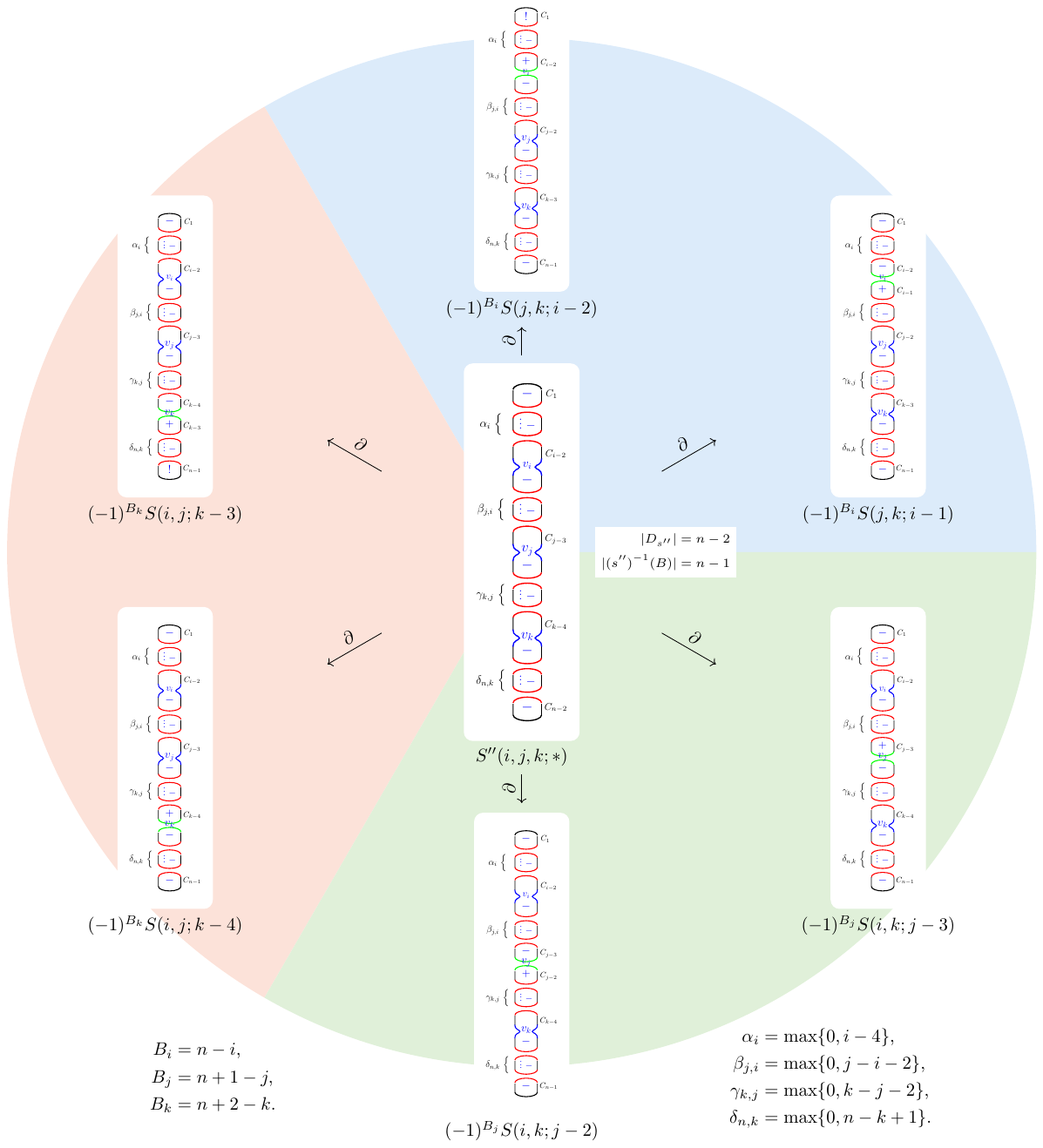}
    \caption{Differential of the enhanced Kauffman states 
$S^{\prime\prime}(i,j,k;*)$, which has $n-2$ circles. The differential decomposes as the sum of
$U_n(j,k)=S(j,k;i-2) + S(j,k;i-1)$ multiplied by $(-1)^{B_i}$ (on blue background), $V_n(i,k)=S(i,k;j-3)+S(i,k;j-2)$ multiplied by $(-1)^{B_j}$ (on green background) and $W_n(i,j)=S(i,j;k-4)+S(i,j;k-3)$ multiplied by $(-1)^{B_k}$ (on peach background). See Definition~\ref{def_prebordes2}.}
    \label{fig:s"(i,j,k;*)}
\end{figure}

\end{document}